\pdfoutput=1
\documentclass{amsart}
\usepackage[a4paper,hmargin=30mm,vmargin=30mm]{geometry}
\usepackage{amssymb,mathtools}
\usepackage{enumitem}
\newlist{game}{description}{1}
\setlist[game]{font=\normalfont\itshape,labelindent=\parindent,leftmargin=2.5\parindent,style=sameline,itemsep=0pt,topsep=3pt}
\usepackage{array}
\usepackage{bussproofs}
\usepackage{tikz}
\usetikzlibrary{arrows.meta}
\usepackage[colorlinks=true,linkcolor=blue,citecolor=blue,urlcolor=blue]{hyperref}

\SetEnumitemKey{conds}{leftmargin=3.6em,labelwidth=3.1em,labelsep=0.5em,align=left}

\newtheorem{theorem}{Theorem}[section]
\newtheorem{proposition}[theorem]{Proposition}
\newtheorem{lemma}[theorem]{Lemma}
\newtheorem{corollary}[theorem]{Corollary}
\newtheorem{fact}[theorem]{Fact}
\theoremstyle{definition}
\newtheorem{definition}[theorem]{Definition}
\newtheorem{question}[theorem]{Question}
\theoremstyle{remark}
\newtheorem{remark}[theorem]{Remark}
\theoremstyle{plain}
\newtheorem{claim}{Claim}
\newtheorem*{claim*}{Claim}
\newcounter{claimset}

\newcommand{\resetclaims}{\stepcounter{claimset}\setcounter{claim}{0}}
\newenvironment{claimproof}{\begin{proof}[Proof of Claim~\theclaim]}{\end{proof}}
\newenvironment{claimproof*}{\begin{proof}[Proof of the claim]}{\end{proof}}
\theoremstyle{plain}
\newtheorem{introtheorem}{Theorem}

\newtheorem*{introcorollary}{Corollary}

\newcommand{\ACA}{\mathsf{ACA}_0}
\newcommand{\bRFN}[1]{\beta_{#1}\mathsf{RFN}}
\newcommand{\M}{\mathcal{M}}
\newcommand{\N}{\mathfrak{N}}
\newcommand{\U}{\mathfrak{U}}
\newcommand{\ATR}{\mathsf{ATR}_0}
\newcommand{\gn}[1]{\ulcorner #1\urcorner}
\newcommand{\Unif}[1]{\Sigma^1_{#1}\text{-}\mathsf{Unif}}
\newcommand{\GWO}[1]{\Sigma^1_{#1}\text{-}\mathsf{GWO}}
\newcommand{\Sep}[1]{\Sigma^1_{#1}\text{-}\mathsf{Sep}_2}
\newcommand{\Red}[1]{\Pi^1_{#1}\text{-}\mathsf{Red}}
\newcommand{\SRed}[1]{\Sigma^1_{#1}\text{-}\mathsf{Red}}
\DeclareRobustCommand{\utilde}[1]{\mathord{\smash[b]{\vtop{\ialign{##\crcr$\hfil#1\hfil$\crcr\noalign{\kern0.5pt\nointerlineskip}$\hfil\widetilde{\hphantom{#1}}\hfil$\crcr}}}}}
\newcommand{\Inv}{\mathrm{Inv}}
\newcommand{\isCodeSeg}{\mathsf{isCodeSeg}}
\newcommand{\isNext}{\mathsf{isNext}}
\newcommand{\tvBound}{\mathsf{tvBound}}
\newcommand{\isConstr}{\mathsf{isConstr}}
\newcommand{\Det}[1]{\utilde{\boldsymbol\Delta}^1_{#1}\text{-}\mathsf{Det}}

\begin{document}

\title{Inverting $\beta_n$-model reflection}
\author{Koshiro Ichikawa}
\address{Department of Mathematical Informatics, Graduate School of Informatics, Nagoya University, Furo-cho, Chikusa-ku, Nagoya 464-8601, Japan}
\email{ichikawa.koshiro.k2@s.mail.nagoya-u.ac.jp}

\begin{abstract}
For a finitely axiomatized extension $T$ of $\ACA$, the $\beta_n$-model reflection principle $\bRFN n(T)$ says that every set is contained in a countable coded $\beta_n$-model of $T$.
We ask which $\Pi^1_{n+2}$-sentences are $\ACA$-provably equivalent to $\bRFN n(\ACA+\psi)$ for some sentence $\psi$, extending previous work on $\omega$-model reflection, the case $n=0$.
We prove an analogue of the Friedman--Goldfarb--Harrington theorem: if a formal version of the second separation property for lightface $\Sigma^1_{n+1}$-relations holds, then every $\Pi^1_{n+2}$-sentence implying $\beta_n$-model reflection for $\ACA$ together with this property is of this form.
Conversely, for $n\ge1$, if a consistent $\Pi^1_{n+2}$-sentence $\chi$ implies a formal version of the uniformization property for lightface $\Sigma^1_{n+1}$-relations over $\beta_n$-model reflection for $\ACA$, then not all $\Pi^1_{n+2}$-sentences implying $\chi$ are of this form.
For $n=1$ it follows that no $\Pi^1_3$-sentence $\chi$ consistent with $\ACA$ has the property that all $\Pi^1_3$-sentences implying $\chi$ are of this form.
For $n\ge2$, the existence of such a true $\Pi^1_{n+2}$-sentence depends on the universe: it fails in $L$, holds in suitable generic extensions of $L$, and for even $n$ holds under projective determinacy, which can be weakened to a theory of second-order arithmetic.
\end{abstract}

\maketitle

\section{Introduction}\label{sec:intro}

The Friedman--Goldfarb--Harrington (FGH) theorem says that, for the provability predicate $\mathrm{Pr}$ of a consistent computably enumerable extension of $\mathsf{PA}$, for every $\Sigma_1$-sentence $\sigma$ there is a sentence $\rho$ such that $\mathsf{PA}\vdash\mathrm{Pr}(\gn{\rho})\leftrightarrow\sigma\lor\mathrm{Pr}(\gn{\bot})$; see Smory\'nski~\cite[p.~366]{Smo81}, Visser~\cite[Theorem~4.1]{Vis84} and Lindstr\"om~\cite[Exercise~2.26(a)]{Lin03}.
Taking negations for $\mathsf{PA}$ itself, a $\Pi_1$-sentence is $\mathsf{PA}$-provably equivalent to $\mathrm{Con}(\mathsf{PA}+\psi)$ for some sentence $\psi$ if and only if it implies $\mathrm{Con}(\mathsf{PA})$ over $\mathsf{PA}$.
In~\cite{Ich26} we asked the analogous question for $\omega$-model reflection in second-order arithmetic, and showed that every $\Pi^1_2$-sentence implying $\ATR$ over $\ACA$ is $\ACA$-provably equivalent to $\omega\mathsf{RFN}(\ACA+\psi)$ for some sentence $\psi$~\cite[Theorem~1.1]{Ich26}.

This question is also analogous to the inversion theorems for jump operators: Friedberg~\cite{Fri57} showed that every Turing degree above $\mathbf 0'$ is the jump of some degree, MacIntyre~\cite{Mac77} extended this to the $\omega$-jump and to the hyperjump, and Kastanas~\cite{Kas84} proved it for the $Q_{2n+1}$-jumps of Kechris, Martin and Solovay~\cite{KMS83} (see Crawshaw~\cite[Chapter~3]{Cra85} for another proof).

In this paper we study the same question for $\beta_n$-model reflection.
For $n\ge1$, a $\beta_n$-model is an $\omega$-model of $\ACA$ in which every true $\Sigma^1_n$-formula with parameters in it holds.
The $\beta_1$-models are the $\beta$-models of Simpson~\cite[Section~VII.2]{Sim09}, and we also call $\beta_1$-model reflection $\beta$-model reflection.
For a finitely axiomatized extension $T$ of $\ACA$, the $\Pi^1_{n+2}$-sentence $\bRFN n(T)$ says that every set is contained in a countable coded $\beta_n$-model of $T$, and $\bRFN 0(T)$ is $\omega\mathsf{RFN}(T)$.
We ask which $\Pi^1_{n+2}$-sentences $\varphi$ satisfy
\[
\ACA\vdash\varphi\leftrightarrow\bRFN n(\ACA+\psi)
\]
for some sentence $\psi$.
Such a $\varphi$ implies $\bRFN n(\ACA)$.
As in~\cite[Definition~2.1]{Ich26}, for a $\Pi^1_{n+2}$-sentence $\chi$ we call the class of $\Pi^1_{n+2}$-sentences $\varphi$ with $\ACA\vdash\varphi\to\chi$ the \emph{cone above $\chi$}, and we say that $\beta_n$-model reflection is \emph{invertible on the cone above $\chi$} if every sentence in this cone is of this form.
Following Walsh~\cite{Wal19}, we call the cone above $\chi$ a \emph{true cone} if $\chi$ is true, and we call it a \emph{consistent cone} if $\ACA+\chi$ is consistent.

\subsection*{A positive result}\enlargethispage{4pt}

Our positive result is an analogue of the FGH theorem under a form of the second separation property.
For a class $\Gamma$ of relations, the \emph{second separation property} says that for all $A,B\in\Gamma$ the differences $A\setminus B$ and $B\setminus A$ are contained in disjoint relations whose complements belong to $\Gamma$; for the analytic sets, it is Lusin's second separation principle~\cite{Lus30}.
We apply this and the other structural properties below to the lightface classes $\Sigma^1_m$ and $\Pi^1_m$ of relations on numbers and sets, defined in $(\omega,\mathcal P(\omega))$ by $\Sigma^1_m$- and $\Pi^1_m$-formulas without set parameters.
Let $\mathsf{Tr}_{\Pi^1_{n+1}}(e,v,X)$ be the partial truth predicate for $\Pi^1_{n+1}$-formulas in a number variable $v$ and a set variable $X$ (Section~\ref{sec:prelim}), so that the relations $\neg\mathsf{Tr}_{\Pi^1_{n+1}}(e,v,X)$ for $e\in\omega$ are the lightface $\Sigma^1_{n+1}$-relations on a number and a set.
For $\Pi^1_{n+1}$-formulas $\zeta(e_0,e_1,v,X)$ and $\eta(e_0,e_1,v,X)$, the $\Pi^1_{n+2}$-sentence $\Sep{n+1}(\zeta,\eta)$ (Definition~\ref{def:sep}) says that, for all $e_0$ and $e_1$, the relations $\zeta$ and $\eta$ are disjoint and contain $\neg\mathsf{Tr}_{\Pi^1_{n+1}}(e_0,v,X)\land\mathsf{Tr}_{\Pi^1_{n+1}}(e_1,v,X)$ and $\neg\mathsf{Tr}_{\Pi^1_{n+1}}(e_1,v,X)\land\mathsf{Tr}_{\Pi^1_{n+1}}(e_0,v,X)$, respectively; so it is a formal version of the second separation property for lightface $\Sigma^1_{n+1}$-relations.

\begin{introtheorem}\label{thm:A}
Let $n\ge0$, let $\zeta(e_0,e_1,v,X)$ and $\eta(e_0,e_1,v,X)$ be $\Pi^1_{n+1}$-formulas with no other free variables, and put $T:=\ACA+\Sep{n+1}(\zeta,\eta)$.
Then for every $\Pi^1_{n+2}$-sentence $\varphi$ there is a $\Pi^1_{n+2}$-sentence $\psi$, obtained primitive recursively from $\varphi$, such that
\[
\ACA\vdash\bRFN n(T+\psi)\leftrightarrow\bRFN n(T)\land\varphi.
\]
In particular, $\beta_n$-model reflection is invertible on the cone above $\bRFN n(T)$.
\end{introtheorem}

This is Theorem~\ref{thm:sep}.
Let $\Box_T$ be the $\Sigma^1_{n+2}$ provability predicate dual to $\beta_n$-model reflection, so that $\neg\Box_T\neg\psi$ is equivalent to $\bRFN n(T+\psi)$ (Definition~\ref{def:prv}).
Then Theorem~\ref{thm:A} says that for every $\Sigma^1_{n+2}$-sentence $\sigma$ there is a $\Sigma^1_{n+2}$-sentence $\rho$ with $\ACA\vdash\Box_T\rho\leftrightarrow\sigma\lor\Box_T\bot$, which is the form of the FGH theorem, and its proof follows that of the FGH theorem.
There, witnesses of $\Sigma_1$-sentences are compared, and the comparison is shown to be exclusive inside the theory; here $\zeta$ and $\eta$ compare witnesses, and their exclusivity is part of $\Sep{n+1}(\zeta,\eta)$, so it holds in the $\beta_n$-models of $T$.
If the comparison of $\Sigma^1_{n+2}$-sentences is moreover total, as when it comes from a $\Sigma^1_{n+2}$-norm, then the sentence $\psi$ of Theorem~\ref{thm:A} can be chosen with $\bRFN n(T+\psi)\leftrightarrow\bRFN n(T)\land\psi$ as well, provably in $\ACA$ together with the totality, just as the jump inversion theorem of Friedberg gives a degree $\mathbf a$ with $\mathbf a'=\mathbf a\lor\mathbf 0'$; since the totality is expressed by a $\Pi^1_{n+3}$-sentence, this generalized low form gives no invertibility on a cone (Theorem~\ref{thm:low}).
For $n=0$, the proof of~\cite[Theorem~1.1]{Ich26} instead compares a witness with a fixed well-ordering inside a suitable $\omega$-model~\cite[Proposition~3.2(v)]{Ich26}, and Theorem~\ref{thm:asym} covers both arguments.
Over $\ACA$, the sentence $\bRFN n(T)$ of Theorem~\ref{thm:A} implies $\Sigma^1_{n+1}$-separation, and for $n=0$ it implies $\ATR$ (Corollary~\ref{cor:sepax}); so for $n=0$ the cones given by Theorem~\ref{thm:A} are contained in the cone above $\ATR$.

\subsection*{Negative results}

Our negative results use a rule form of $\beta_n$-model reflection (Theorem~\ref{thm:rule}), which extends~\cite[Theorem~1.2]{Ich26}: if, for a finitely axiomatized extension $T$ of $\ACA$, the theory $S:=\ACA+\bRFN n(T)$ proves $\forall Z\forall k\exists Y\varphi(k,Y,Z)$ for a $\Sigma^1_{n+1}$-formula $\varphi$, then $S$ proves that every set $Z$ is contained in a $\beta_n$-model of $T$ satisfying $\forall k\exists Y\varphi(k,Y,Z)$, and hence $S\vdash\forall Z\exists W\forall k\varphi(k,(W)_k,Z)$.
This does not follow from $\bRFN n(T)$ directly, since $T$ need not prove $\forall k\exists Y\varphi(k,Y,Z)$, and $S$ need not prove the corresponding instance of $\Sigma^1_{n+1}\text{-}\mathsf{AC}_0$: for $n=1$ and $T=\ACA$, the theory $S$ is equivalent to $\Pi^1_1\text{-}\mathsf{CA}_0$, which does not prove $\Sigma^1_2\text{-}\mathsf{AC}_0$ (see the remark after Corollary~\ref{cor:jumps}).

With this rule we show that the uniformization property prevents invertibility.
A class $\Gamma$ of relations has the \emph{uniformization property} if every relation $P(\vec x,\vec X,Y)$ in $\Gamma$, where $\vec x$ are number variables and $\vec X$ and $Y$ are set variables, contains a relation $P^*(\vec x,\vec X,Y)$ in $\Gamma$ such that for all $\vec x$ and $\vec X$ with $\exists YP(\vec x,\vec X,Y)$ there is exactly one $Y$ with $P^*(\vec x,\vec X,Y)$.
For $n\ge1$ and a $\Sigma^1_{n+1}$-formula $\gamma(e,X,Z,Y)$, the $\Pi^1_{n+2}$-sentence $\Unif{n+1}(\gamma)$ (Definition~\ref{def:unif}) says that $\gamma$ uniformizes in this sense, with respect to $Y$, the universal $\Pi^1_n$-relation on a number $e$ and sets $X$, $Z$ and $Y$; so it is a formal version of the uniformization property for lightface $\Sigma^1_{n+1}$-relations.

\begin{introtheorem}\label{thm:B}
Let $n\ge1$, let $\gamma(e,X,Z,Y)$ be a $\Sigma^1_{n+1}$-formula with no other free variables, and let $\chi$ be a $\Pi^1_{n+2}$-sentence such that $\ACA+\bRFN n(\ACA)+\chi$ proves $\Unif{n+1}(\gamma)$ and $\ACA+\chi$ is consistent.
Then $\beta_n$-model reflection is not invertible on the cone above $\chi$.
In particular, it is not invertible on the cone above any $\Pi^1_{n+2}$-sentence $\chi$ such that $\ACA+\chi+\Unif{n+1}(\gamma)$ is consistent.
\end{introtheorem}

This is Theorem~\ref{thm:cons} and Corollary~\ref{cor:unif-true}.
By the rule, invertibility on the cone above $\chi$ implies that $\ACA+\chi$ proves $\forall Z\forall k\exists Y\theta(k,Y,Z)\to\forall Z\exists W\forall k\theta(k,(W)_k,Z)$ for every $\Sigma^1_{n+1}$-formula $\theta$ (Corollary~\ref{cor:necessary}(i)), and from a model of $\ACA+\chi$ satisfying $\Unif{n+1}(\gamma)$ and these formulas we construct another model of $\ACA+\chi$ in which one of them fails.
The hypotheses of Theorems~\ref{thm:A} and~\ref{thm:B} exclude each other: $\ACA$ refutes $\Unif{n+1}(\gamma)\land\Sep{n+1}(\zeta,\eta)$ for all $\gamma$, $\zeta$ and $\eta$ (Proposition~\ref{prop:excl}).
For $n=1$, the uniformization property is provided by the Novikov--Kond\^o--Addison theorem, which is provable in $\Pi^1_1\text{-}\mathsf{CA}_0$~\cite[Lemma~VI.2.1]{Sim09}, and hence in $\ACA+\bRFN 1(\ACA)$; so Theorem~\ref{thm:A} is vacuous for $n=1$ (Corollary~\ref{cor:excl}(i)), and Theorem~\ref{thm:B} applies to every $\chi$ consistent with $\ACA$ (Corollaries~\ref{cor:cons} and~\ref{cor:eff}).

\begin{introcorollary}
$\beta$-model reflection is not invertible on the cone above a $\Pi^1_3$-sentence $\chi$ if and only if $\ACA+\chi$ is consistent.
Moreover, there is a primitive recursive function sending each $\Pi^1_3$-sentence $\chi$ to a $\Pi^1_3$-sentence $\varphi_\chi$ such that $\ACA\vdash\varphi_\chi\to\chi$, and if $\chi$ is true, then $\varphi_\chi$ is true and is not $\ACA$-provably equivalent to $\bRFN 1(\ACA+\psi)$ for any sentence $\psi$.
\end{introcorollary}

Thus the case $n=1$ differs from the case $n=0$, in which $\ATR$ is a true sentence on whose cone $\omega$-model reflection is invertible.
In Section~\ref{sec:beta} we give natural examples by iterating the $\Pi^1_n$-jump; for instance, $\beta$-model reflection is not invertible on the cone above $\Pi^1_1\text{-}\mathsf{CA}_0$, and, for even $n\ge2$, $\beta_n$-model reflection is not invertible on the cone above $\bRFN n(\ACA)$ (assuming $\Det{n-2}$ if $n\ge4$; Corollary~\ref{cor:jumps}).
For $n=0$, the corresponding statement holds for the $\omega$-model $\mathrm{HYP}$ of the hyperarithmetical sets in place of the universe: $\omega$-model reflection is not invertible on the cone above any $\Pi^1_2$-sentence that holds in $\mathrm{HYP}$~\cite[Proposition~4.3]{Ich26}.

\subsection*{Dependence on the universe}

For $n\ge2$, whether $\beta_n$-model reflection is invertible on some true cone depends on the set-theoretic universe.
The statement that it is invertible on the cone above a given sentence is arithmetical, so only the truth of the sentences depends on the universe.
For consistent cones there is no such dependence: the existence of a consistent cone on which $\beta_n$-model reflection is invertible is itself an arithmetical statement, which is false for $n=1$ by Corollary~\ref{cor:cons}, and true for every $n\ne1$ if $\mathsf{ZFC}$ is consistent (Proposition~\ref{prop:consistent}).

A class $\Gamma$ of relations has the \emph{reduction property} if for all $A,B\in\Gamma$ there are disjoint $A'\subseteq A$ and $B'\subseteq B$ in $\Gamma$ with $A'\cup B'=A\cup B$.
The sentence $\Sep{n+1}(\zeta,\eta)$ holds for some $\zeta$ and $\eta$ if and only if $\Pi^1_{n+1}$ has the reduction property~\cite[Theorem~3.5]{Ich26c}, and if $\Sigma^1_{n+1}$ has the uniformization property, then $\Unif{n+1}(\gamma)$ holds for some $\gamma$.
So, by Theorems~\ref{thm:A} and~\ref{thm:B}, $\beta_n$-model reflection is invertible on some true cone if $\Pi^1_{n+1}$ has the reduction property, and it is not if $\Sigma^1_{n+1}$ has the uniformization property.
For instance, $\Sigma^1_m$ has the uniformization property for every $m\ge2$ under $V=L$~\cite[5A and 8F]{Mos09}, and under projective determinacy ($\mathsf{PD}$), $\Pi^1_{n+1}$ has the reduction property for even $n$ and $\Sigma^1_{n+1}$ has the uniformization property for odd $n$~\cite[4B, 6B and 6C]{Mos09}.

We call the set of $n$ for which $\beta_n$-model reflection is invertible on some true cone the \emph{invertibility spectrum} of the universe; it always contains $0$ and not $1$.
The invertibility spectrum of the canonical inner model $M_k$ with $k$ Woodin cardinals, assuming that $M_k^\#$ exists, consists of the even $n\le k$ (Corollary~\ref{cor:Mk}), and under $\mathsf{PD}$ that of the universe consists of all even $n$ (Proposition~\ref{prop:PD}).
Together with the structure theory of the projective pointclasses, the above gives Table~\ref{tab:univ} and the following theorem (Theorem~\ref{thm:indep}).

\begin{table}[ht]
\centering
\begin{tabular}{l|cccccc}
$n$ & $0$ & $1$ & $2$ & $3$ & $4$ & $5$\\
\hline
$L$ & $\checkmark$ & -- & -- & -- & -- & --\\
$M_1$ & $\checkmark$ & -- & -- & -- & -- & --\\
$M_2$ & $\checkmark$ & -- & $\checkmark$ & -- & -- & --\\
$M_3$ & $\checkmark$ & -- & $\checkmark$ & -- & -- & --\\
$M_4$ & $\checkmark$ & -- & $\checkmark$ & -- & $\checkmark$ & --\\
$\mathsf{PD}$ & $\checkmark$ & -- & $\checkmark$ & -- & $\checkmark$ & --\\
$L[G]$ & $\checkmark$ & -- & $\checkmark$ & -- & -- & --
\end{tabular}
\caption{Invertibility spectra for $n\le5$, where $\checkmark$ marks the $n$ in the spectrum and $L[G]$ is the generic extension of $L$ of~\cite[Theorem~1.3]{Hof25}.}
\label{tab:univ}
\end{table}

\begin{introtheorem}\label{thm:C}
Let $n\ge2$, and suppose that $\mathsf{ZFC}$ is consistent.
Then $\mathsf{ZFC}$ neither proves nor refutes that $\beta_n$-model reflection is invertible on some true cone.
\end{introtheorem}

The positive side uses generic extensions of $L$ constructed by Hoffelner~\cite{Hof23,Hof26}, in which $\Pi^1_{n+1}$ has the reduction property.
For odd $n\ge3$, these and Hoffelner's earlier generic extensions of canonical inner models with Woodin cardinals~\cite{Hof21} are the only universes we know of whose invertibility spectrum contains $n$, and we do not know of a universe whose invertibility spectrum contains two odd numbers.

\begin{figure}[tp]
\centering
\begin{tikzpicture}[
  box/.style={draw,rounded corners,align=center,font=\small,inner sep=4pt},
  imp/.style={-{Stealth[length=2.2mm]},thick},
  open/.style={-{Stealth[length=2.2mm]},thick,dashed}]
\node[box] (unif) at (0,0) {$\Pi^1_{n+1}$ has the uniformization property};
\node[box] (red) at (0,-2.2) {$\Pi^1_{n+1}$ has the reduction property\\($\Pi^1_{n+1}$ is normed; $\Sigma^1_{n+1}$ has the second\\separation property with set variables)};
\node[box] (inv) at (-4.0,-5.2) {$\beta_n$-model reflection is\\invertible on some true cone};
\node[box] (lin) at (2.7,-5.2) {$\Pi^1_{n+1}$ has the reduction property on $\omega$\\($\Pi^1_{n+1}$ is linear; $\Sigma^1_{n+1}$ has the\\second separation property on $\omega$)};
\node[box] (sepS) at (2.7,-8.0) {$\Sigma^1_{n+1}$ has the\\separation property on $\omega$};
\node[box] (ninv) at (-4.0,-10.2) {$\beta_n$-model reflection is not\\invertible on any true cone};
\node[box] (nlin) at (2.7,-10.2) {$\Pi^1_{n+1}$ does not have the\\reduction property on $\omega$\\($\Pi^1_{n+1}$ is not linear)};
\node[box] (unifS) at (-4.0,-12.7) {$\Sigma^1_{n+1}$ has the\\uniformization property};
\node[box] (nsepS) at (2.7,-12.7) {$\Sigma^1_{n+1}$ does not have the\\separation property on $\omega$};
\draw[imp] (unif) -- (red);
\draw[imp] (red) -- (inv);
\draw[imp] (red) -- (lin);
\draw[open] (inv.north west) to[bend left=30] node[left,font=\small]{?} (red.west);
\draw[open] (inv.north east) to[bend left=20] node[above,font=\small]{?} (lin.north west);
\draw[imp] (lin.south west) to[bend left=20] node[sloped,font=\large]{$/$} (inv.south east);
\draw[imp] ([xshift=-6mm]lin.south) -- ([xshift=-6mm]sepS.north);
\draw[imp] ([xshift=6mm]sepS.north) -- node[sloped,font=\large]{$/$} ([xshift=6mm]lin.south);
\draw[imp] (unifS) -- (ninv);
\draw[imp] (unifS) -- (nsepS);
\draw[imp] (nsepS) -- (nlin);
\end{tikzpicture}
\caption{Implications for a fixed $n\ge1$ between lightface pointclasses: solid arrows are provable in $\mathsf{ZFC}$ (Section~\ref{sec:fig}), dashed arrows are open (Questions~\ref{q:sep} and~\ref{q:lin}), and crossed arrows are not provable in $\mathsf{ZFC}$ if it is consistent (Remark~\ref{rem:crossed}). The statements in parentheses are equivalent to those above them~\cite{Ich26c} (Section~\ref{sec:fig}).}
\label{fig:impl}
\end{figure}
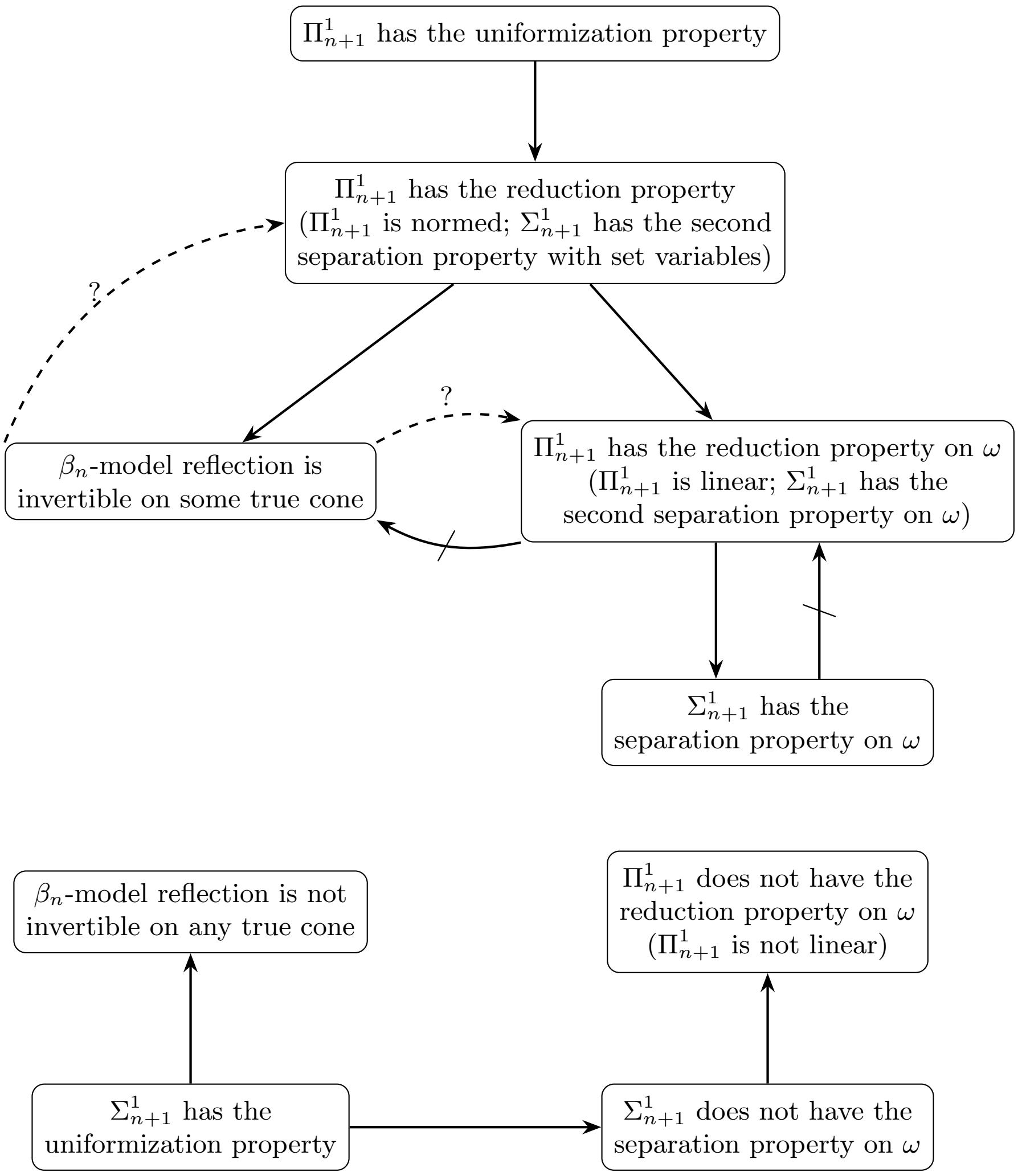

\subsection*{Linearity and structural properties}

Aguilera and Pakhomov~\cite[Definition~2]{AP24} call a class $\Gamma$ of sentences \emph{linear} if any two $\Gamma$-sentences are comparable under implication over some sufficiently sound computably enumerable theory together with all true sentences of the dual class.
The invertibility spectrum consists exactly of the $n$ for which $\Pi^1_{n+1}$ is linear, in each of the following cases: for $n\le1$ in $\mathsf{ZFC}$, for all $n$ under $V=L$, and for all $n$ under the existence of infinitely many Woodin cardinals.
Namely, $\Pi^1_1$ is linear and $\Pi^1_2$ is not~\cite[Proposition~3 and Section~3.1]{AP24}, under $V=L$ no class $\Pi^1_m$ with $m\ge2$ is linear~\cite[Section~6.1]{AP24}, and under infinitely many Woodin cardinals $\Pi^1_m$ is linear exactly for odd $m$~\cite[Sections~3 and~5]{AP24}.
In~\cite{Ich26c} we show that $\Pi^1_{n+1}$ is linear if and only if $\Sigma^1_{n+1}$ has the second separation property \emph{on $\omega$}, that is, for the lightface $\Sigma^1_{n+1}$-subsets of $\omega$, and also if and only if $\Pi^1_{n+1}$ has the reduction property on $\omega$~\cite[Theorem~A]{Ich26c}.
This property follows from $\Sep{n+1}(\zeta,\eta)$, so if $\Sep{n+1}(\zeta,\eta)$ holds for some $\zeta$ and $\eta$, then $\beta_n$-model reflection is invertible on some true cone and $\Pi^1_{n+1}$ is linear.
Linearity does not imply invertibility in general (Remark~\ref{rem:crossed}), and we do not know whether invertibility implies linearity; it does when the invertibility is given by Theorem~\ref{thm:asym} below (Proposition~\ref{prop:asymlin}).

The sentence $\Sep{n+1}(\zeta,\eta)$ holds for some $\zeta$ and $\eta$ if and only if $\Sigma^1_{n+1}$ has the second separation property for relations on numbers and sets, which we call the second separation property with set variables to distinguish it from that on $\omega$.
By~\cite[Theorems~3.5 and~B]{Ich26c}, this is the case if and only if $\Pi^1_{n+1}$ has the reduction property, and also if and only if $\Pi^1_{n+1}$ is \emph{normed}, that is, every relation in $\Pi^1_{n+1}$ admits a $\Pi^1_{n+1}$-norm~\cite[4B]{Mos09}.
Figure~\ref{fig:impl} summarizes, for a fixed $n\ge1$, the implications between these properties, the uniformization property and the \emph{separation property} of a class $\Gamma$ of relations, which says that any two disjoint relations in $\Gamma$ are separated by a relation in $\Gamma$ whose complement is also in $\Gamma$.
As for the second separation property, a class has the separation or reduction property on $\omega$ if the property holds for its subsets of $\omega$.

\subsection*{Weakening the metatheory}

For even $n\ge2$, the reduction property of $\Pi^1_{n+1}$ under $\mathsf{PD}$ needs only $\Det n$, the determinacy of the games on $\omega$ whose set of plays won by the first player is $\utilde{\boldsymbol\Delta}^1_n$, so $\mathsf{ZFC}+\Det n$ proves that $\beta_n$-model reflection is invertible on some true cone (Proposition~\ref{prop:PD}).
We weaken this metatheory to a theory of second-order arithmetic.
For this we formalize the first periodicity theorem in second-order arithmetic, using determinacy in place of dependent choice; this formalization is also the basis of~\cite{Ich26c} and~\cite{Ich26d}.
With it, we obtain a $\Pi^1_{n+2}$-sentence $\chi_n$ such that $\beta_n$-model reflection is invertible on the cone above $\chi_n$ and $\Sigma^1_{n+1}\text{-}\mathsf{DC}_0+\Det n$ proves $\chi_n$; so this theory proves that $\beta_n$-model reflection is invertible on some true cone, where truth is expressed by a partial truth predicate (Theorem~\ref{thm:betaeven}).
The theorems of $\ACA+\chi_n$ include those of $\Sigma^1_{n+1}\text{-}\mathsf{AC}_0$ and are included in those of $\Sigma^1_{n+1}\text{-}\mathsf{DC}_0+\Det n$.
Since $\ACA+\Det n$ already proves the reduction property of $\Pi^1_{n+1}$, $\beta_n$-model reflection is also invertible on the cone above the $\Pi^1_{n+2}$-sentence $\bRFN n(\ACA+\Det n)$ (Corollary~\ref{cor:Det}); this cone is contained in the cone above $\Det n$, on which it is uniformly invertible by~\cite{Ich26d}.
If $\Det n$ holds and $M_{n-1}^\#$ exists, the case of even $n\ge2$ parallels the case $n=0$, with $\chi_n$ in place of $\ATR$ and $M_{n-1}$ in place of $\mathrm{HYP}$: $\beta_n$-model reflection is invertible on the cone above the true sentence $\chi_n$, but not on the cone above any $\Pi^1_{n+2}$-sentence that holds in $M_{n-1}$ (Corollary~\ref{cor:hyp} and Table~\ref{tab:hyp}).
In terms of Q-theory, the boundary is the $\omega$-model $Q_{n+1}$ in both cases: $\mathrm{HYP}=Q_1$, and, under $\mathsf{PD}$, the reals of $M_{n-1}$ form $Q_{n+1}$.
In second-order arithmetic, consistency with a formalized $\Sigma^1_{n+1}$-good well-ordering takes the place of truth in $M_{n-1}$ (Corollary~\ref{cor:hypsoa}).

\subsection*{Outline}

Section~\ref{sec:prelim} collects preliminaries, and Section~\ref{sec:sep} proves Theorem~\ref{thm:A} and its generalized low form under the reduction property of $\Sigma^1_{n+2}$ (Theorem~\ref{thm:low}).
Section~\ref{sec:rule} proves the rule form of reflection, and Section~\ref{sec:cons} uses it to prove Theorem~\ref{thm:B} and its consequences for $n=1$.
Section~\ref{sec:univ} derives the consequences for $L$, $M_k$, projective determinacy and generic extensions, including Theorem~\ref{thm:C}, and Section~\ref{sec:soa} treats second-order arithmetic.
Section~\ref{sec:questions} lists open questions.
In~\cite{Ich26d} we extend the formalization of Section~\ref{sec:soa} to the scale property of the projective pointclasses.

\section{Preliminaries}\label{sec:prelim}

We work in the language $L_2$ of second-order arithmetic.
We write number variables in lowercase and set variables in uppercase, except that sequences of natural numbers and strategies in games (Section~\ref{sec:pd}), which are coded by sets, are written in lowercase as usual.
We use the Cantor pairing function $\langle i,j\rangle:=(i+j)(i+j+1)/2+i$, a bijection from pairs of numbers onto numbers, write $(v)_0$ and $(v)_1$ for the numbers with $v=\langle(v)_0,(v)_1\rangle$, and write $(A)_j:=\{x:\langle j,x\rangle\in A\}$ for the $j$th column of a set $A$.
For sets $X$ and $Y$, we put $X\oplus Y:=\{\langle0,x\rangle:x\in X\}\cup\{\langle1,y\rangle:y\in Y\}$, so that $(X\oplus Y)_0=X$ and $(X\oplus Y)_1=Y$, and similarly $X\oplus Y\oplus Z:=\{\langle0,x\rangle:x\in X\}\cup\{\langle1,y\rangle:y\in Y\}\cup\{\langle2,z\rangle:z\in Z\}$.
A \emph{(countable coded) $\omega$-model} is a set $\M$, viewed as the sequence of its columns $(\M)_j$; we write $X\in\M$ if $X=(\M)_j$ for some $j$, and $\M\subseteq\M'$ if every set of $\M$ is a set of $\M'$.
For a formula $\varphi$ with set parameters in $\M$, $\M\models\varphi$ is the relativization of $\varphi$ to $\M$, in which number quantifiers are not relativized; this is a separate formula for each $\varphi$.
The numbers of a coded $\omega$-model are those of the ambient model, which may be nonstandard.
Since $\ACA$ is finitely axiomatizable, for a finitely axiomatized extension $T$ of $\ACA$ the statement $\M\models T$ is an arithmetical formula of $\M$.

Let $k\ge1$.
Using a partial truth predicate for $\Pi^1_k$-formulas with set parameters (see~\cite[Section~2.2]{PW23}), for all finite lists $\vec x$ of number variables and $\vec X$ of set variables we fix a $\Pi^1_k$-formula $\mathsf{Tr}_{\Pi^1_k}(e,\vec x,\vec X)$ with no free variables other than $e$, $\vec x$ and $\vec X$ such that $\ACA\vdash\forall\vec x\forall\vec X(\pi(\vec x,\vec X)\leftrightarrow\mathsf{Tr}_{\Pi^1_k}(\gn{\pi},\vec x,\vec X))$ for every $\Pi^1_k$-formula $\pi(\vec x,\vec X)$ with no free variables other than $\vec x$ and $\vec X$, and similarly a $\Sigma^1_k$-formula $\mathsf{Tr}_{\Sigma^1_k}(e,\vec x,\vec X)$.
We also use the diagonal lemma with free variables: for every $\Pi^1_k$-formula $\xi(x,\vec y,\vec Y)$ there is a $\Pi^1_k$-formula $\rho(\vec y,\vec Y)$, obtained primitive recursively from $\xi$, such that $\ACA\vdash\forall\vec y\forall\vec Y(\rho(\vec y,\vec Y)\leftrightarrow\xi(\gn{\rho},\vec y,\vec Y))$, and similarly for $\Sigma^1_k$-formulas.
For $m\ge1$ and $\Gamma\in\{\Sigma^1_m,\Pi^1_m\}$, a \emph{$\Gamma$-relation} is a relation $R\subseteq\omega^a\times\mathcal P(\omega)^b$, for some $a$ and $b$, defined in $(\omega,\mathcal P(\omega))$ by a $\Gamma$-formula without set parameters.
Since a tuple of numbers and sets can be coded by a single set, we write a point of $\omega^a\times\mathcal P(\omega)^b$ as a single uppercase letter, and $R(X)$ for $X\in R$.

Let $n\ge0$.
A \emph{$\beta_0$-model} is an $\omega$-model of $\ACA$, and for $n\ge1$ a \emph{$\beta_n$-model} is an $\omega$-model $\M$ of $\ACA$ such that every true $\Sigma^1_n$-formula with set parameters in $\M$ holds in $\M$.
Thus $\beta_1$-models are the $\beta$-models of~\cite[Section~VII.2]{Sim09}, which are models of $\ACA$~\cite[Lemma~VII.2.4]{Sim09}.
We formalize this notion in $\ACA$ using $\mathsf{Tr}_{\Sigma^1_n}$ and its relativization to $\M$; for each $\Sigma^1_n$-formula $\varphi$, relativizing to $\M$ the proof of the equivalence of $\varphi$ and $\mathsf{Tr}_{\Sigma^1_n}(\gn{\varphi},\dots)$ shows in $\ACA$ that the two agree in every $\omega$-model $\M$ of $\ACA$.

\begin{proposition}\label{prop:beta}
Let $n\ge0$.
\begin{enumerate}[label=(\roman*)]
\item The statement that $\M$ is a $\beta_n$-model is a $\Pi^1_n$-formula, and an arithmetical one if $n=0$.
\item For every $\Sigma^1_n$- or $\Pi^1_n$-formula $\varphi(\vec X)$, $\ACA$ proves that if $\M$ is a $\beta_n$-model and $\vec X\in\M$, then $(\M\models\varphi(\vec X))\leftrightarrow\varphi(\vec X)$.
\item For every $\Sigma^1_{n+1}$-formula $\varphi(\vec X)$, $\ACA$ proves that if $\M$ is a $\beta_n$-model, $\vec X\in\M$ and $\M\models\varphi(\vec X)$, then $\varphi(\vec X)$.
Equivalently, for every $\Pi^1_{n+1}$-formula $\varphi(\vec X)$, $\ACA$ proves that if $\M$ is a $\beta_n$-model, $\vec X\in\M$ and $\varphi(\vec X)$, then $\M\models\varphi(\vec X)$.
\end{enumerate}
\end{proposition}

Thus $\Sigma^1_n$- and $\Pi^1_n$-formulas are absolute for $\beta_n$-models by (ii), and by (iii) $\Sigma^1_{n+1}$-formulas are upward absolute and $\Pi^1_{n+1}$-formulas are downward absolute for them; we cite (ii) as $\Sigma^1_n$-absoluteness and (iii) as upward or downward absoluteness.

\begin{proof}
The proofs are straightforward.
For (ii), it suffices by taking negations to consider $\Sigma^1_k$-formulas with $k\le n$, and the direction from $\M\models\varphi$ to $\varphi$ for them follows from (ii) for $\Pi^1_{k-1}$-formulas, by induction on $k$.
The second form of (iii) follows from the first by taking negations.
\end{proof}

\begin{definition}\label{def:rfn}
Let $T$ be a finitely axiomatized extension of $\ACA$.
\begin{enumerate}[label=(\roman*)]
\item $\bRFN n(T)$ is the sentence
\[
\forall X\exists\M(X\in\M\land\M\text{ is a }\beta_n\text{-model}\land\M\models T).
\]
\item For a $\Pi^1_{n+2}$-sentence $\chi$, the \emph{cone above $\chi$} is the class of $\Pi^1_{n+2}$-sentences $\varphi$ with $\ACA\vdash\varphi\to\chi$.
It is a \emph{true cone} if $\chi$ is true, and a \emph{consistent cone} if $\ACA+\chi$ is consistent.
\item \emph{$\beta_n$-model reflection is invertible on the cone above $\chi$} if every sentence in this cone is $\ACA$-provably equivalent to $\bRFN n(\ACA+\psi)$ for some sentence $\psi$.
\item For a formula $\psi(X)$ with no free variables other than $X$, $\bRFN n(\ACA+\psi(\dot X))$ is the formula
\[
\forall Y\exists\M(X,Y\in\M\land\M\text{ is a }\beta_n\text{-model}\land\M\models\ACA+\psi(X)).
\]
For a $\Pi^1_{n+2}$-formula $\chi(X)$ with no free variables other than $X$, \emph{$\beta_n$-model reflection is uniformly invertible on the cone above $\chi(X)$} if for every $\Pi^1_{n+2}$-formula $\varphi(X)$ with no free variables other than $X$ and $\ACA\vdash\forall X(\varphi(X)\to\chi(X))$ there is a formula $\psi(X)$ with
\[
\ACA\vdash\forall X\bigl(\varphi(X)\leftrightarrow\bRFN n(\ACA+\psi(\dot X))\bigr).
\]
\end{enumerate}
\end{definition}

By Proposition~\ref{prop:beta}(i), $\bRFN n(T)$ is a $\Pi^1_{n+2}$-sentence.
For $n=0$ it is $\omega\mathsf{RFN}(T)$, and the definitions agree with those of~\cite[Definition~2.1]{Ich26}.
The cone above $\chi$ determines $\chi$ up to $\ACA$-provable equivalence, so being true or consistent is a property of the cone.
It is also the set of $\Pi^1_{n+2}$-sentences in the cone generated by $\chi$ in the sense of Walsh~\cite[Definition~2.3]{Wal19}, and its elements need not be true; our true cones are true cones in Walsh's sense, and the consistent cones are the cones containing a sentence consistent with $\ACA$.
The statement that $\beta_n$-model reflection is invertible on the cone above $\chi$ is arithmetical, since it only concerns provability in $\ACA$.
For $n=0$, (iv) is the setting of the uniform version of~\cite[Theorem~1.1]{Ich26} stated after its proof.

We restrict to finitely axiomatized theories only for convenience.
Let $T$ be a computably enumerable extension of $\ACA$ axiomatized by $\Pi^1_k$-sentences for some $k\ge1$, let $\mathrm{Ax}_T(e)$ be a $\Sigma^0_1$-formula defining the set of codes of its axioms, and formalize $\M\models T$ as $\forall e(\mathrm{Ax}_T(e)\to\mathsf{Tr}_{\Pi^1_k}(e)^\M)$, where $\mathsf{Tr}_{\Pi^1_k}(e)^\M$ is the relativization to $\M$.
This is the relativization to $\M$ of the $\Pi^1_k$-sentence $\psi_T:\equiv\forall e(\mathrm{Ax}_T(e)\to\mathsf{Tr}_{\Pi^1_k}(e))$, since $\mathrm{Ax}_T$ is arithmetical without set parameters; hence $\ACA\vdash\bRFN n(T)\leftrightarrow\bRFN n(\ACA+\psi_T)$.

\begin{proposition}\label{prop:rfn}
Let $n\ge0$.
\begin{enumerate}[label=(\roman*)]
\item If a finitely axiomatized extension $T$ of $\ACA$ proves a $\Pi^1_{n+2}$-sentence $\forall X\pi(X)$ with $\pi$ a $\Sigma^1_{n+1}$-formula, then $\ACA\vdash\bRFN n(T)\to\forall X\pi(X)$.
\item If $\chi$ is a $\Pi^1_{n+2}$-sentence and $\beta_n$-model reflection is uniformly invertible on the cone above $\chi$, then it is invertible on the cone above $\chi$.
\end{enumerate}
\end{proposition}

\begin{proof}
(i) We argue in $\ACA+\bRFN n(T)$.
Given $X$, let $\M$ be a $\beta_n$-model of $T$ containing $X$.
Then $\M\models\pi(X)$, since $T\vdash\forall X\pi(X)$, and hence $\pi(X)$ by upward absoluteness (Proposition~\ref{prop:beta}(iii)).

(ii) Let $\varphi$ be a sentence in the cone above $\chi$.
By Definition~\ref{def:rfn}(iv), applied to the sentences $\chi$ and $\varphi$, there is a formula $\psi(X)$ with $\ACA\vdash\forall X(\varphi\leftrightarrow\bRFN n(\ACA+\psi(\dot X)))$.
Since every $\omega$-model of $\ACA$ contains $\varnothing$, we obtain $\ACA\vdash\varphi\leftrightarrow\bRFN n(\ACA+\psi(\varnothing))$.
\end{proof}

For $k\ge0$ and $m\ge1$, \emph{$\beta_k$-model reflection for $\Sigma^1_m$-formulas} is the scheme
\[
\forall X\bigl(\theta(X)\to\exists\M(X\in\M\land\M\text{ is a }\beta_k\text{-model}\land\M\models\theta(X))\bigr)
\]
for $\Sigma^1_m$-formulas $\theta(X)$ with no free variables other than $X$; see~\cite[Definitions~VII.7.5 and~VIII.5.1]{Sim09}.
We use the following results of Simpson, with the choice schemes of~\cite[Definition~VII.6.1]{Sim09}; following Aguilera, Suzuki and Yokoyama~\cite{ASY24}, we write $\Sigma^1_n\text{-}\mathsf{SDC}_0$ for the theory that Simpson calls strong $\Sigma^1_n\text{-}\mathsf{DC}_0$.
The countable coded models given there are $\beta_n$-models in our sense, since $\beta$-models satisfy $\ACA$~\cite[Lemma~VII.2.4]{Sim09} and $\omega$-model reflection in~\cite[Definition~VIII.5.1]{Sim09} includes $\ACA$.

\begin{fact}\label{fact:dc}
Let $n\ge1$.
\begin{enumerate}[label=(\roman*)]
\item \cite[Theorem~VII.7.4]{Sim09}
Over $\ACA$, $\Sigma^1_n\text{-}\mathsf{SDC}_0$ is equivalent to $\bRFN n(\ACA)$.
\item \cite[Theorem~VII.2.10]{Sim09}
Over $\ACA$, $\Pi^1_1\text{-}\mathsf{CA}_0$ is equivalent to $\bRFN 1(\ACA)$.
\item \cite[Lemma~VII.6.6]{Sim09}
The theory $\Sigma^1_n\text{-}\mathsf{SDC}_0$ proves $\Pi^1_n\text{-}\mathsf{CA}_0$ and $\Sigma^1_n\text{-}\mathsf{DC}_0$, the theory $\Sigma^1_n\text{-}\mathsf{DC}_0$ proves $\Sigma^1_n\text{-}\mathsf{AC}_0$, and the theory $\Sigma^1_n\text{-}\mathsf{AC}_0$ proves $\Delta^1_n\text{-}\mathsf{CA}_0$.
\item \cite[Theorem~VII.7.6, and Theorem~VIII.5.12 for $n=1$]{Sim09}
$\Sigma^1_n\text{-}\mathsf{DC}_0$ proves $\beta_{n-1}$-model reflection for $\Sigma^1_{n+2}$-formulas.
\end{enumerate}
\end{fact}

We also use the following formalized version of the Novikov--Kond\^o--Addison uniformization theorem~\cite[4E.4]{Mos09}.

\begin{fact}[{\cite[Lemma~VI.2.1]{Sim09}}]\label{fact:NKA}
Let $\varphi(X)$ be a $\Pi^1_1$-formula with a distinguished free set variable $X$, possibly with other free variables.
Then there is a $\Pi^1_1$-formula $\hat\varphi(X)$ such that $\Pi^1_1\text{-}\mathsf{CA}_0$ proves
\begin{enumerate}[label=(\arabic*),conds]
\item $\forall X(\hat\varphi(X)\to\varphi(X))$,
\item $\forall Y(\varphi(Y)\to\exists X\hat\varphi(X))$,
\item $\forall X\forall Y((\hat\varphi(X)\land\hat\varphi(Y))\to X=Y)$.
\end{enumerate}
\end{fact}

\section{Invertibility from second separation}\label{sec:sep}

In this section we show that $\beta_n$-model reflection is invertible on the cone above any sentence that proves $\beta_n$-model reflection for $\ACA$ together with a form of the second separation property for lightface $\Sigma^1_{n+1}$-relations (Theorem~\ref{thm:sep}).
We define $\beta_n$-provability in Section~\ref{sec:prv}.
Section~\ref{sec:struct} recalls the structural properties of the lightface classes, the comparisons they give, and their formal versions, including quasi-norms in a theory.
Section~\ref{sec:cmp} compares witnesses of $\Sigma^1_{n+2}$-formulas using the second separation property or a quasi-norm, and Section~\ref{sec:fgh} proves the theorem as the FGH theorem is proved.
Section~\ref{sec:low} shows that a form of the reduction property for $\Sigma^1_{n+2}$-relations, which follows from a quasi-norm, gives a generalized low form of the FGH theorem, in which the sentence $\psi$ with $\bRFN n(T+\psi)\leftrightarrow\bRFN n(T)\land\varphi$ also satisfies $\bRFN n(T+\psi)\leftrightarrow\bRFN n(T)\land\psi$, but no invertibility on a cone (Theorem~\ref{thm:low}).
Section~\ref{sec:sepunif} derives the separation property from the hypothesis of the theorem, and Section~\ref{sec:asym} gives a variant of the theorem that also contains~\cite[Theorem~1.1]{Ich26} (Theorem~\ref{thm:asym}).
Throughout the section, let $n\ge0$.

\subsection{\texorpdfstring{$\beta_n$-provability}{beta\_n-provability}}\label{sec:prv}

\begin{definition}\label{def:prv}
Let $T$ be a finitely axiomatized extension of $\ACA$, and let $\mathsf{Sat}(\M,x)$ be the relativization to $\M$ of the formula $\mathsf{Tr}_{\Pi^1_{n+3}}(x)$ of Section~\ref{sec:prelim} for the empty list of variables.
Then $\beta_n\mathsf{Prf}_T(x,Y)$ is the formula
\[
\forall\M\bigl((Y\in\M\land\M\text{ is a }\beta_n\text{-model}\land\M\models T)\to\mathsf{Sat}(\M,x)\bigr),
\]
and $\beta_n\mathsf{Pr}_T(x)$ is the formula $\exists Y\beta_n\mathsf{Prf}_T(x,Y)$.
For a $\Pi^1_{n+3}$-sentence $\varphi$ we write $\Box_T\varphi$ for $\beta_n\mathsf{Pr}_T(\gn{\varphi})$.
\end{definition}

Relativizing to $\M$ the proof of $\varphi\leftrightarrow\mathsf{Tr}_{\Pi^1_{n+3}}(\gn{\varphi})$ shows that $\ACA$ proves $\mathsf{Sat}(\M,\gn{\varphi})\leftrightarrow\M\models\varphi$ for every $\Pi^1_{n+3}$-sentence $\varphi$ and every $\omega$-model $\M$ of $\ACA$.
By Proposition~\ref{prop:beta}(i), $\beta_n\mathsf{Prf}_T(x,Y)$ is a $\Pi^1_{n+1}$-formula, and so $\beta_n\mathsf{Pr}_T(x)$ is a $\Sigma^1_{n+2}$-formula.

The name follows $\omega$-logic, which has the $\omega$-rule and whose provable sentences are those true in all $\omega$-models (see~\cite[Appendix~A.6]{AP24}).
For $n=0$, the version that matches $\beta_0\mathsf{Pr}_T$ is the boldface $\omega$-logic of Pakhomov and Walsh, whose language has a constant for every set and whose initial sequents include the true atomic sentences about these constants~\cite[Sections~2.1 and~3.1]{PW23}: by~\cite[Theorem~3.8]{PW23}, for every $\Pi^1_3$-sentence $\varphi$, $\ACA$ proves that $\beta_0\mathsf{Pr}_T(\gn{\varphi})$ holds if and only if $\varphi$ has a cut-free proof from $T$ in this system.
For $n\ge1$, Girard's $\beta_n$-logic is an infinitary proof system of a similar kind: its proofs are functorial families of infinitary proofs indexed by well-orderings for $n=1$, by dilators for $n=2$, and in general by Girard's $(n-1)$-ptykes, which form a $\Pi^1_n$-complete class~\cite{GR85} (see~\cite[Appendix~A.3]{AP24}).
Girard's $\beta_n$-completeness theorem identifies provability in $\beta_n$-logic with validity in all structures in which a distinguished predicate is interpreted by such an object (see~\cite[Appendices~A.8 and~A.9]{AP24}, and, for $n=1$, \cite{Gir82} and~\cite[Theorem~2]{AP23}), and these structures, although they are not $\beta_n$-models, play a similar role (for $n=1$, see~\cite[Example~5.3]{Jeo25}).
We do not relate $\beta_n\mathsf{Pr}_T$ to provability in $\beta_n$-logic for $n\ge1$.

\begin{proposition}\label{prop:P}
Let $T$ be a finitely axiomatized extension of $\ACA$.
For every $\Sigma^1_{n+2}$-sentence $\sigma$, the theory $\ACA$ proves
\begin{enumerate}[label=(\roman*)]
\item $\neg\Box_T\sigma\leftrightarrow\bRFN n(T+\neg\sigma)$, and in particular $\neg\Box_T\bot\leftrightarrow\bRFN n(T)$,
\item $\sigma\to\Box_T\sigma$.
\end{enumerate}
\end{proposition}

\begin{proof}
(i) holds by the definitions.
For (ii), write $\sigma\equiv\exists X\pi(X)$ with $\pi$ a $\Pi^1_{n+1}$-formula; if $\pi(X)$, then every $\beta_n$-model containing $X$ satisfies $\pi(X)$ by downward absoluteness (Proposition~\ref{prop:beta}(iii)), so $Y:=X$ witnesses $\Box_T\sigma$.
\end{proof}

As in~\cite[Proposition~2.2]{Ich26}, Proposition~\ref{prop:P}(ii), together with the facts that $T\vdash\varphi$ implies $\ACA\vdash\Box_T\varphi$ and that $\ACA\vdash\Box_T(\varphi\to\psi)\to(\Box_T\varphi\to\Box_T\psi)$ for Boolean combinations $\varphi$ and $\psi$ of $\Sigma^1_{n+2}$-sentences, gives the Hilbert--Bernays--L\"ob derivability conditions for $\Box_T$, so the provability logic $\mathsf{GL}$ is sound for $\Box_T$ over $\ACA$.

\subsection{Structural properties and comparisons}\label{sec:struct}

In this subsection we recall, working in $\mathsf{ZFC}$, the structural properties of the lightface classes $\Sigma^1_m$ and $\Pi^1_m$ in the sense of~\cite[4B]{Mos09}, including the uniformization property, together with the comparisons they give.
We then introduce formal versions of the second separation property, the reduction property and norms, which we use in second-order arithmetic.

\begin{definition}\label{def:struct}
Let $m\ge1$ and $\Gamma\in\{\Sigma^1_m,\Pi^1_m\}$, and let $\check\Gamma$ be the dual class; $\Gamma$-relations are as in Section~\ref{sec:prelim}.
\begin{enumerate}[label=(\roman*)]
\item $\Gamma$ has the \emph{separation property} if for all disjoint $\Gamma$-relations $A$ and $B$ there is a relation $C$ with $A\subseteq C$ and $C\cap B=\varnothing$ that is both a $\Gamma$- and a $\check\Gamma$-relation.
\item $\Gamma$ has the \emph{second separation property} if for all $\Gamma$-relations $A$ and $B$ there are disjoint $\check\Gamma$-relations $C$ and $D$ with $A\setminus B\subseteq C$ and $B\setminus A\subseteq D$.
\item $\Gamma$ has the \emph{reduction property} if for all $\Gamma$-relations $A$ and $B$ there are disjoint $\Gamma$-relations $A'\subseteq A$ and $B'\subseteq B$ with $A'\cup B'=A\cup B$.
\item $\Gamma$ is \emph{normed} if every $\Gamma$-relation $P$ admits a \emph{$\Gamma$-norm}, that is, a map $r$ from $P$ to the ordinals such that the relations
\begin{align*}
X\le^*_r Y&:\iff P(X)\land(\neg P(Y)\lor r(X)\le r(Y)),\\
X<^*_r Y&:\iff P(X)\land(\neg P(Y)\lor r(X)<r(Y))
\end{align*}
are $\Gamma$-relations.
\end{enumerate}
In (i)--(iii) the relations are on the same space.
We say that $\Gamma$ has the property in (i), (ii) or (iii) \emph{on $\omega$} if it holds for the relations with $b=0$, and \emph{with set variables} to emphasize the general case.
\end{definition}

For the analytic sets, (ii) is Lusin's second separation principle~\cite{Lus30} (see~\cite[Introduction]{KL21}).

\begin{definition}\label{def:unifprop}
Let $m\ge1$ and $\Gamma\in\{\Sigma^1_m,\Pi^1_m\}$.
Then $\Gamma$ has the \emph{uniformization property} if every $\Gamma$-relation $R(\vec x,\vec X,Y)$, where $\vec x$ are number variables and $\vec X$ and $Y$ are set variables, contains a $\Gamma$-relation $R^*(\vec x,\vec X,Y)$ such that for all $\vec x$ and $\vec X$ with $\exists YR(\vec x,\vec X,Y)$ there is exactly one $Y$ with $R^*(\vec x,\vec X,Y)$.
\end{definition}

\begin{definition}\label{def:comparison}
Let $\Gamma$ be as in Definition~\ref{def:struct}, and let $P$ and $Q$ be $\Gamma$-relations on the same space.
A \emph{comparison} of $P$ and $Q$ is a pair of $\Gamma$-relations $P'\subseteq P$ and $Q'\subseteq Q$.
It is
\begin{itemize}
\item \emph{covering} if $P\setminus Q\subseteq P'$ and $Q\setminus P\subseteq Q'$,
\item \emph{exclusive} if $P'\cap Q'=\varnothing$, and
\item \emph{total} if $P\cup Q\subseteq P'\cup Q'$.
\end{itemize}
\end{definition}

We introduce these names here, for the properties of the witness comparison of $\Sigma_1$-sentences used in the FGH theorem (see~\cite[Lemma~1.3]{Lin03} and~\cite[Definition~1.3]{Kur23}).
An exclusive and total comparison of $P$ and $Q$ is a pair of $\Gamma$-relations that reduces $P$ and $Q$ in the sense of~\cite[4B]{Mos09}.

\begin{proposition}\label{prop:struct}
Let $\Gamma$ be as in Definition~\ref{def:struct}.
\begin{enumerate}[label=(\roman*)]
\item $\check\Gamma$ has the second separation property if and only if every pair of $\Gamma$-relations has a covering and exclusive comparison.
\item $\Gamma$ has the reduction property if and only if every pair of $\Gamma$-relations has an exclusive and total comparison.
Every such comparison is covering.
\item If $\Gamma$ is normed, then $\Gamma$ has the reduction property.
\item If $\Gamma$ has the uniformization property (Definition~\ref{def:unifprop}), then $\Gamma$ has the reduction property.
\item If $\Gamma$ has the reduction property, then $\check\Gamma$ has the separation property, and $\Gamma$ does not.
\end{enumerate}
Items (i), (ii) and (v) also hold for the properties on $\omega$.
\end{proposition}

\begin{proof}
(i) For $\Gamma$-relations $P$ and $Q$, disjoint $\Gamma$-relations $C$ and $D$ with $P\setminus Q\subseteq C$ and $Q\setminus P\subseteq D$ give the covering and exclusive comparison $C\cap P$, $D\cap Q$.
So, applying the second separation property of $\check\Gamma$ to the $\check\Gamma$-relations $\neg Q$ and $\neg P$, whose differences are $P\setminus Q$ and $Q\setminus P$, gives such a comparison.
Conversely, for $\check\Gamma$-relations $A$ and $B$, such a comparison $P'$, $Q'$ of the $\Gamma$-relations $\neg B$ and $\neg A$ consists of disjoint $\Gamma$-relations with $A\setminus B\subseteq P'$ and $B\setminus A\subseteq Q'$.

(ii) The first claim is the definition of the reduction property.
If $P'$, $Q'$ is an exclusive and total comparison and $X\in P\setminus Q$, then $X\in P'\cup Q'$ and $X\notin Q\supseteq Q'$, so $X\in P'$; similarly $Q\setminus P\subseteq Q'$.

(iii) This is~\cite[4B.10]{Mos09}: for a $\Gamma$-norm $r$ on the relation $\{(0,X):P(X)\}\cup\{(1,X):Q(X)\}$, the relations $P'(X):\iff(0,X)\le^*_r(1,X)$ and $Q'(X):\iff(1,X)<^*_r(0,X)$ form an exclusive and total comparison of $P$ and $Q$.

(iv) Let $R^*$ uniformize the $\Gamma$-relation $R(X,Y):\iff(Y=\{0\}\land P(X))\lor(Y=\{1\}\land Q(X))$.
Then $P'(X):\iff R^*(X,\{0\})$ and $Q'(X):\iff R^*(X,\{1\})$ are $\Gamma$-relations, and they form an exclusive and total comparison of $P$ and $Q$.

(v) This is~\cite[4B.11 and 4B.12]{Mos09}, and the same proofs work on $\omega$.
\end{proof}

A norm gives more than (iii): comparisons of several $\Gamma$-relations given by one $\Gamma$-norm on their disjoint union are moreover transitive and well-founded.
Proposition~\ref{prop:formal}(iii) below formalizes the comparison in (iii).

By (i) and (ii), the reduction property of $\Gamma$ implies the second separation property of $\check\Gamma$, and in $\mathsf{ZFC}$ the converse holds as well, also on $\omega$~\cite[Theorem~3.5]{Ich26c}.
For $\Gamma=\Pi^1_m$, the converse of (iii) also holds in $\mathsf{ZFC}$~\cite[Theorem~B]{Ich26c}.
So for $\Pi^1_m$ the reduction property, normedness and the second separation property of the dual class $\Sigma^1_m$ are equivalent, although a given covering and exclusive comparison need not be total, and a given exclusive and total comparison need not come from a norm.

We now turn to formal versions for universal pairs.

\begin{definition}\label{def:sep}
Let $v$ be a number variable and $X$ a set variable, and let $\mathsf{Tr}_{\Pi^1_{n+1}}(e,v,X)$ and $\mathsf{Tr}_{\Sigma^1_{n+2}}(e,v)$ be as in Section~\ref{sec:prelim}.
For $\Pi^1_{n+1}$-formulas $\zeta(e_0,e_1,v,X)$ and $\eta(e_0,e_1,v,X)$ with no other free variables, we define the following sentences.
\begin{enumerate}[label=(\roman*)]
\item $\Sep{n+1}(\zeta,\eta)$ is the universal closure of
\[
\begin{aligned}
&\bigl(\mathsf{Tr}_{\Pi^1_{n+1}}(e_1,v,X)\land\neg\mathsf{Tr}_{\Pi^1_{n+1}}(e_0,v,X)\to\zeta(e_0,e_1,v,X)\bigr)\land{}\\
&\bigl(\mathsf{Tr}_{\Pi^1_{n+1}}(e_0,v,X)\land\neg\mathsf{Tr}_{\Pi^1_{n+1}}(e_1,v,X)\to\eta(e_0,e_1,v,X)\bigr)\land{}\\
&\neg\bigl(\zeta(e_0,e_1,v,X)\land\eta(e_0,e_1,v,X)\bigr).
\end{aligned}
\]
\item $\Red{n+1}(\zeta,\eta)$ is the universal closure of
\[
\begin{aligned}
&\bigl(\zeta(e_0,e_1,v,X)\to\mathsf{Tr}_{\Pi^1_{n+1}}(e_1,v,X)\bigr)\land\bigl(\eta(e_0,e_1,v,X)\to\mathsf{Tr}_{\Pi^1_{n+1}}(e_0,v,X)\bigr)\land{}\\
&\neg\bigl(\zeta(e_0,e_1,v,X)\land\eta(e_0,e_1,v,X)\bigr)\land{}\\
&\bigl(\mathsf{Tr}_{\Pi^1_{n+1}}(e_1,v,X)\lor\mathsf{Tr}_{\Pi^1_{n+1}}(e_0,v,X)\to\zeta(e_0,e_1,v,X)\lor\eta(e_0,e_1,v,X)\bigr).
\end{aligned}
\]
\end{enumerate}
For $\Sigma^1_{n+2}$-formulas $\zeta(e_0,e_1,v)$ and $\eta(e_0,e_1,v)$ with no other free variables, we define the following sentence.
\begin{enumerate}[label=(\roman*),resume]
\item $\SRed{n+2}(\zeta,\eta)$ is the universal closure of
\[
\begin{aligned}
&\bigl(\zeta(e_0,e_1,v)\to\mathsf{Tr}_{\Sigma^1_{n+2}}(e_1,v)\bigr)\land\bigl(\eta(e_0,e_1,v)\to\mathsf{Tr}_{\Sigma^1_{n+2}}(e_0,v)\bigr)\land{}\\
&\neg\bigl(\zeta(e_0,e_1,v)\land\eta(e_0,e_1,v)\bigr)\land{}\\
&\bigl(\mathsf{Tr}_{\Sigma^1_{n+2}}(e_1,v)\lor\mathsf{Tr}_{\Sigma^1_{n+2}}(e_0,v)\to\zeta(e_0,e_1,v)\lor\eta(e_0,e_1,v)\bigr).
\end{aligned}
\]
\end{enumerate}
\end{definition}

The sentences of (i) and (ii) are $\Pi^1_{n+2}$-sentences.
The first says that, for the $\Sigma^1_{n+1}$-relations $\neg\mathsf{Tr}_{\Pi^1_{n+1}}(e_0,v,X)$ and $\neg\mathsf{Tr}_{\Pi^1_{n+1}}(e_1,v,X)$, the difference of each from the other is contained in one of the disjoint $\Pi^1_{n+1}$-relations $\zeta(e_0,e_1,v,X)$ and $\eta(e_0,e_1,v,X)$, and the second says that these reduce the $\Pi^1_{n+1}$-relations $\mathsf{Tr}_{\Pi^1_{n+1}}(e_1,v,X)$ and $\mathsf{Tr}_{\Pi^1_{n+1}}(e_0,v,X)$.
So they are formal versions of the second separation property for $\Sigma^1_{n+1}$ and of the reduction property for $\Pi^1_{n+1}$ (Definition~\ref{def:struct}), applied to the universal pair with a set variable.
In both, $\zeta$ corresponds to $e_1$ and $\eta$ to $e_0$: in (i), $\zeta$ contains the pairs $(v,X)$ with $\mathsf{Tr}_{\Pi^1_{n+1}}(e_1,v,X)\land\neg\mathsf{Tr}_{\Pi^1_{n+1}}(e_0,v,X)$, and in (ii), $\zeta$ implies $\mathsf{Tr}_{\Pi^1_{n+1}}(e_1,v,X)$.
With this convention, $\Red{n+1}(\zeta,\eta)$ implies $\Sep{n+1}(\zeta,\eta)$ without exchanging the arguments (Proposition~\ref{prop:formal}(i)), and we use it also in (iii) and in Section~\ref{sec:cmp}.
The sentence of (iii) is a $\Pi^1_{n+3}$-sentence, and it is a formal version of the reduction property for $\Sigma^1_{n+2}$ on $\omega$, applied to the universal pair of $\Sigma^1_{n+2}$-relations of a number.
In the terms of Definition~\ref{def:comparison}, $\Sep{n+1}(\zeta,\eta)$ says that, for all $e_0$ and $e_1$, the relations $\zeta(e_0,e_1,v,X)\land\mathsf{Tr}_{\Pi^1_{n+1}}(e_1,v,X)$ and $\eta(e_0,e_1,v,X)\land\mathsf{Tr}_{\Pi^1_{n+1}}(e_0,v,X)$ form a covering and exclusive comparison of $\mathsf{Tr}_{\Pi^1_{n+1}}(e_1,v,X)$ and $\mathsf{Tr}_{\Pi^1_{n+1}}(e_0,v,X)$, as in the proof of Proposition~\ref{prop:struct}(i), and $\Red{n+1}(\zeta,\eta)$ says that $\zeta(e_0,e_1,v,X)$ and $\eta(e_0,e_1,v,X)$ themselves form an exclusive and total comparison of these relations.
Similarly, $\SRed{n+2}(\zeta,\eta)$ says that $\zeta(e_0,e_1,v)$ and $\eta(e_0,e_1,v)$ form an exclusive and total comparison of $\mathsf{Tr}_{\Sigma^1_{n+2}}(e_1,v)$ and $\mathsf{Tr}_{\Sigma^1_{n+2}}(e_0,v)$ for all $e_0$ and $e_1$.
Other formal versions appear later: the scheme of Definition~\ref{def:sepscheme} for the separation property, and $\Unif{n+1}(\gamma)$ (Definition~\ref{def:unif}) for the uniformization property.
We formalize norms as in~\cite[4B]{Mos09}, by prewellorderings rather than by maps into the ordinals, and express well-foundedness by the absence of descending sequences, which gives least elements in the presence of dependent choice.
Following~\cite[Section~2]{Mul19}, where these notions are traced back to Kechris~\cite{Kec84}, we therefore speak of quasi-norms.

\begin{definition}\label{def:norm}
Let $T$ be an extension of $\ACA$, and let $\varphi(X)$ be a formula; here and below, $X$ may also stand for a tuple of number and set variables, coded by a single set.
\begin{enumerate}[label=(\roman*)]
\item A formula $\nu(X,Y)$ is a \emph{quasi-norm on $\varphi$ in $T$} if $T$ proves that $\nu$ is reflexive, transitive and total on the sets satisfying $\varphi$, and that there is no sequence $\langle X_i\mid i\in\mathbb N\rangle$ with $\varphi(X_i)\land\neg \nu(X_i,X_{i+1})$ for all $i$.
\item For such a $\nu$ we put
\begin{align*}
X\le^*_\nu Y&:\equiv \varphi(X)\land(\neg \varphi(Y)\lor \nu(X,Y)),\\
X<^*_\nu Y&:\equiv \varphi(X)\land(\neg \varphi(Y)\lor\neg \nu(Y,X)).
\end{align*}
\item For $\Gamma=\Sigma^1_m$ or $\Gamma=\Pi^1_m$, a quasi-norm $\nu$ on $\varphi$ in $T$ is a \emph{$\Gamma$-quasi-norm on $\varphi$ in $T$} if $X\le^*_\nu Y$ and $X<^*_\nu Y$ are $T$-provably equivalent to $\Gamma$-formulas.
\end{enumerate}
\end{definition}

\begin{proposition}\label{prop:formal}
\begin{enumerate}[label=(\roman*)]
\item For $\Pi^1_{n+1}$-formulas $\zeta(e_0,e_1,v,X)$ and $\eta(e_0,e_1,v,X)$ with no other free variables, $\ACA\vdash\Red{n+1}(\zeta,\eta)\to\Sep{n+1}(\zeta,\eta)$.
\item In $\mathsf{ZFC}$, $\Sep{n+1}(\zeta,\eta)$ holds for some $\zeta$ and $\eta$ if and only if $\Sigma^1_{n+1}$ has the second separation property with set variables, $\Red{n+1}(\zeta,\eta)$ holds for some $\zeta$ and $\eta$ if and only if $\Pi^1_{n+1}$ has the reduction property with set variables, and $\SRed{n+2}(\zeta,\eta)$ holds for some $\zeta$ and $\eta$ if and only if $\Sigma^1_{n+2}$ has the reduction property on $\omega$.
\item Let $T$ be an extension of $\ACA$, and let $\nu$ be a $\Sigma^1_{n+2}$-quasi-norm in $T$ on the formula $(b=0\land\mathsf{Tr}_{\Sigma^1_{n+2}}(e_1,v))\lor(b=1\land\mathsf{Tr}_{\Sigma^1_{n+2}}(e_0,v))$ of the tuple $(b,e_0,e_1,v)$.
Let $\zeta(e_0,e_1,v)$ and $\eta(e_0,e_1,v)$ be $\Sigma^1_{n+2}$-formulas $T$-provably equivalent to $(0,e_0,e_1,v)\le^*_\nu(1,e_0,e_1,v)$ and $(1,e_0,e_1,v)<^*_\nu(0,e_0,e_1,v)$, respectively.
Then $T\vdash\SRed{n+2}(\zeta,\eta)$.
The same holds for a $\Pi^1_{n+1}$-quasi-norm on $(b=0\land\mathsf{Tr}_{\Pi^1_{n+1}}(e_1,v,X))\lor(b=1\land\mathsf{Tr}_{\Pi^1_{n+1}}(e_0,v,X))$ and $\Red{n+1}(\zeta,\eta)$.
\end{enumerate}
\end{proposition}

\begin{proof}
(i) As in the proof of Proposition~\ref{prop:struct}(ii): if $\mathsf{Tr}_{\Pi^1_{n+1}}(e_1,v,X)$ and $\neg\mathsf{Tr}_{\Pi^1_{n+1}}(e_0,v,X)$, then $\zeta(e_0,e_1,v,X)\lor\eta(e_0,e_1,v,X)$, and $\eta(e_0,e_1,v,X)$ would give $\mathsf{Tr}_{\Pi^1_{n+1}}(e_0,v,X)$, so $\zeta(e_0,e_1,v,X)$; similarly for $\eta$.

(ii) If the second separation property for $\Sigma^1_{n+1}$ holds, apply it to the pair of $\Sigma^1_{n+1}$-relations of $e_0$, $e_1$, $v$ and $X$ given by $\neg\mathsf{Tr}_{\Pi^1_{n+1}}(e_0,v,X)$ and $\neg\mathsf{Tr}_{\Pi^1_{n+1}}(e_1,v,X)$; the resulting $\Pi^1_{n+1}$-relations are defined by formulas $\zeta$ and $\eta$ with $\Sep{n+1}(\zeta,\eta)$.
Conversely, coding tuples of numbers and of sets by single ones, every pair of $\Sigma^1_{n+1}$-relations is of the form $\neg\mathsf{Tr}_{\Pi^1_{n+1}}(e_0,v,X)$ and $\neg\mathsf{Tr}_{\Pi^1_{n+1}}(e_1,v,X)$ for some numbers $e_0$ and $e_1$, and $\zeta(e_0,e_1,v,X)$ and $\eta(e_0,e_1,v,X)$ give the required $\Pi^1_{n+1}$-relations.
The reduction properties are treated in the same way.

(iii) We argue in $T$.
If $\zeta(e_0,e_1,v)$, then the tuple $(0,e_0,e_1,v)$ satisfies the formula on which $\nu$ is a quasi-norm, so $\mathsf{Tr}_{\Sigma^1_{n+2}}(e_1,v)$; similarly, $\eta(e_0,e_1,v)$ implies $\mathsf{Tr}_{\Sigma^1_{n+2}}(e_0,v)$.
If both $\zeta(e_0,e_1,v)$ and $\eta(e_0,e_1,v)$ hold, then both tuples satisfy this formula, and the definitions of $\le^*_\nu$ and $<^*_\nu$ give $\nu((0,e_0,e_1,v),\allowbreak(1,e_0,e_1,v))$ together with its negation.
Suppose $\mathsf{Tr}_{\Sigma^1_{n+2}}(e_1,v)\lor\mathsf{Tr}_{\Sigma^1_{n+2}}(e_0,v)$.
If $\mathsf{Tr}_{\Sigma^1_{n+2}}(e_1,v)$ and either $\neg\mathsf{Tr}_{\Sigma^1_{n+2}}(e_0,v)$ or $\nu((0,e_0,e_1,v),\allowbreak(1,e_0,e_1,v))$, then $\zeta(e_0,e_1,v)$ holds, and otherwise $\eta(e_0,e_1,v)$ holds, by the same definitions.
This is the argument of~\cite[4B.10]{Mos09}, and the proof for $\Pi^1_{n+1}$-quasi-norms is the same.
\end{proof}

By (ii) and~\cite[Theorem~3.5]{Ich26c}, in $\mathsf{ZFC}$ the sentence $\Sep{n+1}(\zeta,\eta)$ holds for some $\zeta$ and $\eta$ if and only if $\Red{n+1}(\zeta,\eta)$ holds for some $\zeta$ and $\eta$.
We use $\Sep{n+1}(\zeta,\eta)$, since this is what the proof of Theorem~\ref{thm:sep} needs.

\subsection{Comparison of witnesses}\label{sec:cmp}

We compare witnesses of $\Sigma^1_{n+2}$-formulas using formulas $\zeta$ and $\eta$ as in Definition~\ref{def:sep}(i) and~(ii).
For $\Pi^1_{n+1}$-formulas $\theta(v,X)$ and $\delta(v,Y)$ with no other free variables, let $e_0:=\gn{\delta(v,(X)_1)}$ and $e_1:=\gn{\theta(v,(X)_0)}$, so that $\ACA$ proves $\mathsf{Tr}_{\Pi^1_{n+1}}(e_0,v,X)\leftrightarrow\delta(v,(X)_1)$ and $\mathsf{Tr}_{\Pi^1_{n+1}}(e_1,v,X)\leftrightarrow\theta(v,(X)_0)$, and put
\begin{align*}
\exists X\theta(v,X)\prec\exists Y\delta(v,Y)&:\equiv\exists X\bigl(\theta(v,X)\land\forall Y\zeta(e_0,e_1,v,X\oplus Y)\bigr),\\
\exists Y\delta(v,Y)\prec\exists X\theta(v,X)&:\equiv\exists Y\bigl(\delta(v,Y)\land\forall X\eta(e_0,e_1,v,X\oplus Y)\bigr).
\end{align*}
These are $\Sigma^1_{n+2}$-formulas of $v$.
Intuitively, $\zeta(e_0,e_1,v,X\oplus Y)$ says that the witness $X$ of $\exists X\theta(v,X)$ comes before the witness $Y$ of $\exists Y\delta(v,Y)$, and $\eta(e_0,e_1,v,X\oplus Y)$ says the converse.
So $\prec$ is defined for the ordered pair of $\theta$, coded by $e_1$, and $\delta$, coded by $e_0$: the comparison with $\exists X\theta(v,X)$ on the left uses $\zeta$, and the one with $\exists Y\delta(v,Y)$ on the left uses $\eta$.
Since $\Sep{n+1}(\zeta,\eta)$ is symmetric under exchanging $\zeta$ and $\eta$ together with $e_0$ and $e_1$, the two comparisons play symmetric roles, and we use the same symbol $\prec$ for both.
In the comparison of witnesses of $\Sigma_1$-sentences, and in that of~\cite[Definition~3.1]{Ich26} by well-orderings, ties are decided in favour of one side; the two sides are treated differently only in Theorem~\ref{thm:asym}.

\begin{proposition}\label{prop:cmp}
Let $\sigma(v)\equiv\exists X\theta(v,X)$ and $\tau(v)\equiv\exists Y\delta(v,Y)$ be as above.
Then $\ACA$ proves (i), and $\ACA+\Sep{n+1}(\zeta,\eta)$ proves (ii)--(iv).
\begin{enumerate}[label=(\roman*)]
\item $\sigma(v)\prec\tau(v)\to\sigma(v)$, and $\tau(v)\prec\sigma(v)\to\tau(v)$.
\item $\sigma(v)\land\neg\tau(v)\to\sigma(v)\prec\tau(v)$, and $\tau(v)\land\neg\sigma(v)\to\tau(v)\prec\sigma(v)$.
\item $\neg(\sigma(v)\prec\tau(v)\land\tau(v)\prec\sigma(v))$.
\item If $Y$ witnesses $\tau(v)$ and $\M\models\sigma(v)\prec\tau(v)$ for a $\beta_n$-model $\M$ of $\ACA+\Sep{n+1}(\zeta,\eta)$ containing $Y$, then $\sigma(v)$.
\end{enumerate}
\end{proposition}

\begin{proof}
(i) This is immediate from the definitions.

(ii) If $\theta(v,X)$ and $\neg\delta(v,Y)$ for every $Y$, then $\mathsf{Tr}_{\Pi^1_{n+1}}(e_1,v,X\oplus Y)$ holds and $\mathsf{Tr}_{\Pi^1_{n+1}}(e_0,v,X\oplus Y)$ fails for every $Y$, so $\zeta(e_0,e_1,v,X\oplus Y)$ holds for every $Y$ by $\Sep{n+1}(\zeta,\eta)$.
The second claim is symmetric.

(iii) If $X$ witnesses $\sigma(v)\prec\tau(v)$ and $Y$ witnesses $\tau(v)\prec\sigma(v)$, then $\zeta(e_0,e_1,v,X\oplus Y)$ and $\eta(e_0,e_1,v,X\oplus Y)$, contradicting $\Sep{n+1}(\zeta,\eta)$.

(iv) Take a set $X$ of $\M$ with $\M\models(\theta(v,X)\land\forall Y'\zeta(e_0,e_1,v,X\oplus Y'))$, so that $\M\models\zeta(e_0,e_1,v,X\oplus Y)$, and suppose $\neg\theta(v,X)$.
Then $\mathsf{Tr}_{\Pi^1_{n+1}}(e_0,v,X\oplus Y)$ holds and $\mathsf{Tr}_{\Pi^1_{n+1}}(e_1,v,X\oplus Y)$ fails, so $\eta(e_0,e_1,v,X\oplus Y)$ holds by $\Sep{n+1}(\zeta,\eta)$, and $\M\models\eta(e_0,e_1,v,X\oplus Y)$ by downward absoluteness (Proposition~\ref{prop:beta}(iii)).
This contradicts $\M\models\Sep{n+1}(\zeta,\eta)$.
Hence $\theta(v,X)$, and so $\sigma(v)$.
\end{proof}

Items (i)--(iii) are the analogues of the properties of the witness comparison of $\Sigma_1$-sentences used in the FGH theorem (see~\cite[Lemma~1.3]{Lin03} and~\cite[Definition~1.3]{Kur23}), and for $n=0$ they correspond to~\cite[Proposition~3.2(i)--(iv)]{Ich26}.
In the FGH theorem, the exclusivity (iii) is used inside the theory.
In the proof of Theorem~\ref{thm:sep} below, $\sigma(v)\prec\tau(v)$ is known only inside a $\beta_n$-model $\M$, and its witness $X$ there need not satisfy $\theta$ outside $\M$; (iv) uses the exclusivity of $\zeta$ and $\eta$ inside $\M$ instead, as~\cite[Proposition~3.2(v)]{Ich26} uses the comparability of well-orderings inside an $\omega$-model.

Theorem~\ref{thm:sep} uses only Proposition~\ref{prop:cmp}.
Theorem~\ref{thm:low} below needs a comparison of sentences that is also total, which $\prec$ need not be; we now explain where totality comes from, and Table~\ref{tab:cmp} summarizes which of the formal versions give which comparisons.

\begin{table}[t]
\centering
\renewcommand{\arraystretch}{1.2}
\begin{tabular}{>{\raggedright\arraybackslash}p{3cm}|>{\raggedright\arraybackslash}p{4.7cm}|>{\raggedright\arraybackslash}p{4.7cm}}
comparison & pairs of witnesses:\newline $\Pi^1_{n+1}$-formulas with a set variable & sentences:\newline $\Sigma^1_{n+2}$-formulas\\
\hline
covering and exclusive & $\Sep{n+1}(\zeta,\eta)$ & $\prec$ (Proposition~\ref{prop:cmp}(i)--(iii))\\
exclusive and total & $\Red{n+1}(\zeta,\eta)$ & $\SRed{n+2}(\zeta,\eta)$\\
given by a quasi-norm $\nu$ & $\le^*_\nu$ and $<^*_\nu$ (Proposition~\ref{prop:formal}(iii)) & $\prec$ with $\le^*_\nu$ and $<^*_\nu$ (Lemma~\ref{lem:norms}(ii))
\end{tabular}
\caption{Formal versions of the structural properties and the comparisons they yield (Section~\ref{sec:cmp}); in the third row, $\nu$ is a $\Pi^1_{n+1}$-quasi-norm on the witnesses, and the comparison of sentences is total where least witnesses exist. Theorem~\ref{thm:sep} uses the comparison of sentences in the first row, and Theorem~\ref{thm:low} the one in the second.}
\label{tab:cmp}
\end{table}

The comparison $\prec$ involves two levels.
The formulas $\zeta$ and $\eta$ compare the $\Pi^1_{n+1}$-relations $\theta(v,(X)_0)$ and $\delta(v,(X)_1)$ of $v$ and $X$, that is, a witness of $\sigma(v)$ with a witness of $\tau(v)$; after intersecting them with these relations, $\Sep{n+1}(\zeta,\eta)$ makes this a covering and exclusive comparison.
The definition of $\prec$ adds one existential set quantifier and gives a comparison of the $\Sigma^1_{n+2}$-relations $\sigma(v)$ and $\tau(v)$ of $v$; in the terms of Definition~\ref{def:comparison}, Proposition~\ref{prop:cmp}(i)--(iii) say that it is again covering and exclusive, as in~\cite{Ich26c}.
Totality need not carry over, even if $\Red{n+1}(\zeta,\eta)$ holds: if $\theta$ and $\delta$ hold for all sets, a pair $\zeta$, $\eta$ with $\Red{n+1}(\zeta,\eta)$ may compare $X$ and $Y$ by whether $0\in X\leftrightarrow0\in Y$, and then neither $\sigma(v)\prec\tau(v)$ nor $\tau(v)\prec\sigma(v)$ holds.
It carries over if the witnesses are compared by a quasi-norm and least witnesses exist.
Let $\nu$ be a $\Pi^1_{n+1}$-quasi-norm in a theory $T$ (Definition~\ref{def:norm}) on the $\Pi^1_{n+1}$-formula $(b=0\land\theta(v,X))\lor(b=1\land\delta(v,X))$ of the tuple $(b,v,X)$.
The formulas $(0,v,X)\le^*_\nu(1,v,Y)$ and $(1,v,Y)<^*_\nu(0,v,X)$ form an exclusive and total comparison of $\theta(v,X)$ and $\delta(v,Y)$ as relations of $v$, $X$ and $Y$, as in Proposition~\ref{prop:formal}(iii), and using them in place of $\zeta(e_0,e_1,v,X\oplus Y)$ and $\eta(e_0,e_1,v,X\oplus Y)$ in the definition of $\prec$ gives the $\Sigma^1_{n+2}$-formulas
\begin{align*}
&\exists X\bigl(\theta(v,X)\land\forall Y\,(0,v,X)\le^*_\nu(1,v,Y)\bigr),\\
&\exists Y\bigl(\delta(v,Y)\land\forall X\,(1,v,Y)<^*_\nu(0,v,X)\bigr).
\end{align*}
These compare least witnesses, where a \emph{least witness} for $v$ is a tuple $(b,v,X)$ satisfying $(b=0\land\theta(v,X))\lor(b=1\land\delta(v,X))$ with $(b,v,X)\le^*_\nu(b',v,Y)$ for all $b'$ and $Y$.
They form an exclusive comparison of $\sigma(v)$ and $\tau(v)$, which is total at every $v$ that has a least witness: if some least witness for $v$ has $b=0$, the first holds, and otherwise a least witness $(1,v,Y)$ witnesses the second.
Since well-foundedness is expressed by the absence of descending sequences, $T$ need not prove that least witnesses exist.
It does if $T$ extends $\Sigma^1_{n+2}\text{-}\mathsf{DC}_0$, by the proof of Lemma~\ref{lem:norms}(ii), and then the two formulas are $T$-provably equivalent to $(0,v)\le^*_{\nu'}(1,v)$ and $(1,v)<^*_{\nu'}(0,v)$ for a $\Sigma^1_{n+2}$-quasi-norm $\nu'$ in $T$ on $(b=0\land\sigma(v))\lor(b=1\land\tau(v))$~\cite[4B.3]{Mos09}; so $T$ proves that they form an exclusive and total comparison of $\sigma(v)$ and $\tau(v)$, again as in Proposition~\ref{prop:formal}(iii).
For $\Sigma_1$-sentences, with the order of the natural numbers as the quasi-norm, this is the comparison of least witnesses in the FGH theorem.

These distinctions concern given formulas $\zeta$ and $\eta$ and provability in second-order arithmetic.
In $\mathsf{ZFC}$, if $\Sep{n+1}(\zeta,\eta)$ holds for some $\zeta$ and $\eta$, then $\Pi^1_{n+1}$ is normed, and hence so is $\Sigma^1_{n+2}$~\cite[Theorems~3.5, B and~C]{Ich26c}; so all the comparisons in Table~\ref{tab:cmp} are then available for suitable formulas.

\subsection{The FGH theorem}\label{sec:fgh}

We apply these comparisons with $\beta_n\mathsf{Prf}_T(v,Y)$ as $\delta(v,Y)$: for a sentence $\rho$ we write $\exists X\theta(X)\prec\Box_T\rho$ for $\exists X\theta(X)\prec\exists Y\beta_n\mathsf{Prf}_T(v,Y)$ with $\gn{\rho}$ substituted for $v$.
Here a formula $\theta(X)$ in which $v$ does not occur is regarded as a formula $\theta(v,X)$.

\begin{theorem}[FGH theorem for $\beta_n$-model reflection]\label{thm:sep}
Let $n\ge0$, let $\zeta$ and $\eta$ be as in Definition~\ref{def:sep}(i), and put $T:=\ACA+\Sep{n+1}(\zeta,\eta)$.
Then for every $\Pi^1_{n+2}$-sentence $\varphi$ there is a $\Pi^1_{n+2}$-sentence $\psi$, obtained primitive recursively from $\varphi$, such that
\[
\ACA\vdash\bRFN n(T+\psi)\leftrightarrow\bRFN n(T)\land\varphi.
\]
In particular, $\beta_n$-model reflection is invertible on the cone above every $\Pi^1_{n+2}$-sentence $\chi$ with $\ACA+\chi\vdash\bRFN n(T)$.
\end{theorem}

\begin{proof}
Write $\neg\varphi$ as $\exists X\theta(X)$ with $\theta$ a $\Pi^1_{n+1}$-formula.
By the diagonal lemma there is a $\Sigma^1_{n+2}$-sentence $\rho$ such that
\begin{equation}\label{eq:fixsep}
\ACA\vdash\rho\leftrightarrow(\neg\varphi\prec\Box_T\rho).
\end{equation}
Put $\psi:\equiv\neg\rho$.
By Proposition~\ref{prop:rfn}(i), $\ACA$ proves $\bRFN n(T)\to\Sep{n+1}(\zeta,\eta)$, and clearly also $\bRFN n(T+\psi)\to\bRFN n(T)$.
So, by Proposition~\ref{prop:P}(i), it suffices to prove the following two claims.

\resetclaims
\begin{claim}
$\ACA+\Sep{n+1}(\zeta,\eta)\vdash\neg\varphi\to\Box_T\rho$.
\end{claim}

\begin{claimproof}
We argue in $\ACA+\Sep{n+1}(\zeta,\eta)$ and assume $\neg\varphi$.
If $\neg\Box_T\rho$, then $\neg\varphi\prec\Box_T\rho$ by Proposition~\ref{prop:cmp}(ii), so $\rho$ by~\eqref{eq:fixsep}, and $\Box_T\rho$ by Proposition~\ref{prop:P}(ii), a contradiction.
\end{claimproof}

\begin{claim}
$\ACA+\bRFN n(T)\vdash\Box_T\rho\to\neg\varphi$.
\end{claim}

\begin{claimproof}
We argue in $\ACA+\bRFN n(T)$, which proves $\Sep{n+1}(\zeta,\eta)$, and let $Y$ witness $\Box_T\rho$.
Let $\M$ be a $\beta_n$-model of $T$ containing $Y$.
Then $\M\models\rho$, so $\M\models\neg\varphi\prec\Box_T\rho$ by~\eqref{eq:fixsep}, and $\neg\varphi$ by Proposition~\ref{prop:cmp}(iv).
\end{claimproof}

The last assertion of the theorem follows, since $T+\psi$ is $\ACA+(\Sep{n+1}(\zeta,\eta)\land\psi)$.
\end{proof}

By Proposition~\ref{prop:P}(i) for $\rho$ and for $\bot$, Theorem~\ref{thm:sep} says that for every $\Sigma^1_{n+2}$-sentence $\sigma$ there is a $\Sigma^1_{n+2}$-sentence $\rho$ with
\[
\ACA\vdash\Box_T\rho\leftrightarrow\sigma\lor\Box_T\bot.
\]
This is the Friedman--Goldfarb--Harrington (FGH) theorem $\mathsf{PA}\vdash\mathrm{Pr}(\gn{\rho})\leftrightarrow\sigma\lor\mathrm{Pr}(\gn{\bot})$ for $\Sigma_1$-sentences $\sigma$ and the provability predicates $\mathrm{Pr}$ of consistent computably enumerable extensions of $\mathsf{PA}$ (see Smory\'nski~\cite[p.~366]{Smo81}, Visser~\cite[Theorem~4.1]{Vis84} and Lindstr\"om~\cite[Exercise~2.26(a)]{Lin03}), with $\mathrm{Pr}$ replaced by $\Box_T$, and the proof above follows that of the FGH theorem, as in~\cite[Section~3]{Ich26}, using Proposition~\ref{prop:cmp} instead of the properties of the witness comparison of $\Sigma_1$-sentences.
For even $n$, the comparing formulas $\zeta$ and $\eta$ were first obtained by an argument of Spector--Gandy type, comparing two witnesses $X$ and $Y$ in the canonical well-ordering of the inner model $M_n(X\oplus Y)$ over $X\oplus Y$ with $n$ Woodin cardinals (see Section~\ref{sec:univ}); the formulation above, through the second separation property, uses only the structure theory of the projective pointclasses.

The proof is uniform in a set parameter, as in the remark after the proof of~\cite[Theorem~1.1]{Ich26}.

\begin{proposition}\label{prop:sepunif}
Let $n\ge0$, let $\zeta$ and $\eta$ be as in Definition~\ref{def:sep}(i), and put $T:=\ACA+\Sep{n+1}(\zeta,\eta)$.
Then for every $\Pi^1_{n+2}$-formula $\varphi(Z)$ with no free variables other than $Z$ there is a $\Pi^1_{n+2}$-formula $\psi(Z)$ with no free variables other than $Z$ such that
\[
\ACA\vdash\forall Z\bigl(\bRFN n(T+\psi(\dot Z))\leftrightarrow\bRFN n(T)\land\varphi(Z)\bigr).
\]
In particular, $\beta_n$-model reflection is uniformly invertible on the cone above every $\Pi^1_{n+2}$-formula $\chi(Z)$ with no free variables other than $Z$ such that $\ACA\vdash\forall Z(\chi(Z)\to\bRFN n(T))$.
\end{proposition}

\begin{proof}
Write $\neg\varphi(Z)$ as $\exists X\theta(X,Z)$ with $\theta$ a $\Pi^1_{n+1}$-formula.
Let $\mathsf{Sat}(\M,x,Z)$ be the relativization to $\M$ of $\mathsf{Tr}_{\Pi^1_{n+3}}(x,Z)$, let $\beta_n\mathsf{Prf}_T(x,Y,Z)$ be the formula
\[
\forall\M\bigl((Y,Z\in\M\land\M\text{ is a }\beta_n\text{-model}\land\M\models T)\to\mathsf{Sat}(\M,x,Z)\bigr),
\]
and let $\beta_n\mathsf{Pr}_T(x,Z)$ be $\exists Y\beta_n\mathsf{Prf}_T(x,Y,Z)$.
For a formula $\sigma(Z)$ we write $\Box_T\sigma(Z)$ for $\beta_n\mathsf{Pr}_T(\gn{\sigma},Z)$; then Proposition~\ref{prop:P} holds for $\Sigma^1_{n+2}$-formulas $\sigma(Z)$ with no free variables other than $Z$, with $\bRFN n(T+\neg\sigma(\dot Z))$ on the right-hand side of Proposition~\ref{prop:P}(i), by the same proof.
Let $e_0:=\gn{\beta_n\mathsf{Prf}_T(v,(X)_1,(X)_2)}$ and $e_1:=\gn{\theta((X)_0,(X)_2)}$, and put
\[
\exists X\theta(X,Z)\prec\exists Y\beta_n\mathsf{Prf}_T(v,Y,Z):\equiv\exists X\bigl(\theta(X,Z)\land\forall Y\zeta(e_0,e_1,v,X\oplus Y\oplus Z)\bigr),
\]
and similarly for $\exists Y\beta_n\mathsf{Prf}_T(v,Y,Z)\prec\exists X\theta(X,Z)$ with $\eta$.
Proposition~\ref{prop:cmp} holds for these formulas with the same proof, where in (iv) the model $\M$ contains $Y$ and $Z$.
By the diagonal lemma there is a $\Sigma^1_{n+2}$-formula $\rho(Z)$ with
\[
\ACA\vdash\forall Z\bigl(\rho(Z)\leftrightarrow(\neg\varphi(Z)\prec\Box_T\rho(Z))\bigr),
\]
where the right-hand side is the comparison above with $\gn{\rho}$ substituted for $v$.
Put $\psi(Z):\equiv\neg\rho(Z)$.
The proof of Theorem~\ref{thm:sep}, with a $\beta_n$-model of $T$ containing $Y$ and $Z$ in its second part, gives
\[
\ACA\vdash\forall Z\bigl(\bRFN n(T+\psi(\dot Z))\leftrightarrow\bRFN n(T)\land\varphi(Z)\bigr).
\]
The last claim follows, since $\bRFN n(T+\psi(\dot Z))$ is $\bRFN n(\ACA+\Sep{n+1}(\zeta,\eta)\land\psi(\dot Z))$.
\end{proof}

\begin{corollary}\label{cor:sep}
Let $n\ge0$, let $\zeta$ and $\eta$ be as in Definition~\ref{def:sep}(i), and put $\chi_{\zeta,\eta}:\equiv\bRFN n(\ACA+\Sep{n+1}(\zeta,\eta))$.
Then $\beta_n$-model reflection is invertible on the cone above the $\Pi^1_{n+2}$-sentence $\chi_{\zeta,\eta}$, and $\Sigma^1_{n+1}\text{-}\mathsf{DC}_0\vdash\chi_{\zeta,\eta}\leftrightarrow\Sep{n+1}(\zeta,\eta)$.
In particular, $\chi_{\zeta,\eta}$ is consistent if $\Sigma^1_{n+1}\text{-}\mathsf{DC}_0+\Sep{n+1}(\zeta,\eta)$ is consistent, and true if and only if $\Sep{n+1}(\zeta,\eta)$ is true.
\end{corollary}

\begin{proof}
The first claim is Theorem~\ref{thm:sep} for $\chi:\equiv\chi_{\zeta,\eta}$.
For the second, the direction from left to right holds in $\ACA$ by Proposition~\ref{prop:rfn}(i).
For the other direction, $\Sigma^1_{n+1}\text{-}\mathsf{DC}_0$ proves $\beta_n$-model reflection for $\Sigma^1_{n+3}$-formulas by Fact~\ref{fact:dc}(iv); applied to the $\Pi^1_{n+2}$-sentence $\ACA\land\Sep{n+1}(\zeta,\eta)$, it gives $\chi_{\zeta,\eta}$.
\end{proof}

\subsection{Reduction and a generalized low form of the FGH theorem}\label{sec:low}

The proof of Theorem~\ref{thm:sep} uses, outside $\Box_T$, only consequences of the $\Pi^1_{n+2}$-sentence $\Sep{n+1}(\zeta,\eta)$, which follows from $\bRFN n(T)$.
If the comparison of $\neg\varphi$ with $\Box_T\rho$ there is moreover total and its totality is available outside $\Box_T$, an argument of the same kind shows that $\psi$ can be chosen with $\bRFN n(T+\psi)\leftrightarrow\bRFN n(T)\land\psi$ in addition to $\bRFN n(T+\psi)\leftrightarrow\bRFN n(T)\land\varphi$.
We call this the \emph{generalized low form} of the FGH theorem, for the reason explained after the theorem.
By Table~\ref{tab:cmp}, such a comparison is given by the sentence $\SRed{n+2}(\zeta,\eta)$ of Definition~\ref{def:sep}(iii), for instance when it comes from a $\Sigma^1_{n+2}$-quasi-norm (Proposition~\ref{prop:formal}(iii)).

\begin{theorem}\label{thm:low}
Let $n\ge0$, let $\zeta(e_0,e_1,v)$ and $\eta(e_0,e_1,v)$ be $\Sigma^1_{n+2}$-formulas with no other free variables, and let $T$ be a finitely axiomatized extension of $\ACA$ that proves $\forall e_0\forall e_1\forall v\neg\bigl(\zeta(e_0,e_1,v)\land\eta(e_0,e_1,v)\bigr)$, the exclusivity part of $\SRed{n+2}(\zeta,\eta)$.
Then for every $\Pi^1_{n+2}$-sentence $\varphi$ there is a $\Pi^1_{n+2}$-sentence $\psi$, obtained primitive recursively from $\varphi$, such that
\begin{align*}
\ACA+\SRed{n+2}(\zeta,\eta)&\vdash\bRFN n(T+\psi)\leftrightarrow\bRFN n(T)\land\varphi,\\
\ACA+\SRed{n+2}(\zeta,\eta)&\vdash\bRFN n(T+\psi)\leftrightarrow\bRFN n(T)\land\psi,\\
\ACA+\SRed{n+2}(\zeta,\eta)&\vdash\varphi\to\psi.
\end{align*}
In particular, $\ACA+\SRed{n+2}(\zeta,\eta)+\bRFN n(T)$ proves $\varphi\leftrightarrow\psi$ and $\psi\leftrightarrow\bRFN n(T+\psi)$.
\end{theorem}

\begin{proof}
Let $\sigma$ be a $\Sigma^1_{n+2}$-sentence logically equivalent to $\neg\varphi$, obtained primitive recursively from $\varphi$.
Let $e_1$ be the code of $\sigma$, regarded as a formula of $v$ in which $v$ does not occur, and let $e_0$ be the code of $\beta_n\mathsf{Pr}_T(v)$, so that $\ACA$ proves $\mathsf{Tr}_{\Sigma^1_{n+2}}(e_1,v)\leftrightarrow\sigma$ and $\mathsf{Tr}_{\Sigma^1_{n+2}}(e_0,v)\leftrightarrow\beta_n\mathsf{Pr}_T(v)$.
By the diagonal lemma there is a $\Sigma^1_{n+2}$-sentence $\rho$ such that
\begin{equation}\label{eq:fixlow}
\ACA\vdash\rho\leftrightarrow\zeta(e_0,e_1,\gn{\rho}).
\end{equation}
Put $\psi:\equiv\neg\rho$.
By Proposition~\ref{prop:P}(i), $\ACA$ proves $\neg\Box_T\rho\leftrightarrow\bRFN n(T+\psi)$ and $\neg\Box_T\bot\leftrightarrow\bRFN n(T)$.
So, taking negations, it suffices to show that $\ACA+\SRed{n+2}(\zeta,\eta)$ proves $\Box_T\rho\leftrightarrow\sigma\lor\Box_T\bot$, $\Box_T\rho\leftrightarrow\rho\lor\Box_T\bot$ and $\rho\to\sigma$.
We argue in $\ACA+\SRed{n+2}(\zeta,\eta)$ and show three implications.

\resetclaims
\begin{claim}
$\rho\to\sigma$.
\end{claim}

\begin{claimproof}
By the first conjunct of $\SRed{n+2}(\zeta,\eta)$, $\zeta(e_0,e_1,\gn{\rho})$ implies $\mathsf{Tr}_{\Sigma^1_{n+2}}(e_1,\gn{\rho})$, that is, $\sigma$; so the claim follows by~\eqref{eq:fixlow}.
\end{claimproof}

\begin{claim}
$\sigma\to\Box_T\rho$.
\end{claim}

\begin{claimproof}
Assume $\sigma$, and suppose $\neg\Box_T\rho$.
By the last conjunct of $\SRed{n+2}(\zeta,\eta)$, since $\mathsf{Tr}_{\Sigma^1_{n+2}}(e_1,\gn{\rho})$ holds, $\zeta(e_0,e_1,\gn{\rho})\lor\eta(e_0,e_1,\gn{\rho})$, and $\eta(e_0,e_1,\gn{\rho})$ would give $\mathsf{Tr}_{\Sigma^1_{n+2}}(e_0,\gn{\rho})$, that is, $\Box_T\rho$.
So $\zeta(e_0,e_1,\gn{\rho})$, hence $\rho$ by~\eqref{eq:fixlow}, and $\Box_T\rho$ by Proposition~\ref{prop:P}(ii), a contradiction.
\end{claimproof}

\begin{claim}
$\Box_T\rho\land\neg\Box_T\bot\to\rho$.
\end{claim}

\begin{claimproof}
Assume $\Box_T\rho$ and $\neg\Box_T\bot$, and suppose $\neg\rho$.
Then $\neg\zeta(e_0,e_1,\gn{\rho})$ by~\eqref{eq:fixlow}.
Since $\mathsf{Tr}_{\Sigma^1_{n+2}}(e_0,\gn{\rho})$ holds, $\eta(e_0,e_1,\gn{\rho})$ follows from the last conjunct of $\SRed{n+2}(\zeta,\eta)$.
As this is a $\Sigma^1_{n+2}$-sentence, Proposition~\ref{prop:P}(ii) gives $\Box_T\eta(e_0,e_1,\gn{\rho})$.
Since $T$ proves $\forall e_0\forall e_1\forall v\neg\bigl(\zeta(e_0,e_1,v)\land\eta(e_0,e_1,v)\bigr)$, \eqref{eq:fixlow} gives $T\vdash\eta(e_0,e_1,\gn{\rho})\to\neg\rho$.
By the derivability conditions after Proposition~\ref{prop:P}, $\Box_T\eta(e_0,e_1,\gn{\rho})$ and $\Box_T\rho$ then give $\Box_T\bot$, a contradiction.
\end{claimproof}

By Proposition~\ref{prop:P}(ii) and the derivability conditions, $\rho$ and $\Box_T\bot$ each imply $\Box_T\rho$; with Claim~3 this gives $\Box_T\rho\leftrightarrow\rho\lor\Box_T\bot$.
Then $\Box_T\rho\leftrightarrow\sigma\lor\Box_T\bot$ follows from Claims~1 and~2.
The last assertion of the theorem follows, since $\bRFN n(T)$ is equivalent to $\neg\Box_T\bot$.
\end{proof}

Theorem~\ref{thm:low} is an analogue of the jump inversion theorems mentioned in Section~\ref{sec:intro}, in which stronger sentences correspond to higher degrees: a sentence $\psi$ corresponds to a degree $\mathbf a$, the sentence $\bRFN n(T+\psi)$ to its jump $\mathbf a'$, and the conjunction with $\bRFN n(T)$ to the join with $\mathbf 0'$.
Friedberg's theorem says that every degree $\mathbf b\ge\mathbf 0'$ is the jump of some degree~\cite{Fri57}, and its usual proof gives a degree $\mathbf a$ with $\mathbf a'=\mathbf a\lor\mathbf 0'=\mathbf b$; such a degree $\mathbf a$, with $\mathbf a'=\mathbf a\lor\mathbf 0'$, is called generalized low, and the class of these degrees is $\mathrm{GL}_1$ in the notation of Jockusch and Posner~\cite{JP78}.
The equivalence $\bRFN n(T+\psi)\leftrightarrow\bRFN n(T)\land\varphi$ of Theorem~\ref{thm:sep} corresponds to $\mathbf a'=\mathbf b$, and Theorem~\ref{thm:low} adds $\bRFN n(T+\psi)\leftrightarrow\bRFN n(T)\land\psi$, which corresponds to $\mathbf a'=\mathbf a\lor\mathbf 0'$.

The same terminology is used by Andrews, Cai, Diamondstone, Lempp and Miller~\cite{ACDLM15} for the degrees of relative provability, which order the true $\Pi^0_2$-sentences by provable implication over a fixed theory, with conjunction as join.
There the jump of a sentence $\psi$ is $\Pi^0_2$-reflection for the theory extended by $\psi$, and $\psi$ is $\mathrm{GL}_1$ if its jump is equivalent to the conjunction of $\psi$ with $\Pi^0_2$-reflection for the theory itself; for instance, the $\Delta^0_2$-sentences, those provably equivalent over the theory to a $\Sigma^0_2$-sentence, are $\mathrm{GL}_1$~\cite[Theorem~4.9]{ACDLM15}.
The second equivalence of Theorem~\ref{thm:low} has this form, with $\beta_n$-model reflection in place of $\Pi^0_2$-reflection.
Their jump inversion theorem~\cite[Theorem~8.3]{ACDLM15} says that every degree above the jump of the least degree is the jump of some degree; this is the analogue of Theorem~\ref{thm:A} for true sentences.
One can check that the sentence constructed in its proof is moreover $\mathrm{GL}_1$, as in the second equivalence of Theorem~\ref{thm:low}.

As in the FGH theorem, the exclusivity of the comparison is used inside $\Box_T$, which is why $T$ need only prove it; the other conjuncts of $\SRed{n+2}(\zeta,\eta)$, which say that $\zeta$ and $\eta$ imply the compared formulas and give a total comparison, are used outside.
Unlike $\Sep{n+1}(\zeta,\eta)$ in Theorem~\ref{thm:sep}, the sentence $\SRed{n+2}(\zeta,\eta)$ used outside is a $\Pi^1_{n+3}$-sentence, so it need not follow from $\bRFN n(T)$, which gives the $\Pi^1_{n+2}$-consequences of $T$ by Proposition~\ref{prop:rfn}(i); accordingly, Theorem~\ref{thm:low} does not yield a consistent cone on which $\beta_n$-model reflection is invertible.

Suppose that $\zeta$ and $\eta$ come from a $\Sigma^1_{n+2}$-quasi-norm as in Proposition~\ref{prop:formal}(iii).
Then the fixed point~\eqref{eq:fixlow} says that $\sigma$ comes no later than $\beta_n\mathsf{Pr}_T(\gn{\rho})$ in the quasi-norm.
If the quasi-norm is moreover obtained from a $\Pi^1_{n+1}$-quasi-norm on witnesses as in Section~\ref{sec:cmp}, \eqref{eq:fixlow} says that $\sigma$ has a witness that comes no later than every witness of $\beta_n\mathsf{Pr}_T(\gn{\rho})$, as in the FGH theorem.

For $\mathsf{PA}$ itself, the comparison of least witnesses of $\Sigma_1$-sentences is provably total in $\mathsf{PA}$.
With this comparison, the same argument gives for every $\Pi_1$-sentence $\varphi$ a $\Pi_1$-sentence $\psi$ such that $\mathsf{PA}$ proves
\begin{align*}
&\mathrm{Con}(\mathsf{PA}+\psi)\leftrightarrow\mathrm{Con}(\mathsf{PA})\land\varphi,\\
&\mathrm{Con}(\mathsf{PA}+\psi)\leftrightarrow\mathrm{Con}(\mathsf{PA})\land\psi,\\
&\varphi\to\psi.
\end{align*}
Over $\mathsf{PA}+\mathrm{Con}(\mathsf{PA})$, the first equivalence reduces to $\mathrm{Con}(\mathsf{PA}+\psi)\leftrightarrow\varphi$, a theorem of Harrington and Friedman~\cite[p.~366]{Smo81}.
The proof in~\cite{Smo81} uses a fixed point of Shepherdson of a different form, and it also gives $\varphi\leftrightarrow\psi$.
In the degrees of relative provability, the consistency operator is called the skip, and the proof of its inversion on $\Pi^0_1$-sentences~\cite[Theorem~8.2]{ACDLM15} gives the first two equivalences for $\Pi_1$-sentences $\varphi$ that imply the consistency of the base theory.

\begin{proposition}\label{prop:lowex}
Each of the following theories proves $\SRed{n+2}(\zeta,\eta)$ for some $\Sigma^1_{n+2}$-formulas $\zeta(e_0,e_1,v)$ and $\eta(e_0,e_1,v)$ with no other free variables.
\begin{enumerate}[label=(\roman*)]
\item $\Pi^1_1\text{-}\mathsf{CA}_0$, if $n=0$.
\item $\Sigma^1_{n+1}\text{-}\mathsf{AC}_0+V=L$, if $n\ge1$.
\item $\Sigma^1_{n+2}\text{-}\mathsf{DC}_0+\Det n$, if $n\ge2$ is even.
\item $\ACA+\Det{n+1}$, if $n\ge2$ is even.
\end{enumerate}
\end{proposition}

The proof applies the proofs of the reduction property in~\cite{Ich26c} to the universal pair.
Since it uses results of Sections~\ref{sec:univ} and~\ref{sec:soa}, we give it at the end of Section~\ref{sec:soa}.

Each of these theories is finitely axiomatizable, using the formulas $\mathsf{Tr}$ of Section~\ref{sec:prelim}, so Theorem~\ref{thm:low} applies to it as $T$, and its conclusions are provable in $\ACA+\SRed{n+2}(\zeta,\eta)$, which is contained in $T$.
The choice $\psi:=\varphi$ does not work: if $T+\bRFN n(T)$ is consistent, as it is when $T$ is true, then it fails for $\varphi:\equiv\bRFN n(T)$, since it would make $T+\bRFN n(T)$ prove $\bRFN n(T+\bRFN n(T))$, and hence its own consistency.
It works if only truth is required: in $\mathsf{ZFC}$, if $T$ is true, then $\psi:=\varphi$ satisfies $\bRFN n(T+\psi)\leftrightarrow\psi$, since every set belongs to a countable $\beta_{n+1}$-model of $T$, in which every true $\Pi^1_{n+2}$-sentence holds.
The same holds provably in a theory that proves $\Sigma^1_{n+2}\text{-}\mathsf{DC}_0$ and a $\Pi^1_{n+3}$-sentence axiomatizing $T$, since $\Sigma^1_{n+2}\text{-}\mathsf{DC}_0$ proves $\beta_{n+1}$-model reflection for $\Sigma^1_{n+4}$-formulas (Fact~\ref{fact:dc}(iv)); for instance, the theory of Proposition~\ref{prop:lowex}(iii) proves $\bRFN n(T+\varphi)\leftrightarrow\varphi$ for $T:=\ACA+\SRed{n+2}(\zeta,\eta)$ and every $\Pi^1_{n+2}$-sentence $\varphi$.

By Proposition~\ref{prop:lowex}(ii), for $n\ge2$ the sentence $\SRed{n+2}(\zeta,\eta)$ holds in $L$, whereas $\beta_n$-model reflection is not invertible on the cone above any $\Pi^1_{n+2}$-sentence that holds in $L$ (Corollary~\ref{cor:L}); for $n=1$, it is not invertible on any consistent cone (Corollary~\ref{cor:cons}).
So a total comparison of $\Sigma^1_{n+2}$-sentences does not give invertibility on a cone, which Theorem~\ref{thm:sep} obtains instead from a comparison of witnesses given by a $\Pi^1_{n+2}$-sentence.
Conversely, in $\mathsf{ZFC}$, if $\Sep{n+1}(\zeta,\eta)$ holds for some $\zeta$ and $\eta$, then $\SRed{n+2}(\zeta',\eta')$ holds for some $\zeta'$ and $\eta'$, by the remarks at the end of Section~\ref{sec:cmp} and Proposition~\ref{prop:struct}(iii).

\subsection{The separation property}\label{sec:sepunif}

Theorem~\ref{thm:sep} assumes the second separation property in the form $\Sep{n+1}(\zeta,\eta)$.
Together with choice, it gives the separation property in the form used in reverse mathematics, where $\Sigma^1_1\text{-}\mathsf{Sep}$ is equivalent to $\ATR$ over $\mathsf{RCA}_0$~\cite[Theorem~V.5.1]{Sim09}.
With the choice given by Corollary~\ref{cor:necessary}, this shows that every sentence in the cones given by Theorem~\ref{thm:sep} proves $\Sigma^1_{n+1}\text{-}\mathsf{Sep}$ over $\ACA$, and for $n=0$ proves $\ATR$ (Corollary~\ref{cor:sepax}).

\begin{definition}\label{def:sepscheme}
For $n\ge0$, $\Sigma^1_{n+1}\text{-}\mathsf{Sep}$ is the scheme
\[
\forall k\neg(\sigma_0(k)\land\sigma_1(k))\to\exists S\forall k\bigl((\sigma_0(k)\to k\in S)\land(\sigma_1(k)\to k\notin S)\bigr)
\]
for $\Sigma^1_{n+1}$-formulas $\sigma_0(k)$ and $\sigma_1(k)$ in which $S$ does not occur.
\end{definition}

\begin{proposition}\label{prop:sepax}
Let $n\ge0$, and let $\zeta$ and $\eta$ be as in Definition~\ref{def:sep}(i).
Then $\Sigma^1_{n+1}\text{-}\mathsf{AC}_0+\Sep{n+1}(\zeta,\eta)\vdash\Sigma^1_{n+1}\text{-}\mathsf{Sep}$.
\end{proposition}

\begin{proof}
By pairing, it suffices to consider $\Sigma^1_{n+1}$-formulas $\sigma_0(k,P)$ and $\sigma_1(k,P)$ with no free variables other than $k$ and $P$.
Let $e_0$ and $e_1$ be the codes of $\neg\sigma_0(v,X)$ and $\neg\sigma_1(v,X)$, and write $\neg\zeta(e_0,e_1,k,P)$ as $\exists Y\zeta'(k,Y,P)$ and $\neg\eta(e_0,e_1,k,P)$ as $\exists Y\eta'(k,Y,P)$ with $\Pi^1_n$-formulas $\zeta'$ and $\eta'$.
We argue in $\Sigma^1_{n+1}\text{-}\mathsf{AC}_0+\Sep{n+1}(\zeta,\eta)$ and assume $\forall k\neg(\sigma_0(k,P)\land\sigma_1(k,P))$.
By $\Sep{n+1}(\zeta,\eta)$, for every $k$, $\sigma_0(k,P)$ implies $\zeta(e_0,e_1,k,P)$, $\sigma_1(k,P)$ implies $\eta(e_0,e_1,k,P)$, and $\zeta(e_0,e_1,k,P)$ and $\eta(e_0,e_1,k,P)$ do not both hold.
So for every $k$ there is a set $W$ such that either $(W)_0=\varnothing$ and $\zeta'(k,(W)_1,P)$, or $(W)_0\ne\varnothing$ and $\eta'(k,(W)_1,P)$, and by $\Sigma^1_{n+1}\text{-}\mathsf{AC}_0$ there is a set $W$ such that $(W)_k$ has this property for every $k$.
Put $S:=\{k:((W)_k)_0\ne\varnothing\}$.
If $\sigma_0(k,P)$, then $\zeta'(k,((W)_k)_1,P)$ fails, so $k\in S$; if $\sigma_1(k,P)$, then $\eta'(k,((W)_k)_1,P)$ fails, so $k\notin S$.
\end{proof}

\subsection{\texorpdfstring{Comparison inside a $\beta_n$-model}{Comparison inside a beta\_n-model}}\label{sec:asym}

For $n=0$, \cite[Theorem~1.1]{Ich26} gives invertibility on the cone above $\ATR$, which is $\ACA$-provably equivalent to $\omega\mathsf{RFN}(\ACA+\mathsf I)$ for a $\Pi^1_2$-sentence $\mathsf I$~\cite[Theorem~5.1]{Ich26}.
There, instead of the second separation property, a witness is compared with a fixed well-ordering in a suitable $\omega$-model~\cite[Proposition~2.3]{Ich26}.
We now give a common form of the two arguments, in which the comparing formulas need to be exclusive only inside one $\beta_n$-model for each witness of provability.
\begin{definition}\label{def:covexcl}
Let $T$ be a finitely axiomatized extension of $\ACA$, and let $\mu(e,v,X,Y)$ and $\nu(e,v,X,Y)$ be $\Pi^1_{n+1}$-formulas with no other free variables.
\begin{enumerate}[label=(\roman*)]
\item $\mathsf{Cov}_T(\mu,\nu)$ is the sentence
\[
\begin{aligned}
\forall e\forall v\forall X\forall Y\bigl[&\bigl(\mathsf{Tr}_{\Pi^1_{n+1}}(e,v,X)\land\neg\beta_n\mathsf{Prf}_T(v,Y)\to\mu(e,v,X,Y)\bigr)\land{}\\
&\bigl(\beta_n\mathsf{Prf}_T(v,Y)\land\neg\mathsf{Tr}_{\Pi^1_{n+1}}(e,v,X)\to\nu(e,v,X,Y)\bigr)\bigr].
\end{aligned}
\]
\item $\mathsf{Excl}_T(\mu,\nu)$ is the sentence
\[
\begin{aligned}
\forall e\forall v\forall Y\bigl[\beta_n\mathsf{Prf}_T(v,Y)\to\exists\M\bigl(&Y\in\M\land\M\text{ is a }\beta_n\text{-model of }T\land{}\\
&(\forall X\in\M)\,\M\not\models(\mu(e,v,X,Y)\land\nu(e,v,X,Y))\bigr)\bigr].
\end{aligned}
\]
\end{enumerate}
\end{definition}

Both are $\Pi^1_{n+2}$-sentences.
The sentence $\mathsf{Cov}_T(\mu,\nu)$ says that $\mu$ and $\nu$ cover the differences of the relations $\mathsf{Tr}_{\Pi^1_{n+1}}(e,v,X)$ and $\beta_n\mathsf{Prf}_T(v,Y)$, as the first two conjuncts of $\Sep{n+1}(\zeta,\eta)$ do, and $\mathsf{Excl}_T(\mu,\nu)$ replaces the exclusivity of $\zeta$ and $\eta$, the third conjunct, by exclusivity inside one $\beta_n$-model of $T$ for each witness $Y$ of provability.

\begin{theorem}\label{thm:asym}
Let $n\ge0$, and let $T$, $\mu$ and $\nu$ be as in Definition~\ref{def:covexcl}, such that $T$ proves $\mathsf{Cov}_T(\mu,\nu)$.
Then for every $\Pi^1_{n+2}$-sentence $\varphi$ there is a $\Pi^1_{n+2}$-sentence $\psi$, obtained primitive recursively from $\varphi$, such that
\begin{align*}
\ACA&\vdash\bRFN n(T+\psi)\to\varphi,\\
\ACA+\mathsf{Excl}_T(\mu,\nu)&\vdash\varphi\to\bRFN n(T+\psi).
\end{align*}
In particular, $\beta_n$-model reflection is invertible on the cone above every $\Pi^1_{n+2}$-sentence $\chi$ with $\ACA+\chi\vdash\mathsf{Excl}_T(\mu,\nu)$.
\end{theorem}

\begin{proof}
Write $\neg\varphi$ as $\exists X\theta(X)$ with $\theta$ a $\Pi^1_{n+1}$-formula, and let $e$ be the code of $\theta(X)$ as a formula of $v$ and $X$, so that $\ACA\vdash\mathsf{Tr}_{\Pi^1_{n+1}}(e,v,X)\leftrightarrow\theta(X)$.
By the diagonal lemma there is a $\Sigma^1_{n+2}$-sentence $\rho$ such that
\[
\ACA\vdash\rho\leftrightarrow\exists X\bigl(\theta(X)\land\forall Y\mu(e,\gn{\rho},X,Y)\bigr).
\]
Put $\psi:\equiv\neg\rho$.
Since $T$ proves the $\Pi^1_{n+2}$-sentence $\mathsf{Cov}_T(\mu,\nu)$, $\ACA\vdash\bRFN n(T)\to\mathsf{Cov}_T(\mu,\nu)$ by Proposition~\ref{prop:rfn}(i), and clearly $\ACA\vdash\bRFN n(T+\psi)\to\bRFN n(T)$.
Moreover, $\ACA\vdash\mathsf{Excl}_T(\mu,\nu)\to\bRFN n(T)$, since $\beta_n\mathsf{Prf}_T(\gn{0=0},Y)$ holds for every $Y$.
So, by Proposition~\ref{prop:P}(i), it suffices to prove the following two claims.

\resetclaims
\begin{claim}
$\ACA+\mathsf{Cov}_T(\mu,\nu)\vdash\neg\varphi\to\Box_T\rho$.
\end{claim}

\begin{claimproof}
We argue in $\ACA+\mathsf{Cov}_T(\mu,\nu)$.
Assume $\theta(X)$ and $\neg\Box_T\rho$.
Then, for every $Y$, we have $\neg\beta_n\mathsf{Prf}_T(\gn{\rho},Y)$, so $\mathsf{Cov}_T(\mu,\nu)$ gives $\mu(e,\gn{\rho},X,Y)$; hence $\rho$ holds, and so $\Box_T\rho$ by Proposition~\ref{prop:P}(ii), a contradiction.
\end{claimproof}

\begin{claim}
$\ACA+\mathsf{Cov}_T(\mu,\nu)+\mathsf{Excl}_T(\mu,\nu)\vdash\Box_T\rho\to\neg\varphi$.
\end{claim}

\begin{claimproof}
We argue in $\ACA+\mathsf{Cov}_T(\mu,\nu)+\mathsf{Excl}_T(\mu,\nu)$.
Let $\beta_n\mathsf{Prf}_T(\gn{\rho},Y)$, and let $\M$ be as in $\mathsf{Excl}_T(\mu,\nu)$ for $e$, $\gn{\rho}$ and $Y$.
Since $\M$ is a $\beta_n$-model of $T$ containing $Y$, we have $\M\models\rho$, so there is a set $X$ of $\M$ with $\M\models\theta(X)$ and $\M\models\mu(e,\gn{\rho},X,Y)$.
Suppose $\neg\theta(X)$.
Then $\nu(e,\gn{\rho},X,Y)$ by $\mathsf{Cov}_T(\mu,\nu)$, and $\M\models\nu(e,\gn{\rho},X,Y)$ by downward absoluteness (Proposition~\ref{prop:beta}(iii)), contradicting the choice of $\M$.
Hence $\theta(X)$, and so $\neg\varphi$.
\end{claimproof}

The last assertion of the theorem follows, since $T+\psi$ is $\ACA+\psi'$ for a sentence $\psi'$.
\end{proof}

Theorem~\ref{thm:asym} contains Theorem~\ref{thm:sep} and, for $n=0$, \cite[Theorem~1.1]{Ich26}.
For the former, let $\zeta$ and $\eta$ be as in Theorem~\ref{thm:sep}, put $T:=\ACA+\Sep{n+1}(\zeta,\eta)$, let $e_0^*$ and $e_1^*$ be the codes of the formulas $\beta_n\mathsf{Prf}_T((v)_1,(X)_1)$ and $\mathsf{Tr}_{\Pi^1_{n+1}}((v)_0,(v)_1,(X)_0)$ of $v$ and $X$, and put
\begin{align*}
\mu(e,v,X,Y)&:\equiv\zeta(e_0^*,e_1^*,\langle e,v\rangle,X\oplus Y),\\
\nu(e,v,X,Y)&:\equiv\eta(e_0^*,e_1^*,\langle e,v\rangle,X\oplus Y).
\end{align*}
For the latter, let $n=0$ and $T:=\ACA$.
By the Kleene normal form theorem~\cite[Lemmas~V.1.3 and~V.1.4]{Sim09}, there are arithmetical formulas defining linear orderings $L_{e,v,X}$ and $K_{v,Y}$ from the displayed variables such that $\ACA$ proves $\mathsf{Tr}_{\Pi^1_1}(e,v,X)\leftrightarrow\mathrm{WO}(L_{e,v,X})$ and $\beta_0\mathsf{Prf}_{\ACA}(v,Y)\leftrightarrow\mathrm{WO}(K_{v,Y})$.
For linear orders $K$ and $L$, write $K\lhd L$ if $K$ is isomorphic to a proper initial segment of $L$, and $K\unlhd L$ if $K$ is isomorphic to an initial segment of $L$, and put
\begin{align*}
\mu'(e,v,X,Y)&:\equiv\mathrm{WO}(L_{e,v,X})\land\neg(K_{v,Y}\lhd L_{e,v,X}),\\
\nu'(e,v,X,Y)&:\equiv\mathrm{WO}(K_{v,Y})\land\neg(L_{e,v,X}\unlhd K_{v,Y}).
\end{align*}

\begin{proposition}\label{prop:asym}
Let $\zeta$, $\eta$, $\mu$, $\nu$, $\mu'$ and $\nu'$ be as defined after Theorem~\ref{thm:asym}.
\begin{enumerate}[label=(\roman*)]
\item For $T:=\ACA+\Sep{n+1}(\zeta,\eta)$, $T$ proves $\mathsf{Cov}_T(\mu,\nu)$, and $\ACA\vdash\mathsf{Excl}_T(\mu,\nu)\leftrightarrow\bRFN n(T)$.
\item For $n=0$ and $T:=\ACA$, $\ACA$ proves $\mathsf{Cov}_{\ACA}(\mu',\nu')$, and $\ATR$ proves $\mathsf{Excl}_{\ACA}(\mu',\nu')$.
\end{enumerate}
\end{proposition}

\begin{proof}
(i) Since $\ACA$ proves $\mathsf{Tr}_{\Pi^1_{n+1}}(e_0^*,\langle e,v\rangle,X\oplus Y)\leftrightarrow\beta_n\mathsf{Prf}_T(v,Y)$ and $\mathsf{Tr}_{\Pi^1_{n+1}}(e_1^*,\langle e,v\rangle,X\oplus Y)\leftrightarrow\mathsf{Tr}_{\Pi^1_{n+1}}(e,v,X)$, $\mathsf{Cov}_T(\mu,\nu)$ follows from the first two conjuncts of $\Sep{n+1}(\zeta,\eta)$.
As in the proof of Theorem~\ref{thm:asym}, $\mathsf{Excl}_T(\mu,\nu)$ implies $\bRFN n(T)$.
Conversely, assume $\bRFN n(T)$ and $\beta_n\mathsf{Prf}_T(v,Y)$, and let $\M$ be a $\beta_n$-model of $T$ containing $Y$.
For every set $X$ of $\M$, the set $X\oplus Y$ belongs to $\M$, so $\M\models\Sep{n+1}(\zeta,\eta)$ gives $\M\not\models(\mu(e,v,X,Y)\land\nu(e,v,X,Y))$.

(ii) $\ACA$ proves $\mathsf{Cov}_{\ACA}(\mu',\nu')$, since a linear ordering that is isomorphic to an initial segment of a well-ordering is a well-ordering.
For $\mathsf{Excl}_{\ACA}(\mu',\nu')$, let $\beta_0\mathsf{Prf}_{\ACA}(v,Y)$, so that $\mathrm{WO}(K_{v,Y})$.
By~\cite[Proposition~2.3]{Ich26}, $\ATR$ gives an $\omega$-model $\M$ of $\ACA$ containing $K_{v,Y}$ and $Y$ such that $\M\models(L\unlhd K_{v,Y}\lor K_{v,Y}\lhd L)$ for every $L\in\M$ with $\M\models\mathrm{WO}(L)$.
For every set $X$ of $\M$, applying this to $L:=L_{e,v,X}$ shows $\M\not\models(\mu'\land\nu')$.
\end{proof}

Together with Theorem~\ref{thm:asym}, (i) gives Theorem~\ref{thm:sep}, and (ii) gives invertibility on the cone above $\ATR$, that is,~\cite[Theorem~1.1]{Ich26}.
\section{A rule form of reflection}\label{sec:rule}

We prove the rule form of $\beta_n$-model reflection described in the introduction in a form with side formulas, written as one-sided sequents: the case without side formulas gives the necessary conditions for invertibility (Corollary~\ref{cor:necessary} and Section~\ref{sec:cons}), and the general case gives the conservation result Corollary~\ref{cor:conserv}.
As in one-sided sequent calculi (see Tait~\cite{Tai68}), a \emph{sequent} is a finite set $\Gamma$ of formulas, and a theory proves $\Gamma$ if it proves the universal closure of the disjunction $\bigvee\Gamma$; we write $\Gamma,\psi$ for $\Gamma\cup\{\psi\}$, and closure of a theory under a rule for sequents is understood accordingly.

\begin{theorem}\label{thm:rule}
Let $n\ge0$, let $T$ be a finitely axiomatized extension of $\ACA$, put $S:=\ACA+\bRFN n(T)$, let $\varphi(k,Y,Z)$ be a $\Sigma^1_{n+1}$-formula, and let $\Gamma$ be a sequent consisting of $\Pi^1_{n+2}$-formulas.
Then $S$ is closed under the rule
\begin{prooftree}
\AxiomC{$\Gamma,\forall k\exists Y\varphi(k,Y,Z)$}
\UnaryInfC{$\Gamma,\exists\M\bigl(Z\in\M\land\M\text{ is a }\beta_n\text{-model}\land\M\models T+\forall k\exists Y\varphi(k,Y,Z)\bigr)$}
\end{prooftree}
and hence under the rule with the same premise and the conclusion $\Gamma,\exists W\forall k\varphi(k,(W)_k,Z)$.
The same holds if $T$ is a finitely axiomatized extension of $\ACA$ in $L_2$ expanded by a set constant $\underline X$, $\bRFN n(T)$ is the sentence
\[
\forall Y\exists\M(\underline X,Y\in\M\land\M\text{ is a }\beta_n\text{-model}\land\M\models T),
\]
and $\underline X\in\M$ is added to the conclusion of the first rule.
\end{theorem}

When $\Gamma$ is empty, the premise says that $S$ proves $\forall Z\forall k\exists Y\varphi(k,Y,Z)$, and we obtain the rules described in the introduction.
For $n=0$, Theorem~\ref{thm:rule} is~\cite[Theorem~4.1]{Ich26}.

The proof combines $\beta_n$-models inside a model $\U$ of $\ACA$ into an $L_2$-structure $\N$ with the same numbers as $\U$, and uses that $\N$ is a \emph{$\Sigma^1_n$-elementary substructure} of $\U$: $\N$ is a substructure of $\U$, and every $\Sigma^1_n$-formula with parameters in $\N$, and hence every $\Pi^1_n$-formula with parameters in $\N$, has the same truth value in $\N$ and in $\U$.
For $n=0$ this holds since $\N$ and $\U$ have the same numbers, and in general it is given by the following lemma.
By $\Sigma^1_n$-absoluteness (Proposition~\ref{prop:beta}(ii)), a $\beta_n$-model $\M$ in $\U$, regarded as the $L_2$-structure whose numbers are those of $\U$ and whose sets are the sets $(\M)_j$ of $\U$, is a $\Sigma^1_n$-elementary substructure of $\U$.
So the lemma is the analogue for $\Sigma^1_n$-elementary substructures of the fact that the union of a directed family of elementary substructures of a structure is an elementary substructure; the difference is that the models are coded by sets of $\U$, and satisfaction in them is computed in $\U$.

\begin{lemma}\label{lem:chain}
Let $n\ge0$, let $\U$ be a model of $\ACA$, and let $\mathcal F$ be a nonempty family of sets of $\U$ such that each $\M\in\mathcal F$ is a $\beta_n$-model in $\U$.
Suppose that $\mathcal F$ is directed in $\U$: for all $\M,\M'\in\mathcal F$ there is $\M''\in\mathcal F$ such that $\M\subseteq\M''$ and $\M'\subseteq\M''$ hold in $\U$.
Let $\N$ be the $L_2$-structure whose numbers are those of $\U$ and whose sets are the sets of the models in $\mathcal F$, that is, the sets $(\M)_j$ of $\U$ with $\M\in\mathcal F$ and $j$ a number of $\U$.
Then $\N$ is a model of $\ACA$ and a $\Sigma^1_n$-elementary substructure of $\U$.
\end{lemma}

\begin{proof}
Since $\mathcal F$ is directed, any finitely many sets of $\N$ are sets of a single $\M\in\mathcal F$.
An arithmetical formula with parameters in $\N$ has the same truth value in $\N$ and in $\U$, since $\N$ and $\U$ have the same numbers.
Hence $\N$ is a model of $\ACA$: each instance of induction holds in $\N$ since it holds in $\U$, and a set arithmetically definable from finitely many sets of $\N$ is a set of a model $\M\in\mathcal F$ containing them, since $\M$ is an $\omega$-model of $\ACA$ in $\U$, and hence a set of $\N$.

We show by induction on $k\le n$ that $\N$ is a $\Sigma^1_k$-elementary substructure of $\U$; the case $k=0$ is shown above.
Let $1\le k\le n$ and $\varphi\equiv\exists V\varphi_0(V)$ with $\varphi_0$ a $\Pi^1_{k-1}$-formula.
If $\N\models\varphi_0(V)$ for some set $V$ of $\N$, then $\U\models\varphi_0(V)$ by the induction hypothesis, so $\U\models\varphi$.
Conversely, suppose $\U\models\varphi$, and let $\M\in\mathcal F$ contain the parameters of $\varphi$.
Since $\M$ is a $\beta_n$-model in $\U$ and $k\le n$, $\Sigma^1_n$-absoluteness (Proposition~\ref{prop:beta}(ii)) gives a set $V$ of $\M$ with $\M\models\varphi_0(V)$ in $\U$, and then $\U\models\varphi_0(V)$, again by $\Sigma^1_n$-absoluteness.
By the induction hypothesis $\N\models\varphi_0(V)$, so $\N\models\varphi$.
\end{proof}

\begin{proof}[Proof of Theorem~\ref{thm:rule}]
Since $\varphi$ is $\Sigma^1_{n+1}$, we have $\varphi(k,Y,Z)\equiv\exists Y'\varphi'(k,Y,Y',Z)$ with $\varphi'$ a $\Pi^1_n$-formula.
By pairing, $\exists Y\varphi(k,Y,Z)$ is $\ACA$-provably equivalent to
\[
\exists W\varphi'(k,(W)_0,(W)_1,Z),
\]
and the same holds in every $\omega$-model of $\ACA$.
So both rules for $\varphi$ follow from those for the $\Pi^1_n$-formula $\varphi'(k,(W)_0,(W)_1,Z)$, and we may assume that $\varphi$ is a $\Pi^1_n$-formula.
By pairing, we may also assume that $\Gamma$ consists of a single formula $\neg\exists X\xi(Z,V,X,\vec u)$, where $\xi$ is a $\Pi^1_{n+1}$-formula, $V$ is a set variable and $\vec u$ is a list of number variables.

Suppose that $S$ proves $\Gamma,\forall k\exists Y\varphi(k,Y,Z)$ but not
\[
\Gamma,\exists\M\bigl(Z\in\M\land\M\text{ is a }\beta_n\text{-model}\land\M\models T+\forall k\exists Y\varphi(k,Y,Z)\bigr).
\]
Then there are a model $\U$ of $S$, sets $Z_0,V_0,X_0$ and numbers $\vec u_0$ of $\U$ such that $\U\models\xi(Z_0,V_0,X_0,\vec u_0)$ and, in $\U$, no $\beta_n$-model of $T$ containing $Z_0$ satisfies $\forall k\exists Y\varphi(k,Y,Z_0)$.
Let $Z_1$ be a set of $\U$ with $(Z_1)_0=Z_0$, $(Z_1)_1=V_0$ and $(Z_1)_2=X_0$.
By compactness we obtain a model $\U^*$ of $S$ with a chain of $\beta_n$-models of $T$ none of which contains a witness $Y$ of $\varphi(b,Y,Z)$, for a fixed number $b$ and a set $Z$ given by constants; the union $\N$ of these models is then a model of $S$ in which the formula of $\Gamma$ and $\forall k\exists Y\varphi(k,Y,Z)$ both fail, contradicting the premise.

We add new set constants $\underline{Z},\underline{\M_0},\underline{\M_1},\dots$ and new number constants $\underline{b}$ and $\vec{\underline u}$, and let $\Lambda$ consist of $S$ together with the following sentences, where ($\Lambda$2)--($\Lambda$4) are taken for all $i\in\omega$:
\begin{enumerate}[label=($\Lambda$\arabic*),conds]
\item $\underline{Z}\in\underline{\M_0}$,
\item $\underline{\M_i}$ is a $\beta_n$-model and $\underline{\M_i}\models T$,
\item $\underline{\M_i}\in\underline{\M_{i+1}}$,
\item $\forall j\neg\varphi(\underline{b},(\underline{\M_i})_j,(\underline{Z})_0)$,
\item $\xi((\underline{Z})_0,(\underline{Z})_1,(\underline{Z})_2,\vec{\underline u})$.
\end{enumerate}

\resetclaims
\begin{claim}
Every finite subset of $\Lambda$ is satisfiable.
\end{claim}

\begin{claimproof}
Let $\ell$ be a standard natural number such that the given finite subset mentions only the constants $\underline{\M_i}$ with $i\le\ell$.
Applying $\bRFN n(T)$ in $\U$ repeatedly, we obtain, in $\U$, $\beta_n$-models $\M_0,\dots,\M_\ell$ of $T$ with
\[
Z_1\in\M_0\in\M_1\in\cdots\in\M_\ell,
\]
so that $\M_0\subseteq\dots\subseteq\M_\ell$ and $Z_0\in\M_\ell$.
By the choice of $Z_0$, there is a number $b$ of $\U$ such that
\[
\M_\ell\models\forall j\neg\varphi(b,(\M_\ell)_j,Z_0).
\]
Since $\varphi$ is a $\Pi^1_n$-formula and $\M_\ell$ is a $\beta_n$-model, it follows by $\Sigma^1_n$-absoluteness (Proposition~\ref{prop:beta}(ii)) that $\neg\varphi(b,(\M_i)_j,Z_0)$ holds in $\U$ for all $i\le\ell$ and all $j$.
So $\U$, with $\underline{Z}$, $\underline{\M_i}$, $\underline{b}$ and $\vec{\underline u}$ interpreted as $Z_1$, $\M_i$, $b$ and $\vec u_0$, satisfies the given finite subset.
\end{claimproof}

By Claim~1 and compactness, $\Lambda$ has a model $\U^*$.
By~($\Lambda$2) and~($\Lambda$3), every set of $\underline{\M_i}$ is computable from $\underline{\M_i}$, which is a set of the model $\underline{\M_{i+1}}$ of $\ACA$, so it is a set of $\underline{\M_{i+1}}$; thus $\underline{\M_i}\subseteq\underline{\M_{i+1}}$, and the family of the sets $\underline{\M_i}$ is directed in $\U^*$.
Let $\N$ be the structure of Lemma~\ref{lem:chain} for $\U^*$ and this family; so the numbers of $\N$ are those of $\U^*$, its sets are the sets of the models $\underline{\M_i}$, and $\N$ is a $\Sigma^1_n$-elementary substructure of $\U^*$.

\begin{claim}
$\N\models S$.
\end{claim}

\begin{claimproof}
First, $\N\models\ACA$ by Lemma~\ref{lem:chain}.
Next, for a set $X$ of $\underline{\M_i}$, the set $\underline{\M_i}$ belongs to $\N$ by~($\Lambda$3), and the statement that $\underline{\M_i}$ is a $\beta_n$-model of $T$ containing $X$ holds in $\U^*$; it is $\Pi^1_n$ by Proposition~\ref{prop:beta}(i), so it holds in $\N$ by Lemma~\ref{lem:chain}.
Hence $\N\models\bRFN n(T)$.
\end{claimproof}

\begin{claim}
The formula of $\Gamma$ fails in $\N$ at $(\underline Z)_0$, $(\underline Z)_1$ and $\vec{\underline u}$; that is, $\N\models\exists X\xi((\underline Z)_0,(\underline Z)_1,X,\vec{\underline u})$.
\end{claim}

\begin{claimproof}
The set $\underline Z$ belongs to $\N$ by~($\Lambda$1), and hence so do $(\underline Z)_0$, $(\underline Z)_1$ and $(\underline Z)_2$, since $\N\models\ACA$.
Write $\xi$ as $\forall A\xi'$ with $\xi'$ a $\Sigma^1_n$-formula.
For every set $A$ of $\N$, the formula $\xi'$ holds at $A$ in $\U^*$ by~($\Lambda$5), and hence in $\N$ by Lemma~\ref{lem:chain}.
So $\N\models\xi((\underline Z)_0,(\underline Z)_1,(\underline Z)_2,\vec{\underline u})$.
\end{claimproof}

By Claims~2 and~3 and the premise of the rule, $\N\models\forall k\exists Y\varphi(k,Y,(\underline Z)_0)$, so for some $i$ and $j$
\[
\N\models\varphi(\underline{b},(\underline{\M_i})_j,(\underline{Z})_0).
\]
By Lemma~\ref{lem:chain} this holds in $\U^*$, contradicting~($\Lambda$4).

For the second rule, we argue in $S$ and assume that all formulas in $\Gamma$ are false.
Let $\M$ be as in the conclusion of the first rule, and let $W$ be the set with
\[
(W)_k=(\M)_j\quad\text{for the least $j$ with $\M\models\varphi(k,(\M)_j,Z)$.}
\]
Since this $j$ is arithmetical in $\M\oplus Z$ and $k$, the set $W$ exists by arithmetical comprehension, and $\varphi(k,(W)_k,Z)$ holds for every $k$ by upward absoluteness (Proposition~\ref{prop:beta}(iii)).

For the last claim, the same proof works: the models $\M_i$ contain $\underline X$, the sentence $\underline X\in\underline{\M_0}$ is added to~($\Lambda$1), and so $\N$ interprets $\underline X$ by one of its sets.
\end{proof}

For $T=\ACA+\psi(\underline X)$, the last claim of Theorem~\ref{thm:rule} gives the rules for $\ACA+\bRFN n(\ACA+\psi(\dot X))$ with $X$ regarded as a constant.

Theorem~\ref{thm:rule} fails if $\Gamma$ may contain $\Sigma^1_{n+2}$-formulas; see the remark after Corollary~\ref{cor:jumps}.

The rules of Theorem~\ref{thm:rule} give necessary conditions for invertibility in terms of the axiom of choice.
For a $\Sigma^1_{n+1}$-formula $\theta(k,Y,Z)$ with no free variables other than $k$, $Y$ and $Z$, possibly containing a set constant $\underline X$, consider the formula
\begin{equation}\label{eq:ac}
\forall Z\forall k\exists Y\theta(k,Y,Z)\to\forall Z\exists W\forall k\theta(k,(W)_k,Z).
\end{equation}
It follows from the instance of $\Sigma^1_{n+1}\text{-}\mathsf{AC}_0$ for $\theta$, and it is this instance if $Z$ does not occur in $\theta$.

\begin{corollary}\label{cor:necessary}
Let $n\ge0$, let $\chi(X)$ be a $\Pi^1_{n+2}$-formula with no free variables other than $X$, and let $\underline X$ be a new set constant.
\begin{enumerate}[label=(\roman*)]
\item If $\chi$ is a sentence and $\beta_n$-model reflection is invertible on the cone above $\chi$, then $\ACA+\chi$ proves $\bRFN n(\ACA)$ and the formulas~\eqref{eq:ac} for all $\theta$ in which $\underline X$ does not occur; in particular, it proves the instances of $\Sigma^1_{n+1}\text{-}\mathsf{AC}_0$ without set parameters.
\item If $\beta_n$-model reflection is uniformly invertible on the cone above $\chi(X)$, then $\ACA+\chi(\underline X)$ proves $\bRFN n(\ACA)$ and the formulas~\eqref{eq:ac} for all $\theta$.
If moreover $\chi$ is a sentence, then $\ACA+\chi\vdash\Sigma^1_{n+1}\text{-}\mathsf{AC}_0$.
\end{enumerate}
\end{corollary}

\begin{proof}
(i) Since $\chi$ is in the cone above itself, there is a sentence $\psi_0$ with $\ACA\vdash\chi\leftrightarrow\bRFN n(\ACA+\psi_0)$, and $\bRFN n(\ACA+\psi_0)$ implies $\bRFN n(\ACA)$.
The $\Pi^1_{n+2}$-sentence
\[
\varphi:\equiv\chi\land\forall Z\forall k\exists Y\theta(k,Y,Z)
\]
is also in the cone above $\chi$, so it is $\ACA$-provably equivalent to $\bRFN n(\ACA+\psi)$ for some sentence $\psi$.
So the second rule of Theorem~\ref{thm:rule} for $T:=\ACA+\psi$ gives
\[
\ACA+\varphi\vdash\forall Z\exists W\forall k\theta(k,(W)_k,Z).
\]

(ii) The same argument works with the formulas $\chi(X)$ and $\chi(X)\land\forall Z\forall k\exists Y\theta(k,Y,Z)$, where $\underline X$ in $\theta$ is replaced by $X$, which are in the cone above $\chi(X)$, and with the last claim of Theorem~\ref{thm:rule}.
If $\chi$ is a sentence, then $\underline X$ does not occur in $\chi$, so $\ACA+\chi$ proves~\eqref{eq:ac} with $\underline X$ replaced by any set.
By pairing, every instance of $\Sigma^1_{n+1}\text{-}\mathsf{AC}_0$ follows from such a formula in which $Z$ does not occur.
\end{proof}

For $n=0$, the formulas~\eqref{eq:ac} in (i) are given by~\cite[Corollary~4.2]{Ich26}.

Applied to the cones of Section~\ref{sec:sep}, Corollary~\ref{cor:necessary} gives choice and separation.

\begin{corollary}\label{cor:sepax}
Let $n\ge0$, and let $\chi_{\zeta,\eta}$ be as in Corollary~\ref{cor:sep}.
Then $\ACA+\chi_{\zeta,\eta}$ proves $\Sigma^1_{n+1}\text{-}\mathsf{AC}_0$ and $\Sigma^1_{n+1}\text{-}\mathsf{Sep}$, and for $n=0$ it proves $\ATR$.
\end{corollary}

\begin{proof}
By Proposition~\ref{prop:sepunif}, $\beta_n$-model reflection is uniformly invertible on the cone above $\chi_{\zeta,\eta}$, so $\ACA+\chi_{\zeta,\eta}\vdash\Sigma^1_{n+1}\text{-}\mathsf{AC}_0$ by Corollary~\ref{cor:necessary}(ii).
Moreover, $\ACA+\chi_{\zeta,\eta}$ proves $\Sep{n+1}(\zeta,\eta)$ by Proposition~\ref{prop:rfn}(i), and hence $\Sigma^1_{n+1}\text{-}\mathsf{Sep}$ by Proposition~\ref{prop:sepax}; and $\Sigma^1_1\text{-}\mathsf{Sep}$ is equivalent to $\ATR$ over $\mathsf{RCA}_0$~\cite[Theorem~V.5.1]{Sim09}.
\end{proof}

Thus, for $n=0$, the cones given by Theorem~\ref{thm:sep} are contained in the cone above $\ATR$, on which $\omega$-model reflection is invertible by~\cite[Theorem~1.1]{Ich26}.

By the following lemma of Pakhomov and Walsh, Theorem~\ref{thm:rule} implies that the instances of its first rule can be added to $S$ as axioms without new $\Pi^1_{n+2}$-consequences.

\begin{fact}[{\cite[Lemma~2.10]{PW23}}]\label{fact:cons}
Let $S$ be a $\Pi^1_{m+1}$-axiomatized theory, and for $i$ in a set $J$ let $\pi_i(\vec x,\vec X)$ be a $\Pi^1_m$-formula and $\sigma_i(\vec x,\vec X)$ a $\Pi^1_{m+1}$-formula with no other free variables.
If $S$ is closed under the rules
\begin{prooftree}
\AxiomC{$\forall\vec x\forall\vec X\forall\vec y\forall\vec Y\bigl(\theta(\vec x,\vec X,\vec y,\vec Y)\lor\pi_i(\vec x,\vec X)\bigr)$}
\UnaryInfC{$\forall\vec x\forall\vec X\forall\vec y\forall\vec Y\bigl(\theta(\vec x,\vec X,\vec y,\vec Y)\lor\sigma_i(\vec x,\vec X)\bigr)$}
\end{prooftree}
for $i\in J$ and $\Pi^1_m$-formulas $\theta(\vec x,\vec X,\vec y,\vec Y)$, then the extension of $S$ by the axioms $\forall\vec x\forall\vec X\bigl(\pi_i(\vec x,\vec X)\to\sigma_i(\vec x,\vec X)\bigr)$ for $i\in J$ is $\Pi^1_m$-conservative over $S$.
\end{fact}

\begin{corollary}\label{cor:conserv}
Let $n\ge0$, and let $T$ and $S$ be as in Theorem~\ref{thm:rule}.
Then the extension of $S$ by the sentences
\[
\forall Z\bigl[\forall k\exists Y\varphi(k,Y,Z)\to\exists\M\bigl(Z\in\M\land\M\text{ is a }\beta_n\text{-model}\land\M\models T+\forall k\exists Y\varphi(k,Y,Z)\bigr)\bigr]
\]
for all $\Sigma^1_{n+1}$-formulas $\varphi(k,Y,Z)$ is $\Pi^1_{n+2}$-conservative over $S$.
Over $S$, the scheme of these sentences is equivalent to $\Sigma^1_{n+1}\text{-}\mathsf{AC}_0$; hence $S+\Sigma^1_{n+1}\text{-}\mathsf{AC}_0$ is $\Pi^1_{n+2}$-conservative over $S$.
\end{corollary}

\begin{proof}
We apply Fact~\ref{fact:cons} with $m=n+2$ to $S$, which is axiomatized by $\Pi^1_{n+2}$-sentences, and to the pairs consisting of the $\Pi^1_{n+2}$-formula $\pi(Z)$ and the $\Sigma^1_{n+1}$-formula $\sigma(Z)$ given by
\begin{align*}
\pi(Z)&:\equiv\forall k\exists Y\varphi(k,Y,Z),\\
\sigma(Z)&:\equiv\exists\M\bigl(Z\in\M\land\M\text{ is a }\beta_n\text{-model}\land\M\models T+\forall k\exists Y\varphi(k,Y,Z)\bigr),
\end{align*}
for $\varphi$ as above.
For a $\Pi^1_{n+2}$-formula $\theta$, the rule of Fact~\ref{fact:cons} for $\pi$ and $\sigma$ is the first rule of Theorem~\ref{thm:rule} for $\Gamma:=\{\theta\}$.

For the second assertion, every instance of $\Sigma^1_{n+1}\text{-}\mathsf{AC}_0$ follows over $\ACA$, by pairing, from a sentence of the form
\[
\forall Z\bigl(\forall k\exists Y\varphi(k,Y,Z)\to\exists W\forall k\varphi(k,(W)_k,Z)\bigr)
\]
with $\varphi$ a $\Sigma^1_{n+1}$-formula, and this follows from the corresponding sentence above as in the last paragraph of the proof of Theorem~\ref{thm:rule}.
Conversely, let $\varphi(k,Y,Z)$ be a $\Sigma^1_{n+1}$-formula, write $\varphi\equiv\exists Y'\varphi'(k,Y,Y',Z)$ with $\varphi'$ a $\Pi^1_n$-formula, and argue in $S+\Sigma^1_{n+1}\text{-}\mathsf{AC}_0$.
Assume $\forall k\exists Y\varphi(k,Y,Z)$.
Then $\forall k\exists V\varphi'(k,(V)_0,(V)_1,Z)$, and $\Sigma^1_{n+1}\text{-}\mathsf{AC}_0$ gives a set $W$ with
\[
\forall k\varphi'(k,((W)_k)_0,((W)_k)_1,Z).
\]
By $\bRFN n(T)$ there is a $\beta_n$-model $\M$ of $T$ containing $W\oplus Z$.
It contains $W$ and $Z$, and it satisfies this $\Pi^1_n$-formula by $\Sigma^1_n$-absoluteness (Proposition~\ref{prop:beta}(ii)); hence $\M\models T+\forall k\exists Y\varphi(k,Y,Z)$.
\end{proof}

For $n=0$ this is~\cite[Corollary~4.7]{Ich26}.
The added sentences are reflection principles for the sentences $\forall k\exists Y\varphi(k,Y,Z)$, but over $S$ they amount to $\Sigma^1_{n+1}\text{-}\mathsf{AC}_0$, so the corollary says that $S+\Sigma^1_{n+1}\text{-}\mathsf{AC}_0$ is $\Pi^1_{n+2}$-conservative over $S$.
This is a conservation result of the kind obtained by saturated models~\cite[Section~IX.4]{Sim09}; for instance, for $T=\ACA$ and $n=1$, $S$ is $\Pi^1_1\text{-}\mathsf{CA}_0$ by Fact~\ref{fact:dc}(ii), and this conservation result is~\cite[Theorem~IX.4.9]{Sim09}.

\section{Non-invertibility from uniformization}\label{sec:cons}

In this section we show that the uniformization property (Definition~\ref{def:unifprop}) prevents invertibility (Theorem~\ref{thm:cons}).
To see that a formula $\varphi$ is not of the form $\bRFN n(\ACA+\psi)$, we use Theorem~\ref{thm:rule}: if it were, then the theory $\ACA+\varphi$ would prove $\exists W\forall k\theta(k,(W)_k)$ whenever it proves $\forall k\exists Y\theta(k,Y)$ for a $\Sigma^1_{n+1}$-formula $\theta$.
So it suffices to find such a $\theta$ with $\ACA+\varphi\vdash\forall k\exists Y\theta(k,Y)$ and a model of $\ACA+\varphi$ in which $\exists W\forall k\theta(k,(W)_k)$ fails.
In Section~\ref{sec:beta} we do this for $n=1$ and for even $n$ by iterating the $\Pi^1_n$-jump, which gives natural examples.
In Section~\ref{sec:general} we explain the two obstacles to doing the same in the cone above an arbitrary formula $\chi$, and state Theorem~\ref{thm:cons}, which we prove in Sections~\ref{sec:next}--\ref{sec:proofmodel}.
By Lemma~\ref{lem:unif}, it applies to every formula if $n=1$ (Section~\ref{sec:n1}); for $n\ge2$, formulas to which it applies are given in Section~\ref{sec:univ}.
For $n=0$, the sentences that hold in the $\omega$-model of the hyperarithmetical sets are treated in~\cite[Proposition~4.3]{Ich26} (Section~\ref{sec:n0}).
Section~\ref{sec:incompat} shows that the hypotheses of Theorems~\ref{thm:sep} and~\ref{thm:cons} exclude each other.

\subsection{\texorpdfstring{Iterating $\Pi^1_n$-jumps}{Iterating Pi1n-jumps}}\label{sec:beta}

We give natural sentences witnessing that $\beta_n$-model reflection is not invertible on some cones, by iterating the $\Pi^1_n$-jump for $n=1$, where it is the hyperjump, and for even $n$.
As in~\cite[Proposition~4.4]{Ich26}, for an operation $F$ on sets let
\[
\theta_F(k,H):\equiv(H)_0=\varnothing\land(\forall i<k)\bigl((H)_{i+1}=F((H)_i)\bigr),
\]
and let $\mathcal I_F$ be the $\omega$-model whose class of sets is $\{X\subseteq\omega:(\exists k\in\omega)(X\le_TF^k(\varnothing))\}$.
If the graph of $F$ is defined by a $\Pi^1_n$-formula, then the bounded quantifier $(\forall i<k)$ can be moved inside the set quantifiers by joining finitely many witnesses, so $\theta_F$ is equivalent to a $\Pi^1_n$-formula in every $\omega$-model of $\ACA$, and we take $\theta_F$ to be this formula.
We write $\mathrm{TJ}(X)$ for the Turing jump of a set $X$~\cite[Definition~VIII.1.9]{Sim09}.

\begin{proposition}\label{prop:IF}
Let $n\ge1$, and let $F$ be an operation on sets such that the relation $Y=F(X)$ is defined by a $\Pi^1_n$-formula with no free variables other than $X$ and $Y$, and such that, for every $\Pi^1_{n-1}$-formula $\psi(Y,X)$ with no free variables other than $Y$ and $X$,
\[
\forall X\bigl(\exists Y\psi(Y,X)\to\exists Y(Y\le_TF(X)\land\psi(Y,X))\bigr).
\]
Then $\mathcal I_F$ is a $\beta_n$-model with
\[
\mathcal I_F\models\forall k\exists H\theta_F(k,H)\land\neg\exists W\forall k\theta_F(k,(W)_k).
\]
Hence, for every $\Pi^1_{n+2}$-sentence $\chi$ with $\mathcal I_F\models\chi$, the sentence $\chi\land\forall k\exists H\theta_F(k,H)$ in the cone above $\chi$ is not $\ACA$-provably equivalent to $\bRFN n(\ACA+\tau)$ for any sentence $\tau$, so $\beta_n$-model reflection is not invertible on the cone above $\chi$.
\end{proposition}

\begin{proof}
Applying the second hypothesis to the arithmetical formula $Y=\mathrm{TJ}(X)$, which only $Y:=\mathrm{TJ}(X)$ satisfies, we have $X\le_T\mathrm{TJ}(X)\le_TF(X)$; hence $F^i(\varnothing)\le_TF^k(\varnothing)$ for $i\le k$, so $\mathcal I_F$ is closed under $\oplus$, $\le_T$ and $\mathrm{TJ}$, and it is an $\omega$-model of $\ACA$.
We show by induction on $m\le n$ that it is a $\beta_m$-model.
Let $m\ge1$, let $A\in\mathcal I_F$ be computable from $Z:=F^k(\varnothing)$, and let $\exists Y\psi(Y,A)$ be a true $\Sigma^1_m$-formula, where $\psi$ is a $\Pi^1_{m-1}$-formula.
Since $A$ is computable from $Z$, this formula is equivalent to $\exists Y\psi'(Y,Z)$ for a $\Pi^1_{m-1}$-formula $\psi'$ with no other free variables, so, as $m\le n$, the second hypothesis gives a witness $Y$ computable from $F(Z)=F^{k+1}(\varnothing)$; thus $Y\in\mathcal I_F$, and $\mathcal I_F\models\psi(Y,A)$ by the induction hypothesis.

Since $\mathcal I_F$ is a $\beta_n$-model, the $\Pi^1_n$-formula $\theta_F$ has the same truth value in $\mathcal I_F$ as in $(\omega,\mathcal P(\omega))$, for parameters in $\mathcal I_F$.
So $\mathcal I_F$ satisfies $\forall k\exists H\theta_F(k,H)$, because the tuple $\langle F^0(\varnothing),\dots,F^k(\varnothing)\rangle$ is computable from $F^k(\varnothing)$.
It does not satisfy $\exists W\forall k\theta_F(k,(W)_k)$, because such a $W$ would compute every $F^k(\varnothing)$, while every set of $\mathcal I_F$ is computable from some $F^k(\varnothing)$, which does not compute $F^{k+1}(\varnothing)$.

Now let $\chi$ be a $\Pi^1_{n+2}$-sentence that holds in $\mathcal I_F$, and suppose that $\varphi:\equiv\chi\land\forall k\exists H\theta_F(k,H)$ is $\ACA$-provably equivalent to $\bRFN n(\ACA+\tau)$ for some sentence $\tau$.
Then $\ACA+\bRFN n(\ACA+\tau)$ proves $\forall k\exists H\theta_F(k,H)$, and since $\theta_F$ is $\Pi^1_n$, it proves $\exists W\forall k\theta_F(k,(W)_k)$ by Theorem~\ref{thm:rule}; hence $\ACA+\varphi\vdash\exists W\forall k\theta_F(k,(W)_k)$.
This contradicts the first claim, since $\mathcal I_F\models\varphi$.
\end{proof}

For $n\ge1$, the \emph{$\Pi^1_n$-jump} of a set $X$ is the $\Pi^1_n(X)$-complete set $J_n(X):=\{e:\mathsf{Tr}_{\Pi^1_n}(e,X)\}$.
For a computable well-ordering $\alpha\ge1$, let $J_n^{(\alpha)}(X)$ be the iteration of $J_n$ along $\alpha$ starting with $X$, so that $J_n^{(1)}=J_n$.
If $X\le_TZ$, then $J_n(X)\le_TJ_n(Z)$, and hence $J_n^{(\alpha)}(X)\le_TJ_n^{(\alpha)}(Z)$.
For a Turing functional $\Phi$, a set $Z$ and a number $e$, we write $\Phi^Z_e{\downarrow}$ if $\Phi$ with oracle $Z$ halts on every input $(e,j)$ with output $0$ or $1$, and then write $\Phi^Z_e$ for the set of $j$ with output $1$.
The following lemma reduces the hypotheses of Proposition~\ref{prop:IF} for $J_n^{(\alpha)}$ to a uniform basis theorem.

\begin{lemma}\label{lem:Jn}
Let $n\ge1$, and suppose that for every $\Pi^1_{n-1}$-formula $\psi(e,Y,X)$ with no free variables other than $e$, $Y$ and $X$ there is a Turing functional $\Phi$ such that
\[
\forall e\forall X\bigl(\exists Y\psi(e,Y,X)\to(\Phi^{J_n(X)}_e{\downarrow}\land\psi(e,\Phi^{J_n(X)}_e,X))\bigr).
\]
Then, for every computable well-ordering $\alpha\ge1$, the operation $F:=J_n^{(\alpha)}$ satisfies the hypotheses of Proposition~\ref{prop:IF}, and $\mathcal I_F\models\forall X\exists Y(Y=J_n^{(\alpha)}(X))$.
\end{lemma}

\begin{proof}
Since $\alpha\ge1$, $J_n(X)$ is computable from $F(X)$, so the second hypothesis of Proposition~\ref{prop:IF} follows from the hypothesis for formulas in which $e$ does not occur.
For the graph, write $\mathsf{Tr}_{\Pi^1_n}(e,X)\equiv\forall Y\neg\mathsf{Wit}_{\Sigma^1_n}(e,X,Y)$ with $\mathsf{Wit}_{\Sigma^1_n}$ a $\Pi^1_{n-1}$-formula, and let $\Phi$ be as in the hypothesis for $\mathsf{Wit}_{\Sigma^1_n}$.
Then $Y=J_n(X)$ if and only if
\[
\forall e\bigl(e\in Y\to\mathsf{Tr}_{\Pi^1_n}(e,X)\bigr)\land\forall e\bigl(e\notin Y\to(\Phi^Y_e{\downarrow}\land\mathsf{Wit}_{\Sigma^1_n}(e,X,\Phi^Y_e))\bigr),
\]
and this is a $\Pi^1_n$-formula.
Indeed, if $Y$ satisfies it, then every $e\in Y$ is in $J_n(X)$, and every $e\notin Y$ satisfies $\exists Y'\mathsf{Wit}_{\Sigma^1_n}(e,X,Y')$ and so is not in $J_n(X)$; conversely, $J_n(X)$ satisfies it by the choice of $\Phi$.
Hence the relation $Y=J_n^{(\alpha)}(X)$, which says that each column of $Y$ is obtained by $J_n$ from the earlier ones, is also $\Pi^1_n$.
So $F$ satisfies the hypotheses of Proposition~\ref{prop:IF}, and $\mathcal I_F$ is a $\beta_n$-model.
Since $X\le_TZ$ implies $F(X)\le_TF(Z)$, the family $\mathcal I_F$ is closed under $F$, and, as the relation $Y=F(X)$ is $\Pi^1_n$, $\mathcal I_F$ satisfies $\forall X\exists Y(Y=F(X))$.
\end{proof}

For $n=1$, the hypothesis of Lemma~\ref{lem:Jn} holds: the proof of the formalized Kleene basis theorem~\cite[Lemma~VII.1.7]{Sim09} computes the witnesses from the hyperjump $\mathrm{HJ}(X)$ of~\cite[Definition~VII.1.5]{Sim09} uniformly in the number parameters, and $\mathrm{HJ}(X)$ is Turing equivalent to $J_1(X)$, uniformly in $X$.
We also use that an $\omega$-model of $\ACA$ is a $\beta$-model of $\Pi^1_1\text{-}\mathsf{CA}_0$ if and only if it is closed under $\mathrm{HJ}$~\cite[Theorem~VII.1.8]{Sim09}.
For even $n$, the role of the Kleene basis theorem is played by the following facts.

\begin{fact}\label{fact:unifeven}
Let $n\ge2$ be even, and assume $\Det{n-2}$ if $n\ge4$.
\begin{enumerate}[label=(\roman*)]
\item \cite[4E.4 and 6C.5]{Mos09} $\Sigma^1_n$ has the uniformization property.
\item \cite[4E.5 and 6C.6]{Mos09} For every set $X$, every true $\Sigma^1_n$-formula whose only set parameter is $X$ has a witness that is $\Delta^1_n(X)$.
\end{enumerate}
\end{fact}

\begin{corollary}\label{cor:jumps}
Let $n=1$ or let $n\ge2$ be even, assume $\Det{n-2}$ if $n\ge4$, and let $\alpha\ge1$ be a computable well-ordering.
Then $\mathcal I_{J_n^{(\alpha)}}$ is a $\beta_n$-model of $\bRFN n(\ACA)+\forall X\exists Y(Y=J_n^{(\alpha)}(X))$.
Hence $\beta_n$-model reflection is not invertible on the cone above any $\Pi^1_{n+2}$-sentence that holds in $\mathcal I_{J_n^{(\alpha)}}$; in particular, it is not invertible on the cone above any $\Pi^1_{n+2}$-sentence provable in $\ACA+\bRFN n(\ACA)+\forall X\exists Y(Y=J_n^{(\alpha)}(X))$, such as $\bRFN n(\ACA)$.
\end{corollary}

\begin{proof}
Let $F:=J_n^{(\alpha)}$.
We first check the hypothesis of Lemma~\ref{lem:Jn}.
For $n=1$ this was noted above.
For even $n$, let $\psi(e,Y,X)$ be a $\Pi^1_{n-1}$-formula, and let $\psi^*$ uniformize $\psi$ with respect to $Y$ by Fact~\ref{fact:unifeven}(i).
If $\exists Y\psi(e,Y,X)$, then the unique $Y$ with $\psi^*(e,Y,X)$ satisfies $\psi(e,Y,X)$, and $j\in Y$ if and only if $\forall Y'(\psi^*(e,Y',X)\to j\in Y')$, a $\Pi^1_n$-formula; so $Y$ is computable from $J_n(X)$, uniformly in $e$.
So, by Lemma~\ref{lem:Jn} and Proposition~\ref{prop:IF}, $\mathcal I_F$ is a $\beta_n$-model of $\forall X\exists Y(Y=F(X))$, and it remains to show that it satisfies $\bRFN n(\ACA)$; the rest then follows from Proposition~\ref{prop:IF}.

For $n=1$, $\mathcal I_F$ is closed under $\mathrm{HJ}$, since $\mathrm{HJ}(X)\le_TJ_1(X)\le_TF(X)$, so it is a $\beta$-model of $\Pi^1_1\text{-}\mathsf{CA}_0$~\cite[Theorem~VII.1.8]{Sim09}, that is, of $\bRFN 1(\ACA)$ (Fact~\ref{fact:dc}(ii)).

Let $n$ be even.
For a set $Z$, we also write $\Delta^1_n(Z)$ for the $\omega$-model whose sets are the $\Delta^1_n(Z)$ sets; it is closed under $\oplus$, $\le_T$ and $\mathrm{TJ}$.
If $B\in\Delta^1_n(Z)$, then the relation $Y=B$ is $\Sigma^1_n(Z)$, since $B$ and its complement are $\Sigma^1_n(Z)$ and $\Sigma^1_n$ is closed under number quantifiers; hence every $\Delta^1_n(B)$ set is in $\Delta^1_n(Z)$.
So, by Fact~\ref{fact:unifeven}(ii), every true $\Sigma^1_m$-formula with $1\le m\le n$ and parameters in $\Delta^1_n(Z)$ has a witness in $\Delta^1_n(Z)$, and the induction in the proof of Proposition~\ref{prop:IF} shows that $\Delta^1_n(Z)$ is a $\beta_n$-model.

The $\beta_n$-model $\Delta^1_n(Z)$ has a code computable from $J_n(Z)$: for numbers $c$ and $d$, the statement that the sets $\{j:\mathsf{Tr}_{\Pi^1_n}(c,j,Z)\}$ and $\{j:\mathsf{Tr}_{\Pi^1_n}(d,j,Z)\}$ are complements of each other is the conjunction of a $\Pi^1_n(Z)$- and a $\Sigma^1_n(Z)$-statement, and so is decided by $J_n(Z)$ uniformly in $c$ and $d$; let the $\langle c,d\rangle$th column of the code be the first set if they are, and $\varnothing$ otherwise.
Now every set $A\in\mathcal I_F$ is computable from some $Z:=F^k(\varnothing)$, so $A\in\Delta^1_n(Z)$, and the code of $\Delta^1_n(Z)$ is computable from $J_n(Z)\le_TF(Z)$ and so is in $\mathcal I_F$.
The statement that it is a $\beta_n$-model of $\ACA$ containing $A$ is $\Pi^1_n$ by Proposition~\ref{prop:beta}(i), and it is true, so it holds in the $\beta_n$-model $\mathcal I_F$.
Hence $\mathcal I_F\models\bRFN n(\ACA)$.
\end{proof}

For $n=1$, $\bRFN 1(\ACA)$ is $\Pi^1_1\text{-}\mathsf{CA}_0$ (Fact~\ref{fact:dc}(ii)), so $\beta$-model reflection is not invertible on the cone above $\Pi^1_1\text{-}\mathsf{CA}_0$.
For $n=\alpha=1$, the proof shows that $\mathcal I_{J_1}$ is a $\beta$-model of $\Pi^1_1\text{-}\mathsf{CA}_0$ in which $\forall k\exists H\theta_{J_1}(k,H)$ holds and $\exists W\forall k\theta_{J_1}(k,(W)_k)$ fails; so $\Pi^1_1\text{-}\mathsf{CA}_0$ does not prove $\Sigma^1_2\text{-}\mathsf{AC}_0$, and, by Theorem~\ref{thm:rule}, it does not prove $\forall k\exists H\theta_{J_1}(k,H)$.
This also shows that Theorem~\ref{thm:rule} fails if $\Gamma$ may contain $\Sigma^1_{n+2}$-formulas.
Let $n=1$ and $T=\ACA$, so that $S=\ACA+\bRFN 1(\ACA)$ is equivalent to $\Pi^1_1\text{-}\mathsf{CA}_0$, let $F:=J_1$, and put $\Gamma:=\{\exists k\forall H\neg\theta_F(k,H)\}$ and $\varphi(k,Y,Z):\equiv\theta_F(k,Y)$.
The premise $\Gamma,\forall k\exists Y\theta_F(k,Y)$ is logically valid, but $S$ does not prove the sequent $\Gamma,\exists W\forall k\theta_F(k,(W)_k)$, which fails in $\mathcal I_F$.

For $n=1$, Corollary~\ref{cor:jumps} is the analogue of~\cite[Corollary~4.5]{Ich26}, where $\omega\mathsf{RFN}(\ACA)$ is $\mathsf{ACA}_0^+$ and $J_1$ is replaced by the $\omega$-jump.
For $n=2$, every set of $\mathcal I_{J_2^{(\alpha)}}$ is constructible, since, by Shoenfield's absoluteness theorem~\cite[8F.10]{Mos09}, the $\Pi^1_2$-relation $Y=J_2^{(\alpha)}(X)$ is absolute between $L$ and $V$.
So the non-invertibility on these cones also follows from Corollary~\ref{cor:L} below; what Proposition~\ref{prop:IF} adds is a natural sentence of the cone that is not of reflection form.

\subsection{The general case}\label{sec:general}

Proposition~\ref{prop:IF} applies only to sentences that hold in a model $\mathcal I_F$.
For an arbitrary $\Pi^1_{n+2}$-formula $\chi(X)\equiv\forall U\exists W\chi_0(X,U,W)$ with $\chi_0$ a $\Pi^1_n$-formula, and a set $X_0$, we replace the iterates $F^k(\varnothing)$ by a sequence $\M_0=X_0,\M_1,\M_2,\dots$ in which each $\M_{r+1}$ is a $\beta_n$-model containing $\M_r$ and, for every set $U$ of $\M_r$, a set $W$ with $\chi_0(X_0,U,W)$; the sets of these models then form a model of $\chi(X_0)$.
Two obstacles arise.

First, $\M_{r+1}$ is given by reflection, not by a jump.
In Proposition~\ref{prop:IF}, $\exists W\forall k\theta_F(k,(W)_k)$ fails in $\mathcal I_F$ because the graph of $F$ is defined by a $\Pi^1_n$-formula, so that $\theta_F$ determines the iterates of $F$, and such a $W$ would compute all of them.
Since $\M_{r+1}$ must contain witnesses for $\chi$, we obtain it by $\bRFN n(\ACA)$ as a $\beta_n$-model containing $\M_r$ and such witnesses; but $\bRFN n(\ACA)$ does not single out such a model, and a set $W$ might code another sequence of models.
So we choose $\M_{r+1}$ by a $\Sigma^1_{n+1}$-formula $\gamma$ uniformizing the universal $\Pi^1_n$-relation, as in Definition~\ref{def:unif} below, so that $\M_{r+1}$ is the unique set given by $\gamma$ from $\M_r$ (Section~\ref{sec:next}).

Second, the sequence need not be defined for all numbers.
In Proposition~\ref{prop:IF}, $\mathcal I_F$ is an $\omega$-model, and $F^k(\varnothing)$ exists for every $k$.
Since Theorem~\ref{thm:cons} below assumes only consistency, we build the sequence in an arbitrary model $\U$ of the theory $R$ of Proposition~\ref{prop:model}, and $\U$ need not satisfy induction for $\Sigma^1_{n+1}$-formulas, which would give $\M_r$ for every number $r$ of $\U$.
So $\M_r$ is defined only for standard natural numbers $r$, and we restrict the numbers to a cut of $\U$ determined by the sequence (Section~\ref{sec:cut}); if $\U$ is an $\omega$-model, the cut consists of all numbers of $\U$.
In the resulting structure, a $\Pi^1_n$-formula describing the initial segments of the sequence plays the role of $\theta_F$ (Section~\ref{sec:limit}).

\begin{definition}\label{def:unif}
Let $n\ge1$, let $\mathsf{Tr}_{\Pi^1_n}(e,X,Z,Y)$ be the formula of Section~\ref{sec:prelim} for the set variables $X$, $Z$ and $Y$, and let $\gamma(e,X,Z,Y)$ be a $\Sigma^1_{n+1}$-formula with no free variables other than $e$, $X$, $Z$ and $Y$.
Then $\Unif{n+1}(\gamma,X)$ is the conjunction of the following conditions:
\begin{enumerate}[label=(U\arabic*),conds]
\item $\forall e\forall Z\forall Y(\gamma(e,X,Z,Y)\to\mathsf{Tr}_{\Pi^1_n}(e,X,Z,Y))$,
\item $\forall e\forall Z(\exists Y\mathsf{Tr}_{\Pi^1_n}(e,X,Z,Y)\to\exists Y\gamma(e,X,Z,Y))$,
\item $\forall e\forall Z\forall Y\forall Y'\bigl((\gamma(e,X,Z,Y)\land \gamma(e,X,Z,Y'))\to Y=Y'\bigr)$,
\end{enumerate}
and $\Unif{n+1}(\gamma)$ is the sentence $\forall X\,\Unif{n+1}(\gamma,X)$.
\end{definition}

If a theory proves the $\Pi^1_{n+2}$-sentence $\Unif{n+1}(\gamma)$, then it proves that $\gamma(\gn{\rho},X,Z,Y)$ uniformizes $\rho(X,Z,Y)$ with respect to $Y$, for every $\Pi^1_n$-formula $\rho$; thus $\Unif{n+1}(\gamma)$ is a formal version of the uniformization property for $\Sigma^1_{n+1}$ (Definition~\ref{def:unifprop}), applied to the universal $\Pi^1_n$-relation.

\begin{theorem}\label{thm:cons}
Let $n\ge1$, let $\chi(X)$ be a $\Pi^1_{n+2}$-formula with no free variables other than $X$, let $\underline X$ be a new set constant, and suppose that $\ACA+\bRFN n(\ACA)+\chi(\underline X)\vdash\Unif{n+1}(\gamma,\underline X)$ for some $\Sigma^1_{n+1}$-formula $\gamma$.
If $\ACA+\chi(\underline X)$ is consistent, then $\beta_n$-model reflection is not uniformly invertible on the cone above $\chi(X)$.
If $\chi$ is a sentence, $\ACA+\bRFN n(\ACA)+\chi\vdash\Unif{n+1}(\gamma,\varnothing)$ for some $\gamma$, and $\ACA+\chi$ is consistent, then $\beta_n$-model reflection is not invertible on the cone above $\chi$.
\end{theorem}

The theorem follows from Corollary~\ref{cor:necessary} and the following proposition, which we prove in Sections~\ref{sec:next}--\ref{sec:proofmodel}.

\begin{proposition}\label{prop:model}
Let $n\ge1$, let $\chi(X)\equiv\forall U\exists W\chi_0(X,U,W)$ be a $\Pi^1_{n+2}$-formula with no free variables other than $X$, where $\chi_0$ is a $\Pi^1_n$-formula, let $\gamma$ be as in Definition~\ref{def:unif}, let $\underline X$ be a new set constant, and let $R$ be the theory
\[
\ACA+\bRFN n(\ACA)+\Unif{n+1}(\gamma,\underline X)+\forall Z\exists W\forall i\chi_0(\underline X,(Z)_i,(W)_i).
\]
Then there is a $\Pi^1_{n+2}$-formula $\varphi(X)$ with no free variables other than $X$, obtained primitive recursively from $\chi_0$ and $\gamma$, such that $\ACA\vdash\forall X(\varphi(X)\to\chi(X))$ and the following hold.
\begin{enumerate}[label=(\roman*)]
\item If $R$ is consistent, then there is no formula $\psi(X)$ with $\ACA\vdash\forall X(\varphi(X)\leftrightarrow\bRFN n(\ACA+\psi(\dot X)))$.
\item Every $\omega$-model of $R$ satisfies $\varphi(\underline X)$.
\end{enumerate}
The same holds with $\varnothing$ in place of $\underline X$ and $X$, and with sentences $\psi$ in (i).
\end{proposition}

\begin{proof}[Proof of Theorem~\ref{thm:cons}]
Write $\chi(X)\equiv\forall U\exists W\chi_0(X,U,W)$ with $\chi_0$ a $\Pi^1_n$-formula, and let $R$ and $\varphi(X)$ be as in Proposition~\ref{prop:model}.
Suppose that $\beta_n$-model reflection is uniformly invertible on the cone above $\chi(X)$.
Then $\varphi(X)$, which is in this cone, is $\ACA$-provably equivalent to $\bRFN n(\ACA+\psi(\dot X))$ for some formula $\psi(X)$.
On the other hand, $\ACA+\chi(\underline X)$ proves $\bRFN n(\ACA)$ by Corollary~\ref{cor:necessary}(ii), and hence $\Unif{n+1}(\gamma,\underline X)$ by assumption.
By Corollary~\ref{cor:necessary}(ii), it also proves the formula~\eqref{eq:ac} for $\theta(i,W,Z):\equiv\chi_0(\underline X,(Z)_i,W)$, whose premise follows from $\chi(\underline X)$.
So $\ACA+\chi(\underline X)$ proves the axioms of $R$, and $R$ is consistent, contradicting Proposition~\ref{prop:model}(i).
For a sentence $\chi$, the same argument works with Corollary~\ref{cor:necessary}(i) and with $\varnothing$ in place of $\underline X$ and $X$.
\end{proof}

The consistency assumption cannot be dropped, since $\beta_n$-model reflection is invertible on the cone above $\bot$.

Theorem~\ref{thm:cons} gives the following, which assumes only that $\Unif{n+1}(\gamma)$ is consistent with $\chi$; Corollary~\ref{cor:sep} is its counterpart for invertibility.

\begin{corollary}\label{cor:unif-true}
Let $n\ge1$, let $\gamma$ be as in Definition~\ref{def:unif}, and let $\chi$ be a $\Pi^1_{n+2}$-sentence such that $\ACA+\chi+\Unif{n+1}(\gamma)$ is consistent.
Then $\beta_n$-model reflection is not invertible on the cone above $\chi$.
The hypothesis holds if $\chi$ and $\Unif{n+1}(\gamma)$ are true.
\end{corollary}

\begin{proof}
Theorem~\ref{thm:cons} applies to the $\Pi^1_{n+2}$-sentence $\chi\land\Unif{n+1}(\gamma)$, and the cone above it is contained in the cone above $\chi$.
For the last claim, if $\chi$ and $\Unif{n+1}(\gamma)$ are true, then $(\omega,\mathcal P(\omega))$ satisfies $\ACA+\chi+\Unif{n+1}(\gamma)$.
\end{proof}

\subsection{Iterating the uniformization}\label{sec:next}

We fix $n\ge1$, formulas $\chi(X)\equiv\forall U\exists W\chi_0(X,U,W)$ and $\gamma$, and the theory $R$, as in Proposition~\ref{prop:model}.
For the limit argument of Section~\ref{sec:limit}, each model of the sequence described in Section~\ref{sec:general} must also contain evidence that the previous one was obtained by $\gamma$; since $\gamma$ is applied with the code $e$ of the relation it uniformizes, this relation refers to $e$ itself, and we obtain it by the diagonal lemma.

By the diagonal lemma there is a $\Pi^1_n$-formula $\isNext(X,Z,\M)$ such that, for $e:=\gn{\isNext}$, the theory $\ACA$ proves that $\isNext(X,Z,\M)$ is equivalent to
\begin{align*}
&\M\text{ is a }\beta_n\text{-model}\land(\M)_0=Z\land X\in\M\\
&\land\bigl(\M\models\exists W\forall i\chi_0(X,(Z)_i,(W)_i)\bigr)\land\bigl(\M\models(Z=X\lor\gamma(e,X,(Z)_0,Z))\bigr).
\end{align*}
This conjunction is a $\Pi^1_n$-formula by Proposition~\ref{prop:beta}(i), since relativizations to $\M$ are arithmetical, and so $\mathsf{Tr}_{\Pi^1_n}(e,X,Z,\M)$ is $\ACA$-provably equivalent to $\isNext(X,Z,\M)$.
If $\isNext(X,Z,\M)$ holds, then $\M$ is a $\beta_n$-model containing $X$ with $(\M)_0=Z$, and it contains a set $W$ with $\chi_0(X,(Z)_i,(W)_i)$ for every $i$.
Moreover, unless $Z=X$, $\M$ satisfies $\gamma(e,X,(Z)_0,Z)$, so that, by upward absoluteness (Proposition~\ref{prop:beta}(iii)), $Z$ is obtained by $\gamma$ from $(Z)_0$, with a witness in $\M$.
We require $(\M)_0=Z$ rather than $Z\in\M$, so that in the sequence $\M_0,\M_1,\dots$ defined below each model is the column $(\cdot)_0$ of the next one, $\M_r=(\M_{r+1})_0$.
This is how $\isNext$ refers to the predecessor $(Z)_0$ of $Z$, and it lets Lemma~\ref{lem:cut} recover $\M_r$ from any later $\M_i$ uniformly in $i$.
We fix this $e$.

\begin{lemma}\label{lem:step}
The theory $R$ proves the following for every set $Z$ with $Z=\underline X\lor\gamma(e,\underline X,(Z)_0,Z)$.
\begin{enumerate}[label=(\roman*)]
\item There is exactly one set $Y$ with $\gamma(e,\underline X,Z,Y)$.
\item For this $Y$, $\isNext(\underline X,Z,Y)$ holds; in particular, $(Y)_0=Z$ and $\gamma(e,\underline X,(Y)_0,Y)$.
\end{enumerate}
\end{lemma}

\begin{proof}
We argue in $R$, and let $Z$ be as in the lemma.
Since $R$ contains the axiom
\[
\forall Z\exists W\forall i\chi_0(\underline X,(Z)_i,(W)_i),
\]
there is a set $W$ with $\forall i\chi_0(\underline X,(Z)_i,(W)_i)$.
Write $\gamma(e,X,Z,Y)\equiv\exists V\gamma_0(e,X,Z,Y,V)$ with $\gamma_0$ a $\Pi^1_n$-formula.
If $Z\ne\underline X$, let $A$ be a set with $\gamma_0(e,\underline X,(Z)_0,Z,A)$; otherwise let $A:=\varnothing$.
Let $\M'$ be a $\beta_n$-model containing $\underline X\oplus Z\oplus W\oplus A$, which exists by $\bRFN n(\ACA)$.
By $\Sigma^1_n$-absoluteness (Proposition~\ref{prop:beta}(ii)), $\M'\models\forall i\chi_0(\underline X,(Z)_i,(W)_i)$, and $\M'\models\gamma_0(e,\underline X,(Z)_0,Z,A)$ if $Z\ne\underline X$.
Let $\M$ be the set with $(\M)_0=Z$ and $(\M)_{j+1}=(\M')_j$ for every $j$.
It is a $\beta_n$-model with the same sets as $\M'$, so $\isNext(\underline X,Z,\M)$ holds, that is, $\mathsf{Tr}_{\Pi^1_n}(e,\underline X,Z,\M)$.

Since $R$ contains $\Unif{n+1}(\gamma,\underline X)$, some $Y$ satisfies $\gamma(e,\underline X,Z,Y)$, this $Y$ is unique, and it satisfies $\mathsf{Tr}_{\Pi^1_n}(e,\underline X,Z,Y)$, that is, $\isNext(\underline X,Z,Y)$.
In particular, $(Y)_0=Z$, and so $\gamma(e,\underline X,(Y)_0,Y)$.
\end{proof}

Let $\U$ be a model of $R$, and let $X_0$ be the interpretation of $\underline X$.
For standard natural numbers $r$, let $\M_0:=X_0$, and let $\M_{r+1}$ be the set $Y$ of $\U$ with $\U\models\gamma(e,X_0,\M_r,Y)$.
By Lemma~\ref{lem:step}, induction on $r$ shows that these sets are well defined and that $\isNext(X_0,\M_r,\M_{r+1})$ holds in $\U$ for every $r$: the hypothesis of the lemma holds for $Z:=\M_0=X_0$, and for $Z:=\M_{r+1}$ by (ii).
In particular, in $\U$, each $\M_{r+1}$ is a $\beta_n$-model with $(\M_{r+1})_0=\M_r$.
We also have $\mathrm{TJ}(\M_r)\le_T\M_{r+1}$ in $\U$, since $\M_{r+1}$ is an $\omega$-model of $\ACA$ containing $\M_r$.
This gives a sequence $\langle\M_r\mid r\in\omega\rangle$ of sets of $\U$.
As explained in Section~\ref{sec:general}, $\M_r$ is defined only for standard natural numbers $r$.

\subsection{Cuts}\label{sec:cut}

The model in the proof of Proposition~\ref{prop:model}(i) consists of the sets of the models $\M_r$.
Since these are defined only for standard natural numbers $r$, its numbers form a cut $I$ of $\U$, and its sets are those of the models $\M_r$ restricted to $I$.
This is the structure induced by a cut, as used in reverse mathematics (see, e.g., Patey and Yokoyama~\cite[Section~1.4]{PY18}); in this subsection we construct such structures for any sequence of $\beta_n$-models.

A coded $\omega$-model $\M$ is an $L_2$-structure interpreted in a model $\U$ of $\ACA$: the formula $\M\models\varphi$ is arithmetical in $\M$, and restricting its number quantifiers to an initial segment $I$ of the numbers of $\U$ gives the truth of $\varphi$ in the structure $\M{\restriction}I$ of Definition~\ref{def:elem} below.
So, if $I$ is $\Delta^1_0(\M)$-elementary, every $L_2$-formula has the same truth value in $\M{\restriction}I$ as in $\M$ (Lemma~\ref{lem:restrict}), and, as in Lemma~\ref{lem:chain}, the directed union of such structures has a $\Sigma^1_n$-elementary embedding into $\U$ (Lemma~\ref{lem:chaincut}).
Here a map from the numbers and sets of an $L_2$-structure $\N$ to those of $\U$, sending numbers to numbers and sets to sets, is a \emph{$\Sigma^1_n$-elementary embedding} if every $\Sigma^1_n$-formula with parameters in $\N$, and hence every $\Pi^1_n$-formula with parameters in $\N$, holds in $\N$ if and only if it holds in $\U$ with each parameter replaced by its image; so $\N$ is a $\Sigma^1_n$-elementary substructure of $\U$ if and only if $\N$ is a substructure of $\U$ and the inclusion map is a $\Sigma^1_n$-elementary embedding.

\begin{definition}\label{def:elem}
Let $\U$ be a model of $\ACA$, let $\mathcal P$ be a family of sets of $\U$, and let $I$ be an initial segment of the numbers of $\U$.
\begin{enumerate}[label=(\roman*)]
\item A \emph{$\Delta^1_0(\mathcal P)$-formula} is an arithmetical formula with set parameters in $\mathcal P$, and $I$ is \emph{$\Delta^1_0(\mathcal P)$-elementary} if every $\Delta^1_0(\mathcal P)$-formula with a free number variable $x$ and number parameters in $I$ that holds in $\U$ for some $x$ holds in $\U$ for some $x\in I$.
For a set $\M$ we write $\Delta^1_0(\M)$ for $\Delta^1_0(\{\M\})$.
\item Let $\mathcal S_{\mathcal P}$ be the family of the sets $(\M)_j$ of $\U$ with $\M\in\mathcal P$ and $j\in I$.
Then the \emph{restriction} $\mathcal P{\restriction}I$ of $\mathcal P$ to $I$ is the $L_2$-structure whose numbers are those in $I$ and whose sets are the sets $A\cap I$ with $A\in\mathcal S_{\mathcal P}$.
For a set $\M$ we write $\M{\restriction}I$ for $\{\M\}{\restriction}I$.
\end{enumerate}
\end{definition}

By the Tarski--Vaught test, $I$ is $\Delta^1_0(\mathcal P)$-elementary if and only if every $\Delta^1_0(\mathcal P)$-formula with number parameters in $I$ has the same truth value in $\U$ as in $\U$ with its number quantifiers restricted to $I$.
In particular, such an $I$ is closed under addition and multiplication, so $\mathcal P{\restriction}I$ is an $L_2$-structure.
The set of all numbers of $\U$ is $\Delta^1_0(\mathcal P)$-elementary for every $\mathcal P$.
In the notation of~\cite[Section~1.4]{PY18}, $\mathcal P{\restriction}I$ is $(I,\mathcal S_{\mathcal P}{\restriction}I)$, and it is the union of the structures $\M{\restriction}I$ with $\M\in\mathcal P$.

\begin{lemma}\label{lem:restrict}
Let $\U$ be a model of $\ACA$, let $\M$ be a set of $\U$, and let $I$ be an initial segment of the numbers of $\U$ that is $\Delta^1_0(\M)$-elementary.
\begin{enumerate}[label=(\roman*)]
\item For every $L_2$-formula $\varphi(\vec X,\vec u)$ with no free variables other than $\vec X$ and $\vec u$ and all $\vec j$ and $\vec b$ in $I$,
\[
\M{\restriction}I\models\varphi((\M)_{\vec j}\cap I,\vec b)\iff\U\models\bigl(\M\models\varphi((\M)_{\vec j},\vec b)\bigr),
\]
where $(\M)_{\vec j}$ is the list of the sets $(\M)_j$ for $j$ in $\vec j$.
In particular, for $j,j'\in I$, $(\M)_j\cap I=(\M)_{j'}\cap I$ implies $(\M)_j=(\M)_{j'}$.
\item If $\M$ is an $\omega$-model of $\ACA$ in $\U$, then $\M{\restriction}I$ is a model of $\ACA$.
\item If $\M$ is a $\beta_n$-model in $\U$, then for every $\Sigma^1_n$- or $\Pi^1_n$-formula $\varphi(\vec X,\vec u)$ with no free variables other than $\vec X$ and $\vec u$ and all $\vec j$ and $\vec b$ in $I$,
\[
\M{\restriction}I\models\varphi((\M)_{\vec j}\cap I,\vec b)\iff\U\models\varphi((\M)_{\vec j},\vec b).
\]
\end{enumerate}
\end{lemma}

\begin{proof}
(i) The formula $\M\models\varphi((\M)_{\vec j},\vec b)$ is arithmetical in $\M$, $\vec j$ and $\vec b$, and by the definition of the relativization, restricting its number quantifiers to $I$ gives the statement $\M{\restriction}I\models\varphi((\M)_{\vec j}\cap I,\vec b)$: the number quantifiers range over $I$, and the set quantifiers over the sets $(\M)_j\cap I$ with $j\in I$.
So (i) follows since $I$ is $\Delta^1_0(\M)$-elementary.
For the last claim, apply (i) to $\forall x(x\in X\leftrightarrow x\in X')$.
(ii) Since $\ACA$ is finitely axiomatizable, this follows from (i).
(iii) By (i), it suffices that $\U\models(\M\models\varphi((\M)_{\vec j},\vec b))$ if and only if $\U\models\varphi((\M)_{\vec j},\vec b)$; this is $\Sigma^1_n$-absoluteness (Proposition~\ref{prop:beta}(ii)).
\end{proof}

\begin{lemma}\label{lem:chaincut}
Let $n\ge0$, let $\U$ be a model of $\ACA$, let $\mathcal F$ be a nonempty family of $\beta_n$-models in $\U$ that is directed in $\U$, as in Lemma~\ref{lem:chain}, and let $I$ be a $\Delta^1_0(\mathcal F)$-elementary initial segment of the numbers of $\U$.
Then the map $A\mapsto A\cap I$ is injective on $\mathcal S_{\mathcal F}$, the structure $\mathcal F{\restriction}I$ is a model of $\ACA$, and the map that is the identity on $I$ and sends $A\cap I$ to $A$ for $A\in\mathcal S_{\mathcal F}$ is a $\Sigma^1_n$-elementary embedding of $\mathcal F{\restriction}I$ into $\U$: for every $\Sigma^1_n$- or $\Pi^1_n$-formula $\varphi(\vec X,\vec u)$ with no free variables other than $\vec X$ and $\vec u$, all $\vec A$ in $\mathcal S_{\mathcal F}$ and all $\vec b$ in $I$,
\[
\mathcal F{\restriction}I\models\varphi(\vec A\cap I,\vec b)\iff\U\models\varphi(\vec A,\vec b),
\]
where $\vec A\cap I$ is the list of the sets $A\cap I$ for $A$ in $\vec A$.
\end{lemma}

\begin{proof}
The structure $\mathcal F{\restriction}I$ is the union of the structures $\M{\restriction}I$ with $\M\in\mathcal F$, and by Lemma~\ref{lem:restrict}(i) and~(iii), for each $\M\in\mathcal F$ the map that is the identity on $I$ and sends $(\M)_j\cap I$ to $(\M)_j$ is a $\Sigma^1_n$-elementary embedding of $\M{\restriction}I$ into $\U$.
We show that this union is directed; then the argument of Lemma~\ref{lem:chain} for the directed union of the models in $\mathcal F$ applies to it.

\resetclaims
\begin{claim}
Let $\M,\M'\in\mathcal F$ with $\M\subseteq\M'$ in $\U$.
Then $\M{\restriction}I$ is a substructure of $\M'{\restriction}I$, that is, each set $(\M)_j$ with $j\in I$ is $(\M')_{j'}$ for some $j'\in I$.
\end{claim}

\begin{claimproof}
Let $j\in I$.
Since $\M\subseteq\M'$, the arithmetical formula $(\M)_j=(\M')_{j'}$ of $j'$, with parameters $\M$, $\M'$ and $j$, holds in $\U$ for some $j'$, and hence for some $j'\in I$, as $I$ is $\Delta^1_0(\mathcal F)$-elementary.
\end{claimproof}

Since $\mathcal F$ is directed, so is the family of the structures $\M{\restriction}I$ by Claim~1.
So for any finitely many sets $\vec A$ in $\mathcal S_{\mathcal F}$ there are $\M\in\mathcal F$ and $\vec j$ in $I$ with $\vec A=(\M)_{\vec j}$, and the sets $\vec A\cap I$ are sets of $\M{\restriction}I$, which is a model of $\ACA$ by Lemma~\ref{lem:restrict}(ii).
In particular, $A\mapsto A\cap I$ is injective on $\mathcal S_{\mathcal F}$ by Lemma~\ref{lem:restrict}(i).

\begin{claim}
For every arithmetical formula $\varphi(\vec X,\vec u)$ with no free variables other than $\vec X$ and $\vec u$, all $\vec A$ in $\mathcal S_{\mathcal F}$ and all $\vec b$ in $I$,
\[
\mathcal F{\restriction}I\models\varphi(\vec A\cap I,\vec b)\iff\U\models\varphi(\vec A,\vec b).
\]
\end{claim}

\begin{claimproof}
Take $\M\in\mathcal F$ and $\vec j$ in $I$ with $\vec A=(\M)_{\vec j}$.
Then
\begin{align*}
\mathcal F{\restriction}I\models\varphi(\vec A\cap I,\vec b)
&\iff\M{\restriction}I\models\varphi((\M)_{\vec j}\cap I,\vec b)\\
&\iff\U\models\bigl(\M\models\varphi(\vec A,\vec b)\bigr)\\
&\iff\U\models\varphi(\vec A,\vec b).
\end{align*}
The first equivalence holds since $\mathcal F{\restriction}I$ and $\M{\restriction}I$ have the same numbers and $\varphi$ has no set quantifiers, the second by Lemma~\ref{lem:restrict}(i), and the third since the relativization of an arithmetical formula is the formula itself.
\end{claimproof}

Hence $\mathcal F{\restriction}I$ is a model of $\ACA$: each instance of induction holds in $\mathcal F{\restriction}I$ since it holds in $\U$, and a set arithmetically definable from finitely many sets of $\mathcal F{\restriction}I$ exists in a structure $\M{\restriction}I$ containing them, and hence in $\mathcal F{\restriction}I$.

We show by induction on $k\le n$ that the map in the lemma is a $\Sigma^1_k$-elementary embedding; the case $k=0$ is Claim~2.
Let $1\le k\le n$, let $\varphi(\vec X,\vec u)\equiv\exists V\varphi_0(\vec X,V,\vec u)$ with $\varphi_0$ a $\Pi^1_{k-1}$-formula, and let $\vec A$ in $\mathcal S_{\mathcal F}$ and $\vec b$ in $I$.
If $\mathcal F{\restriction}I\models\varphi_0(\vec A\cap I,B\cap I,\vec b)$ for some $B\in\mathcal S_{\mathcal F}$, then $\U\models\varphi_0(\vec A,B,\vec b)$ by the induction hypothesis, so $\U\models\varphi(\vec A,\vec b)$.
Conversely, suppose $\U\models\varphi(\vec A,\vec b)$, and take $\M\in\mathcal F$ and $\vec j$ in $I$ with $\vec A=(\M)_{\vec j}$.
By Lemma~\ref{lem:restrict}(iii), $\M{\restriction}I\models\varphi((\M)_{\vec j}\cap I,\vec b)$, so there is $j\in I$ with
\[
\M{\restriction}I\models\varphi_0((\M)_{\vec j}\cap I,(\M)_j\cap I,\vec b).
\]
Again by Lemma~\ref{lem:restrict}(iii), $\U\models\varphi_0(\vec A,(\M)_j,\vec b)$, so $\mathcal F{\restriction}I\models\varphi_0(\vec A\cap I,(\M)_j\cap I,\vec b)$ by the induction hypothesis, and hence $\mathcal F{\restriction}I\models\varphi(\vec A\cap I,\vec b)$.
\end{proof}

By the injectivity, we identify each set $A\cap I$ of $\mathcal F{\restriction}I$ with the set $A$ in $\mathcal S_{\mathcal F}$.
So the sets of $\mathcal F{\restriction}I$ are the sets in $\mathcal S_{\mathcal F}$, and $\mathcal F{\restriction}I$ is a $\Sigma^1_n$-elementary substructure of $\U$.
If $I$ consists of all numbers of $\U$, then $A\cap I=A$, and $\mathcal F{\restriction}I$ is the structure of Lemma~\ref{lem:chain}.

We now cut a sequence of $\beta_n$-models at numbers computed from their $\omega$-jumps, as elementary cuts are usually obtained in models of arithmetic.
If numbers $t_0<t_1<\cdots$ are such that every arithmetical formula about the models with number parameters below $t_r$ that has a witness has one below $t_{r+1}$, then the numbers below some $t_r$ form an initial segment that is $\Delta^1_0$-elementary for the models in the sense of Definition~\ref{def:elem}.

For sets $Y$ and $Z$, let $Y=Z^{(\omega)}$ be the arithmetical formula saying that $(Y)_0=Z$ and $(Y)_{j+1}=\mathrm{TJ}((Y)_j)$ for every $j$; such a $Y$, the $\omega$-jump of $Z$, is unique if it exists, but need not exist in models of $\ACA$.
The truth of arithmetical formulas about $Z$ is computable relative to $Z^{(\omega)}$, uniformly in the formula: there is a Turing functional $\Phi$ such that, for every arithmetical formula $\xi(x,y,Z)$ with no other free variables,
\[
\ACA\vdash\forall x\forall y\forall Z\forall Y\bigl(Y=Z^{(\omega)}\to\bigl(\xi(x,y,Z)\leftrightarrow\Phi^Y(\gn{\xi},x,y)=1\bigr)\bigr),
\]
where $\Phi^Y(c,x,y)=1$ is the $\Sigma^0_1$-formula saying that $\Phi$ with oracle $Y$ halts on input $(c,x,y)$ with output $1$.
For a number $t$ and a set $Y$, which will be the $\omega$-jump $Z^{(\omega)}$ of a set $Z$, we want a number $\tvBound(t,Y)$ below which every arithmetical formula about $Z$ with code and number parameter at most $t$ that has a witness already has one, a bounded form of the Tarski--Vaught condition in Definition~\ref{def:elem}(i).
Since these formulas are decided by $\Phi^Y$, we define $\tvBound$ as follows.

\begin{definition}\label{def:g}
For a number $t$ and a set $Y$, let
\[
\tvBound(t,Y):=\mu u\left[\begin{aligned}
&u\ge(2t+2)^2\land{}\\
&(\forall c\le t)(\forall y\le t)\bigl(\exists x\,(\Phi^Y(c,x,y)=1)\to(\exists x\le u)\,(\Phi^Y(c,x,y)=1)\bigr)
\end{aligned}\right].
\]
\end{definition}

The bound $(2t+2)^2$ only makes the resulting cut closed under addition, multiplication and the pairing used in the proof of Lemma~\ref{lem:cut}.
The relation $u=\tvBound(t,Y)$ is arithmetical, and $\ACA$ proves that $\tvBound$ is a total function, since only finitely many pairs $(c,y)$ are involved.

\begin{definition}\label{def:cut}
Let $\U$ be a model of $\ACA$, and let $\M_0,\M_1,\dots$ be sets of $\U$, indexed by the standard natural numbers, such that, in $\U$, each $\M_{r+1}$ is a $\beta_n$-model with $(\M_{r+1})_0=\M_r$, and $\M_r^{(\omega)}$ exists for every $r$.
Let $\mathcal F$ be the family of the sets $\M_r$ with $r\ge1$ a standard natural number, put $t_0:=0$ and $t_{r+1}:=\tvBound(t_r,\M_r^{(\omega)})$ for standard natural numbers $r$, with $\tvBound$ as in Definition~\ref{def:g}, and let $I$ be the set of numbers $a$ of $\U$ with $a\le t_r$ for some standard natural number $r$.
We call $I$ the \emph{cut} of $\langle\M_r\mid r\in\omega\rangle$, and $\mathcal F{\restriction}I$ the restriction of $\langle\M_r\mid r\in\omega\rangle$ to its cut.
\end{definition}

\begin{lemma}\label{lem:cut}
Let $\U$, $\langle\M_r\mid r\in\omega\rangle$, $\mathcal F$ and $I$ be as in Definition~\ref{def:cut}.
Then $I$ is a $\Delta^1_0(\mathcal F)$-elementary initial segment of the numbers of $\U$, and $\mathcal F$ is directed in $\U$.
Hence, by Lemma~\ref{lem:chaincut}, the restriction $\mathcal F{\restriction}I$ of $\langle\M_r\mid r\in\omega\rangle$ to its cut is a model of $\ACA$ and a $\Sigma^1_n$-elementary substructure of $\U$, and its sets are the sets $(\M_r)_j$ with $r\ge1$ a standard natural number and $j\in I$.
\end{lemma}

\begin{proof}
Since $t_{r+1}\ge(2t_r+2)^2\ge(t_r+1)^2$, the set $I$ is an initial segment, it is closed under addition and multiplication, and $t_r\ge r$ for every $r$.
The family $\mathcal F$ is a chain in $\U$, and hence directed: $\M_r=(\M_{r+1})_0$ is a set of the model $\M_{r+1}$ of $\ACA$, so every set of $\M_r$, being computable from $\M_r$, is a set of $\M_{r+1}$.

To see that $I$ is $\Delta^1_0(\mathcal F)$-elementary, let an arithmetical formula $\xi(x,b,\vec Z)$ hold in $\U$ for some $x$, where $\vec Z$ are among the sets $\M_r$ and, by pairing, $b\in I$ is a single number.
Since $(\M_{r+1})_0=\M_r$ for every $r$, for every $i$ at least as large as the indices of $\vec Z$, each set $\M_r$ in $\vec Z$ is obtained from $\M_i$ by applying $A\mapsto(A)_0$ exactly $i-r$ times; so there is an arithmetical formula $\xi'(x,y,Z)$ such that, for every such $i$,
\[
\U\models\forall x\bigl(\xi(x,b,\vec Z)\leftrightarrow\xi'(x,\langle b,i\rangle,\M_i)\bigr).
\]
Take such an $i\ge1$ with $i>\gn{\xi'}$ and $b\le t_{i-1}$.
Then $\gn{\xi'}<i\le t_i$, and, as $i\le t_{i-1}+1$,
\[
\langle b,i\rangle\le(b+i+1)^2\le(2t_{i-1}+2)^2\le t_i.
\]
Since $\xi'(x,\langle b,i\rangle,\M_i)$ holds in $\U$ for some $x$, the definition of $\tvBound$ gives an $x$ with
\[
x\le\tvBound(t_i,\M_i^{(\omega)})=t_{i+1}
\]
such that $\xi'(x,\langle b,i\rangle,\M_i)$, that is, $\xi(x,b,\vec Z)$, holds in $\U$; and $x\in I$.
\end{proof}

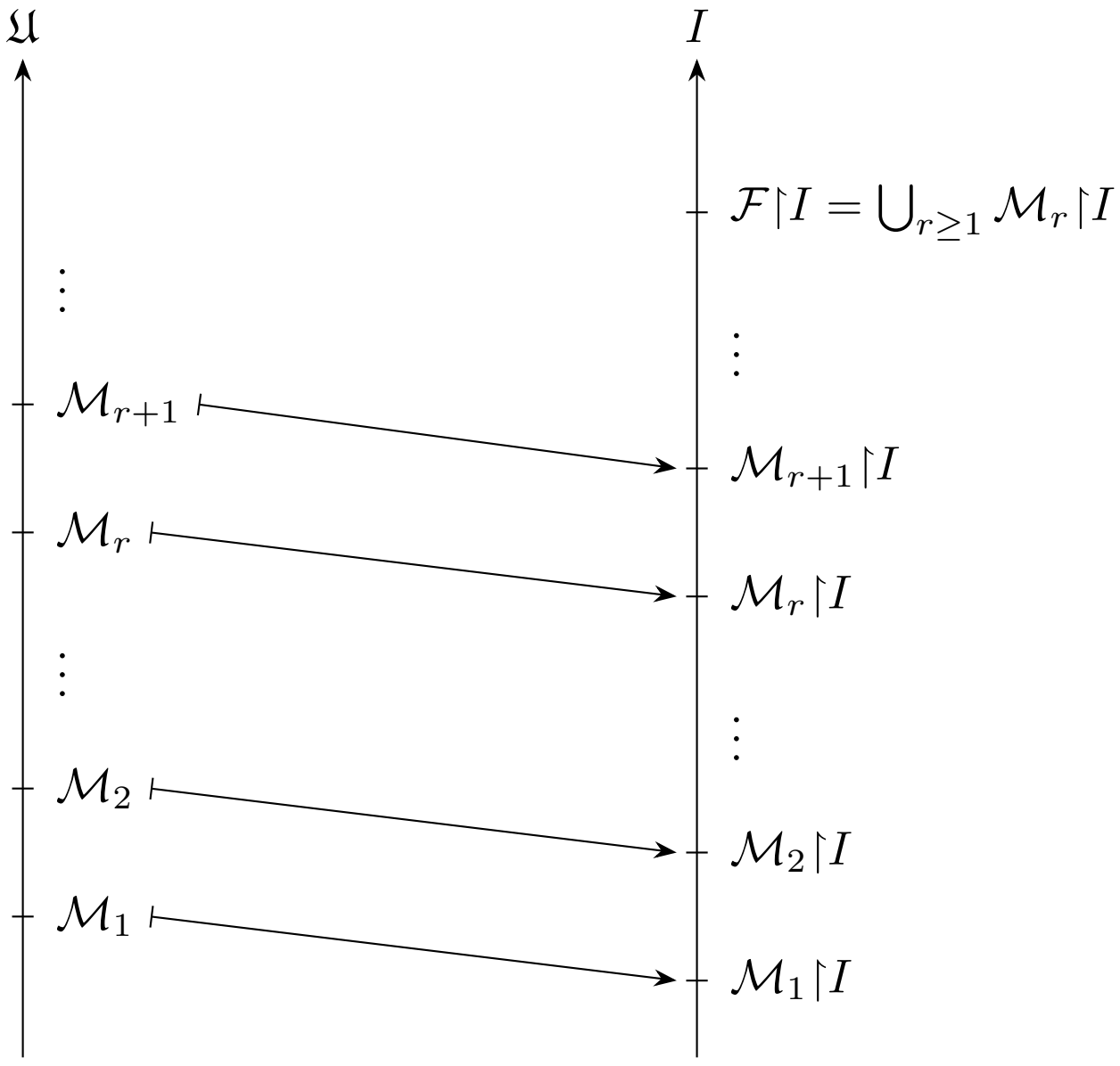
\begin{figure}[ht]
\centering
\begin{tikzpicture}[y=0.95cm,>=Stealth]
\draw[->] (0,-1.1) -- (0,6.7) node[above] {$\U$};
\draw[->] (5,-1.1) -- (5,6.7) node[above] {$I$};
\foreach \y/\a in {0/1,1/2,3/r,4/{r+1}} {
  \draw (-0.08,\y) -- (0.08,\y);
  \node[anchor=west] (L\y) at (0.12,\y) {$\M_{\a}$};
  \draw (4.92,\y-0.5) -- (5.08,\y-0.5);
  \node[anchor=west] at (5.12,\y-0.5) {$\M_{\a}{\restriction}I$};
  \draw[|->] (L\y.east) -- (4.85,\y-0.5);
}
\foreach \y in {2,5} {
  \node[anchor=west] at (0.12,\y) {$\vdots$};
  \node[anchor=west] at (5.12,\y-0.5) {$\vdots$};
}
\draw (4.92,5.5) -- (5.08,5.5);
\node[anchor=west] at (5.12,5.5) {$\mathcal F{\restriction}I=\bigcup_{r\ge1}\M_r{\restriction}I$};
\end{tikzpicture}
\caption{The restriction of a sequence $\langle\M_r\mid r\in\omega\rangle$ as in Definition~\ref{def:cut} to its cut $I$.}
\label{fig:cut}
\end{figure}

Figure~\ref{fig:cut} shows the structures involved.
In $\U$, the sets $\M_r$ with $r\ge1$ form a chain $\M_1\subseteq\M_2\subseteq\cdots$, as shown in the proof above.
Their restrictions to the cut form a chain $\M_1{\restriction}I\subseteq\M_2{\restriction}I\subseteq\cdots$ of substructures, as in the proof of Lemma~\ref{lem:chaincut}, and the restriction $\mathcal F{\restriction}I$ of $\langle\M_r\mid r\in\omega\rangle$ to its cut is the union of this chain.

\subsection{The limit of a sequence}\label{sec:limit}

For Proposition~\ref{prop:model}(i), we need a model in which the formula~\eqref{eq:ac} fails for some $\theta$.
We find such a failure in the restriction of a sequence $\langle\M_r\mid r\in\omega\rangle$ as in Definition~\ref{def:cut} to its cut, when the sequence is obtained by a single-valued $\Sigma^1_{n+1}$-formula $\sigma$.
We use the $\Pi^1_n$-formula $\isCodeSeg_\sigma(X,k,H)$ of Definition~\ref{def:code}, which says that $H$ codes an initial segment $\M_0=X,\M_1,\dots,\M_\ell$ of such a sequence with $t_\ell\ge k$.

In the restriction, every number $k$ is at most $t_\ell$ for some standard natural number $\ell$, and the initial segment of length $\ell$ is coded by a set of the restriction; so $\forall k\exists H\isCodeSeg_\sigma(\M_0,k,H)$ holds.
On the other hand, a set $W$ with $\forall k\isCodeSeg_\sigma(\M_0,k,(W)_k)$ would code the whole sequence, while each set of the restriction is computable from some $\M_m$ and so does not compute $\M_{m+1}$.
For this formula to single out the sequence, we use that $\sigma$ is single-valued, and for it to be $\Pi^1_n$, we assume that each step is witnessed inside a later $\beta_n$-model.

\begin{definition}\label{def:code}
Let $\sigma(X,Z,Y)$ be a $\Sigma^1_{n+1}$-formula with no other free variables.
\begin{enumerate}[label=(\roman*)]
\item A set $H$ \emph{codes} a tuple $(\ell,s_0,\dots,s_\ell,\M_0,\dots,\M_{\ell+1})$ of numbers $\ell$ and $s_i$ and sets $\M_i$ if
\begin{itemize}
\item $(H)_0=\{\ell\}$,
\item $((H)_{i+1})_0=\M_i$ for every $i\le\ell+1$, and
\item $((H)_{i+1})_1=\{s_i\}$ for every $i\le\ell$.
\end{itemize}
\item With $\tvBound$ as in Definition~\ref{def:g}, $\isCodeSeg_\sigma(X,k,H)$ is the formula saying that $H$ codes a tuple $(\ell,s_0,\dots,s_\ell,\M_0,\dots,\M_{\ell+1})$ with
\[
\begin{aligned}
&\M_0=X\land s_0=0\land s_\ell\ge k\land{}\\
&(\forall i<\ell)\left(\begin{aligned}
&\forall Y\bigl(Y=\M_i^{(\omega)}\to s_{i+1}=\tvBound(s_i,Y)\bigr)\land{}\\
&\M_{i+2}\text{ is a }\beta_n\text{-model}\land X,\M_i,\M_{i+1}\in\M_{i+2}\land{}\\
&\bigl(\M_{i+2}\models\sigma(X,\M_i,\M_{i+1})\bigr)
\end{aligned}\right).
\end{aligned}
\]
\end{enumerate}
\end{definition}

The formula $\isCodeSeg_\sigma$ is $\Pi^1_n$ by Proposition~\ref{prop:beta}(i), as $n\ge1$.
It is the formula described at the beginning of this subsection: the numbers $s_0,\dots,s_\ell$ are computed from $\M_0,\dots,\M_\ell$ as the numbers $t_r$ of Definition~\ref{def:cut}, and the $\beta_n$-models $\M_{i+2}$ witness that $\M_{i+1}$ is obtained from $\M_i$ by $\sigma$.

In the rest of this subsection, let $\U$, $\langle\M_r\mid r\in\omega\rangle$, $\mathcal F$, $t_r$ and $I$ be as in Definition~\ref{def:cut}, and let $\N:=\mathcal F{\restriction}I$ be the restriction of $\langle\M_r\mid r\in\omega\rangle$ to its cut.
By Lemma~\ref{lem:cut}, $\N$ is a model of $\ACA$ and a $\Sigma^1_n$-elementary substructure of $\U$; its sets are the sets $(\M_r)_j$ with $r\ge1$ a standard natural number and $j\in I$, and $I$ is $\Delta^1_0(\mathcal F)$-elementary.

\begin{lemma}\label{lem:limit}
Let $\sigma(X,Z,Y)$ be a $\Sigma^1_{n+1}$-formula with no other free variables, and let $\isCodeSeg_\sigma$ be as in Definition~\ref{def:code}.
Suppose that, in $\U$, the following hold for every standard natural number $r$:
\begin{enumerate}[label=(\alph*)]
\item every set $Y$ with $\sigma(\M_0,\M_r,Y)$ is equal to $\M_{r+1}$;
\item $\M_{r+2}\models\sigma(\M_0,\M_r,\M_{r+1})$.
\end{enumerate}
Then the following hold.
\begin{enumerate}[label=(\roman*)]
\item For every standard natural number $r$, some set $H$ of $\N$ satisfies $\isCodeSeg_\sigma(\M_0,t_r,H)$ in $\U$ and in $\N$. In particular, $\N\models\forall k\exists H\isCodeSeg_\sigma(\M_0,k,H)$.
\item $\N\not\models\exists W\forall k\isCodeSeg_\sigma(\M_0,k,(W)_k)$.
\end{enumerate}
\end{lemma}

\begin{proof}
(i) Let $H$ be the set that codes the tuple $(r,t_0,\dots,t_r,\M_0,\dots,\M_{r+1})$ and whose other columns are empty.
It is arithmetical in $\M_{r+1}$ with number parameters in $I$, so it is a set of the model $\M_{r+2}$ of $\ACA$, and its index can be taken in $I$ since $I$ is $\Delta^1_0(\mathcal F)$-elementary; thus $H\in\N$.
For $i<r$, the set $\M_i^{(\omega)}$ is the only $Y$ with $Y=\M_i^{(\omega)}$, the set $\M_{i+2}$ is a $\beta_n$-model containing $\M_0$, $\M_i$ and $\M_{i+1}$, and
\begin{align*}
t_{i+1}&=\tvBound(t_i,\M_i^{(\omega)}),\\
\M_{i+2}&\models\sigma(\M_0,\M_i,\M_{i+1})
\end{align*}
by the definition of $t_{i+1}$ and by (b).
So $\isCodeSeg_\sigma(\M_0,t_r,H)$ holds in $\U$, and hence in $\N$.
For the last claim, every $k\in I$ satisfies $k\le t_r$ for some standard natural number $r$, and $\isCodeSeg_\sigma(\M_0,t_r,H)$ implies $\isCodeSeg_\sigma(\M_0,k,H)$.

(ii) Suppose that $\N\models\forall k\isCodeSeg_\sigma(\M_0,k,(W)_k)$ for a set $W$ of $\M_m$ with index in $I$, and put $H:=(W)_{t_{m+1}}$.
As $\M_m$ is an $\omega$-model of $\ACA$ and $I$ is $\Delta^1_0(\mathcal F)$-elementary, $H$ is also a set of $\M_m$ with index in $I$.
Since $t_{m+1}\in I$ and $I$ is closed under pairing, $H\cap I$ is the column of $W\cap I$ with index $t_{m+1}$ in $\N$; so, under the identification after Lemma~\ref{lem:chaincut}, $H$ is the set $(W)_{t_{m+1}}$ of $\N$.
Then $\isCodeSeg_\sigma(\M_0,t_{m+1},H)$ holds in $\N$, and hence in $\U$.
Let $\ell$, $s_i$ and $\M'_i$ be the entries of the tuple coded by $H$, so that $s_\ell\ge t_{m+1}$.

\resetclaims
\begin{claim*}
For every standard natural number $i\le\ell$, we have $\M'_i=\M_i$ and $s_i=t_i$.
\end{claim*}

\begin{claimproof*}
By induction on $i$.
The case $i=0$ is clear.
Let $i<\ell$, and suppose that $\M'_i=\M_i$ and $s_i=t_i$.
Then $\M'_{i+2}$ is a $\beta_n$-model containing $\M_0$, $\M_i$ and $\M'_{i+1}$ with $\M'_{i+2}\models\sigma(\M_0,\M_i,\M'_{i+1})$, so $\sigma(\M_0,\M_i,\M'_{i+1})$ holds by upward absoluteness (Proposition~\ref{prop:beta}(iii)), and $\M'_{i+1}=\M_{i+1}$ by (a).
Moreover, as $\M_i^{(\omega)}$ exists,
\[
s_{i+1}=\tvBound(t_i,\M_i^{(\omega)})=t_{i+1}.\qedhere
\]
\end{claimproof*}

If $\ell\le m$, then $s_\ell=t_\ell<t_{m+1}$ by the claim, a contradiction.
So $m<\ell$, and by the claim
\[
\M_{m+1}=\M'_{m+1}\le_TH\le_TW\le_T\M_m,
\]
contradicting $\mathrm{TJ}(\M_m)\le_T\M_{m+1}$, which holds as $\M_{m+1}$ is an $\omega$-model of $\ACA$ containing $\M_m$.
\end{proof}

So the lemma uses only two properties of $\sigma$: the uniqueness (a), and (b), which says that each step of the sequence is witnessed by the model two steps later.

\subsection{Proof of Proposition~\ref{prop:model}}\label{sec:proofmodel}

Let $\sigma(X,Z,Y):\equiv\gamma(e,X,Z,Y)$, and put
\[
\varphi(X):\equiv\chi(X)\land\forall k\exists H\isCodeSeg_\sigma(X,k,H),
\]
with $\isCodeSeg_\sigma$ as in Definition~\ref{def:code}.
This is a $\Pi^1_{n+2}$-formula with $\ACA\vdash\forall X(\varphi(X)\to\chi(X))$, obtained primitive recursively from $\chi_0$ and $\gamma$, since the diagonal lemma gives $\isNext$, and hence $e$, primitive recursively.

\begin{proof}[Proof of Proposition~\ref{prop:model}]
Let $\U$ be a model of $R$, let $X_0$ be the interpretation of $\underline X$, and let $\langle\M_r\mid r\in\omega\rangle$ be the sequence given by $\M_0=X_0$ and $\gamma(e,X_0,\M_r,\M_{r+1})$ (Section~\ref{sec:next}).
It is a sequence as in Definition~\ref{def:cut}: in $\U$, each $\M_{r+1}$ is a $\beta_n$-model with $(\M_{r+1})_0=\M_r$, and $\M_r^{(\omega)}$ exists, since $R$ proves $\bRFN 1(\ACA)$ and hence $\Pi^1_1\text{-}\mathsf{CA}_0$ (Fact~\ref{fact:dc}(ii)).
Let $\mathcal F$, $t_r$ and $I$ be as in Definition~\ref{def:cut}, and let $\N:=\mathcal F{\restriction}I$ be the restriction of $\langle\M_r\mid r\in\omega\rangle$ to its cut, as in Section~\ref{sec:limit}.
The assumptions (a) and (b) of Lemma~\ref{lem:limit} hold for $\sigma$.
Indeed, (a) holds since $\gamma(e,X_0,\M_r,\M_{r+1})$ and, by $\Unif{n+1}(\gamma,X_0)$, at most one $Y$ satisfies $\gamma(e,X_0,\M_r,Y)$.
For (b), $\isNext(X_0,\M_{r+1},\M_{r+2})$ gives
\[
\M_{r+2}\models\bigl(\M_{r+1}=X_0\lor\gamma(e,X_0,(\M_{r+1})_0,\M_{r+1})\bigr).
\]
Here $\M_{r+1}\ne X_0$, as $X_0\le_T\M_r$ and $\mathrm{TJ}(\M_r)\le_T\M_{r+1}$, and $(\M_{r+1})_0=\M_r$; so $\M_{r+2}\models\gamma(e,X_0,\M_r,\M_{r+1})$.

\resetclaims
\begin{claim*}
$\N\models\chi(X_0)$.
\end{claim*}

\begin{claimproof*}
The set $X_0=\M_0=(\M_1)_0$ belongs to $\N$.
Every set $U$ of $\N$ is $(\M_{r+1})_i$ for some standard natural number $r$ and some $i\in I$.
Since $\M_{r+2}\models\exists W\forall i'\chi_0(X_0,(\M_{r+1})_{i'},(W)_{i'})$ by $\isNext(X_0,\M_{r+1},\M_{r+2})$, there is $j$ with
\[
\M_{r+2}\models\forall i'\chi_0(X_0,(\M_{r+1})_{i'},((\M_{r+2})_j)_{i'}),
\]
and $j$ can be taken in $I$ since $I$ is $\Delta^1_0(\mathcal F)$-elementary.
Then $W:=((\M_{r+2})_j)_i$ is a set of $\M_{r+2}$ whose index can be taken in $I$, so it is a set of $\N$, and $\chi_0(X_0,U,W)$ holds in $\M_{r+2}$, hence in $\U$ by $\Sigma^1_n$-absoluteness (Proposition~\ref{prop:beta}(ii)), and hence in $\N$.
So $\N\models\chi(X_0)$.
\end{claimproof*}

(i) By the claim and Lemma~\ref{lem:limit}, $\N$ is a model of $\ACA+\varphi(X_0)$ in which the formula $\exists W\forall k\isCodeSeg_\sigma(X_0,k,(W)_k)$ fails.
Suppose that for a formula $\psi(X)$
\[
\ACA\vdash\forall X\bigl(\varphi(X)\leftrightarrow\bRFN n(\ACA+\psi(\dot X))\bigr).
\]
By Theorem~\ref{thm:rule} for theories with a set constant (its last claim), applied to $T:=\ACA+\psi(\underline X)$, the theory $\ACA+\varphi(\underline X)$ is closed under the second rule of Theorem~\ref{thm:rule}.
It proves the first of the sentences
\begin{align*}
&\forall k\exists H\isCodeSeg_\sigma(\underline X,k,H),\\
&\exists W\forall k\isCodeSeg_\sigma(\underline X,k,(W)_k),
\end{align*}
and since $\isCodeSeg_\sigma$ is a $\Pi^1_n$-formula, by this rule it also proves the second, which fails in $\N$ with $\underline X$ interpreted by $X_0$, a contradiction.
Since this holds for every model $\U$ of $R$, and a consistent theory has a model, this proves (i).

(ii) Suppose that $\U$ is an $\omega$-model.
Then every number $k$ of $\U$ is a standard natural number, so $k\le t_k$, and Lemma~\ref{lem:limit}(i) gives a set $H$ of $\U$ with $\isCodeSeg_\sigma(X_0,t_k,H)$, and hence with $\isCodeSeg_\sigma(X_0,k,H)$, in $\U$.
Moreover, $\chi(X_0)$ holds in $\U$, since $\forall Z\exists W\forall i\chi_0(X_0,(Z)_i,(W)_i)$ does.
So $\U\models\varphi(X_0)$.

With $\varnothing$ in place of $\underline X$ and $X$, the same proof works with $X_0:=\varnothing$; then $X_0$ is also the empty set of $\N$, since $\varnothing\cap I=\varnothing$, and Theorem~\ref{thm:rule} is used without the constant.
\end{proof}

\subsection{\texorpdfstring{The Novikov--Kond\^o--Addison theorem}{The Novikov-Kondo-Addison theorem}}\label{sec:n1}

For $n=1$ the hypothesis of Theorem~\ref{thm:cons} on uniformization always holds, by the formalized Novikov--Kond\^o--Addison uniformization theorem in Fact~\ref{fact:NKA}.

\begin{lemma}\label{lem:unif}
$\Pi^1_1\text{-}\mathsf{CA}_0\vdash\Unif{2}(\gamma)$ for some $\Sigma^1_2$-formula $\gamma$.
\end{lemma}

\begin{proof}
Let $\gamma$ be the $\Pi^1_1$-formula $\hat\varphi$ of Fact~\ref{fact:NKA} for $\varphi:\equiv\mathsf{Tr}_{\Pi^1_1}(e,X,Z,Y)$ with the distinguished variable $Y$, regarded as a $\Sigma^1_2$-formula.
Then (1)--(3) of Fact~\ref{fact:NKA} give $\Unif 2(\gamma)$.
\end{proof}

\begin{corollary}\label{cor:cons}
Let $\chi(X)$ be a $\Pi^1_3$-formula with no free variables other than $X$, and let $\underline X$ be a new set constant.
If $\ACA+\chi(\underline X)$ is consistent, then $\beta$-model reflection is not uniformly invertible on the cone above $\chi(X)$.
If $\chi$ is a sentence, then $\beta$-model reflection is not invertible on the cone above $\chi$ if and only if $\ACA+\chi$ is consistent.
In particular, $\beta$-model reflection is not invertible on any consistent cone, and hence on any true cone.
\end{corollary}

\begin{proof}
By Fact~\ref{fact:dc}(ii), $\bRFN 1(\ACA)$ implies $\Pi^1_1\text{-}\mathsf{CA}_0$, so Theorem~\ref{thm:cons} applies by Lemma~\ref{lem:unif}.
If $\ACA+\chi$ is inconsistent, then every sentence in the cone above $\chi$ is $\ACA$-provably equivalent to $\bRFN 1(\ACA+\bot)$.
\end{proof}

\begin{corollary}\label{cor:eff}
There is a primitive recursive function sending each $\Pi^1_3$-sentence $\chi$ to a $\Pi^1_3$-sentence $\varphi_\chi$ with $\ACA\vdash\varphi_\chi\to\chi$ such that, if $\chi$ is true, then $\varphi_\chi$ is true and is not $\ACA$-provably equivalent to $\bRFN 1(\ACA+\psi)$ for any sentence $\psi$.
\end{corollary}

\begin{proof}
Write $\chi\equiv\forall U\exists W\chi_0(U,W)$ with $\chi_0$ a $\Pi^1_1$-formula, regard $\chi$ as a formula $\chi(X)$ in which $X$ does not occur, and let $\varphi_\chi$ be the sentence $\varphi(\varnothing)$ of Proposition~\ref{prop:model} for $n=1$, this $\chi$ and the formula $\gamma$ of Lemma~\ref{lem:unif}.
It is obtained primitive recursively from $\chi$, and $\ACA\vdash\varphi_\chi\to\chi$.
Suppose that $\chi$ is true, and let $\U$ be $(\omega,\mathcal P(\omega))$.
Then $\U$ satisfies $\bRFN 1(\ACA)$ and $\Unif 2(\gamma)$, and also $\forall Z\exists W\forall i\chi_0((Z)_i,(W)_i)$, since $\chi$ is true and, for the sets $U=(Z)_i$, sets $W$ with $\chi_0(U,W)$ can be collected by the axiom of choice.
So $\U$ is an $\omega$-model of the theory $R$ of Proposition~\ref{prop:model} with $\varnothing$ in place of $\underline X$, which is therefore consistent.
Hence $\varphi_\chi$ is true by Proposition~\ref{prop:model}(ii), and it is not $\ACA$-provably equivalent to $\bRFN 1(\ACA+\psi)$ for any sentence $\psi$ by Proposition~\ref{prop:model}(i).
\end{proof}

Since $\beta$-model reflection is not invertible on any true cone, the conclusion of Corollary~\ref{cor:jumps} for $n=1$ also follows from Corollary~\ref{cor:cons}.
Proposition~\ref{prop:IF} adds that, for $\chi$ holding in $\mathcal I_F$, the natural sentence $\chi\land\forall k\exists H\theta_F(k,H)$ in the cone above $\chi$ is not of the form $\bRFN 1(\ACA+\tau)$, whereas the sentence $\varphi_\chi$ of Corollary~\ref{cor:eff} is obtained by the diagonal lemma.

\subsection{The hyperarithmetical sets}\label{sec:n0}

Let $\mathrm{HYP}$ be the $\omega$-model of the hyperarithmetical sets~\cite[Section~VIII.3]{Sim09}.
For $n=0$, Corollary~\ref{cor:necessary}(i) gives an analogue of the last claim of Corollary~\ref{cor:cons}, with $\mathrm{HYP}$ in place of $(\omega,\mathcal P(\omega))$: $\omega$-model reflection is not invertible on the cone above any $\Pi^1_2$-sentence that holds in $\mathrm{HYP}$~\cite[Proposition~4.3]{Ich26}.
The proof there uses that $\mathrm{HYP}$ satisfies $\Sigma^1_1\text{-}\mathsf{DC}_0$~\cite[Corollary~VIII.4.17]{Sim09}, which proves $\omega$-model reflection for $\Sigma^1_3$-formulas (Fact~\ref{fact:dc}(iv)), so that $\ACA+\chi$ has a hyperarithmetical coded $\omega$-model for every such $\chi$, whereas every $\omega$-model of the instances of $\Sigma^1_1\text{-}\mathsf{AC}_0$ without set parameters contains all hyperarithmetical sets.

\subsection{Uniformization and second separation}\label{sec:incompat}

The hypotheses of Theorems~\ref{thm:sep} and~\ref{thm:cons} exclude each other.

\begin{proposition}\label{prop:excl}
Let $n\ge1$, and let $\gamma$, $\zeta$ and $\eta$ be as in Definitions~\ref{def:unif} and~\ref{def:sep}(i).
\begin{enumerate}[label=(\roman*)]
\item For all $\Sigma^1_{n+1}$-formulas $\sigma_0(k)$ and $\sigma_1(k)$ with no free variables other than $k$, there are $\Sigma^1_{n+1}$-formulas $\sigma_0'(k)$ and $\sigma_1'(k)$ with no free variables other than $k$ such that $\ACA+\Unif{n+1}(\gamma)$ proves that $\sigma_0'$ and $\sigma_1'$ reduce $\sigma_0$ and $\sigma_1$, that is, $\sigma_0'\to\sigma_0$, $\sigma_1'\to\sigma_1$, $\sigma_0\lor\sigma_1\to\sigma_0'\lor\sigma_1'$ and $\neg(\sigma_0'\land\sigma_1')$.
\item $\ACA\vdash\neg\bigl(\Unif{n+1}(\gamma)\land\Sep{n+1}(\zeta,\eta)\bigr)$.
\end{enumerate}
\end{proposition}

\begin{proof}
(i) Write $\sigma_l(k)\equiv\exists Y\pi_l(k,Y)$ with $\Pi^1_n$-formulas $\pi_l$ for $l<2$.
Let $c$ be the code of the $\Pi^1_n$-formula of $X$, $Z$ and $W$ saying that every $j\in Z$ satisfies $\pi_0(j,(W)_1)$ if $(W)_0=\varnothing$, and $\pi_1(j,(W)_1)$ otherwise, and put
\begin{align*}
\sigma_0'(k)&:\equiv\exists W\bigl(\gamma(c,\varnothing,\{k\},W)\land(W)_0=\varnothing\bigr),\\
\sigma_1'(k)&:\equiv\exists W\bigl(\gamma(c,\varnothing,\{k\},W)\land(W)_0\ne\varnothing\bigr).
\end{align*}
The four properties follow from $\Unif{n+1}(\gamma,\varnothing)$.

(ii) We argue as in~\cite{Ich26c}.
Let $\sigma_0'$ and $\sigma_1'$ be as in (i) for $\sigma_l(k):\equiv\neg\mathsf{Tr}_{\Pi^1_{n+1}}((k)_l,k,\varnothing)$ with $l<2$.
Let $e_0$ and $e_1$ be the codes of $\neg\sigma_0'(v)$ and $\neg\sigma_1'(v)$, and let $k$ be the pair of the codes of the formulas $\zeta(e_0,e_1,v,X)$ and $\eta(e_0,e_1,v,X)$ of $v$ and $X$, so that $\ACA$ proves $\sigma_0(k)\leftrightarrow\neg\zeta(e_0,e_1,k,\varnothing)$ and $\sigma_1(k)\leftrightarrow\neg\eta(e_0,e_1,k,\varnothing)$.
We argue in $\ACA+\Unif{n+1}(\gamma)+\Sep{n+1}(\zeta,\eta)$.
Since $\zeta$ and $\eta$ are exclusive, $\sigma_0(k)$ or $\sigma_1(k)$ holds, and hence $\sigma_0'(k)$ or $\sigma_1'(k)$.
If $\sigma_0'(k)$, then $\neg\sigma_1'(k)$, so $\zeta(e_0,e_1,k,\varnothing)$ by $\Sep{n+1}(\zeta,\eta)$, that is, $\neg\sigma_0(k)$, contradicting $\sigma_0'(k)$.
The case $\sigma_1'(k)$ is symmetric.
\end{proof}

\begin{corollary}\label{cor:excl}
Let $\zeta$ and $\eta$ be as in Definition~\ref{def:sep}(i).
\begin{enumerate}[label=(\roman*)]
\item For $n=1$, the theory $\ACA+\bRFN 1(\ACA+\Sep 2(\zeta,\eta))$ is inconsistent, and $\Pi^1_1\text{-}\mathsf{CA}_0$ refutes $\Sep 2(\zeta,\eta)$.
\item For $n=0$, the sentence $\Sep 1(\zeta,\eta)$ fails in $\mathrm{HYP}$.
\end{enumerate}
\end{corollary}

\begin{proof}
(i) By Lemma~\ref{lem:unif} and Proposition~\ref{prop:excl}(ii), $\Pi^1_1\text{-}\mathsf{CA}_0$ refutes $\Sep 2(\zeta,\eta)$.
By Fact~\ref{fact:dc}(ii) and Proposition~\ref{prop:rfn}(i), the theory $\ACA+\bRFN 1(\ACA+\Sep 2(\zeta,\eta))$ proves $\Pi^1_1\text{-}\mathsf{CA}_0$ and $\Sep 2(\zeta,\eta)$, so it is inconsistent.

(ii) Suppose that $\Sep 1(\zeta,\eta)$ holds in $\mathrm{HYP}$.
Since $\mathrm{HYP}$ satisfies $\omega$-model reflection for $\Sigma^1_3$-formulas (see Section~\ref{sec:n0}), it satisfies $\chi_{\zeta,\eta}$, and hence $\ATR$ by Corollary~\ref{cor:sepax}, contradicting~\cite[Proposition~V.2.6]{Sim09}.
\end{proof}

Thus, for $n=1$, both sides of the equivalence of Theorem~\ref{thm:sep} are refutable in $\ACA$, and the theorem gives no cone above a sentence that is consistent with $\ACA$.

As in the case of Theorem~\ref{thm:sep}, the uniformization property limits the scope of Theorem~\ref{thm:asym} for $n\ge1$.
The proof is a diagonal argument like that of Proposition~\ref{prop:excl}(ii), and it uses $\mathsf{Cov}_T(\mu,\nu)$ only as an axiom, not as a theorem of $T$.

\begin{corollary}\label{cor:asym}
Let $n\ge1$, let $T$, $\mu$ and $\nu$ be as in Definition~\ref{def:covexcl}, and let $\gamma$ be as in Definition~\ref{def:unif}.
Then $\ACA+\mathsf{Cov}_T(\mu,\nu)+\mathsf{Excl}_T(\mu,\nu)+\Unif{n+1}(\gamma,\varnothing)$ is inconsistent, and for $n=1$ so is $\ACA+\mathsf{Cov}_T(\mu,\nu)+\mathsf{Excl}_T(\mu,\nu)$.
If $\ACA+\bRFN n(T)$ proves $\mathsf{Cov}_T(\mu,\nu)$, in particular if $T$ proves it, then $\mathsf{Cov}_T(\mu,\nu)$ can be omitted from these theories.
\end{corollary}

\begin{proof}
We argue in $\ACA+\mathsf{Cov}_T(\mu,\nu)+\mathsf{Excl}_T(\mu,\nu)$.
As in the proof of Theorem~\ref{thm:asym}, $\mathsf{Excl}_T(\mu,\nu)$ implies $\bRFN n(T)$.
Let $\mu_0(e,v):\equiv\mu(e,v,\varnothing,\varnothing)$ and $\nu_0(e,v):\equiv\beta_n\mathsf{Prf}_T(v,\varnothing)\land\nu(e,v,\varnothing,\varnothing)$.
These are $\Pi^1_{n+1}$-formulas, and $\mathsf{Cov}_T(\mu,\nu)$ with $X=Y=\varnothing$ gives
\begin{align*}
\mathsf{Tr}_{\Pi^1_{n+1}}(e,v,\varnothing)\land\neg\beta_n\mathsf{Prf}_T(v,\varnothing)&\to\mu_0(e,v),\\
\beta_n\mathsf{Prf}_T(v,\varnothing)\land\neg\mathsf{Tr}_{\Pi^1_{n+1}}(e,v,\varnothing)&\to\nu_0(e,v).
\end{align*}

\resetclaims
\begin{claim}
$\neg(\mu_0(e,v)\land\nu_0(e,v))$ for all $e$ and $v$.
\end{claim}

\begin{claimproof}
Suppose $\mu_0(e,v)$ and $\nu_0(e,v)$.
Since $\beta_n\mathsf{Prf}_T(v,\varnothing)$, $\mathsf{Excl}_T(\mu,\nu)$ gives a $\beta_n$-model $\M$ of $T$ with $\M\not\models(\mu(e,v,\varnothing,\varnothing)\land\nu(e,v,\varnothing,\varnothing))$, as $\varnothing\in\M$.
But $\mu(e,v,\varnothing,\varnothing)$ and $\nu(e,v,\varnothing,\varnothing)$ hold, and hence hold in $\M$ by downward absoluteness (Proposition~\ref{prop:beta}(iii)), a contradiction.
\end{claimproof}

\begin{claim}
$\beta_n\mathsf{Prf}_T(\gn{\xi},\varnothing)\leftrightarrow\xi$ for every $\Pi^1_{n+1}$-sentence $\xi$.
\end{claim}

\begin{claimproof}
Since every $\omega$-model contains $\varnothing$, $\beta_n\mathsf{Prf}_T(\gn{\xi},\varnothing)$ says that $\xi$ holds in every $\beta_n$-model of $T$.
If $\xi$ holds, then it holds in every $\beta_n$-model by downward absoluteness.
If $\xi$ fails, write $\neg\xi\equiv\exists Z\pi(Z)$ with $\pi$ a $\Pi^1_n$-formula, and take $Z$ with $\pi(Z)$.
By $\bRFN n(T)$ there is a $\beta_n$-model $\M$ of $T$ containing $Z$, and $\M\models\pi(Z)$ by $\Sigma^1_n$-absoluteness (Proposition~\ref{prop:beta}(ii)), so $\xi$ fails in $\M$.
\end{claimproof}

\begin{claim}
Let $\kappa_0(e,v)$ and $\kappa_1(e,v)$ be $\Pi^1_{n+1}$-formulas with no other free variables such that $\mu_0\to\kappa_0$, $\nu_0\to\kappa_1$ and $\neg(\kappa_0\land\kappa_1)$ for all $e$ and $v$.
Then $\neg\kappa_0(e,v)\land\neg\kappa_1(e,v)$ for some $e$ and $v$.
\end{claim}

\begin{claimproof}
By the diagonal lemma there is a $\Pi^1_{n+1}$-formula $\theta(v,X)$ with $\ACA\vdash\theta(v,X)\leftrightarrow\kappa_1(\gn{\theta},v)$; put $e:=\gn{\theta}$, so that $\mathsf{Tr}_{\Pi^1_{n+1}}(e,v,\varnothing)\leftrightarrow\kappa_1(e,v)$ for all $v$.
By the diagonal lemma again there is a $\Pi^1_{n+1}$-sentence $\xi$ with $\ACA\vdash\xi\leftrightarrow\kappa_0(e,\gn{\xi})$; put $b:=\gn{\xi}$, so that $\beta_n\mathsf{Prf}_T(b,\varnothing)\leftrightarrow\kappa_0(e,b)$ by Claim~2.
If $\kappa_0(e,b)$, then $\neg\kappa_1(e,b)$, so $\beta_n\mathsf{Prf}_T(b,\varnothing)$ and $\neg\mathsf{Tr}_{\Pi^1_{n+1}}(e,b,\varnothing)$; hence $\nu_0(e,b)$ by the second implication above, and $\kappa_1(e,b)$, a contradiction.
If $\kappa_1(e,b)$, then $\neg\kappa_0(e,b)$, so $\mathsf{Tr}_{\Pi^1_{n+1}}(e,b,\varnothing)$ and $\neg\beta_n\mathsf{Prf}_T(b,\varnothing)$; hence $\mu_0(e,b)$ by the first implication, and $\kappa_0(e,b)$, a contradiction.
So $\neg\kappa_0(e,b)\land\neg\kappa_1(e,b)$.
\end{claimproof}

Now assume $\Unif{n+1}(\gamma,\varnothing)$.
The proof of Proposition~\ref{prop:excl}(i) uses $\Unif{n+1}(\gamma)$ only for $X=\varnothing$, so it gives $\Sigma^1_{n+1}$-formulas $\sigma_0'(k)$ and $\sigma_1'(k)$ that reduce $\neg\mu_0((k)_0,(k)_1)$ and $\neg\nu_0((k)_0,(k)_1)$.
By Claim~1, $\neg\mu_0\lor\neg\nu_0$ holds everywhere, so $\sigma_0'(k)\lor\sigma_1'(k)$ for all $k$.
Hence the $\Pi^1_{n+1}$-formulas $\kappa_l(e,v):\equiv\neg\sigma_l'(\langle e,v\rangle)$ for $l<2$ satisfy the hypotheses of Claim~3, whereas $\neg\kappa_0\land\neg\kappa_1$ contradicts $\neg(\sigma_0'\land\sigma_1')$.
For $n=1$, $\bRFN 1(T)$ implies $\Pi^1_1\text{-}\mathsf{CA}_0$ by Fact~\ref{fact:dc}(ii), and hence $\Unif 2(\gamma)$ for some $\gamma$ by Lemma~\ref{lem:unif}.

Finally, $\mathsf{Excl}_T(\mu,\nu)$ implies $\bRFN n(T)$, so $\mathsf{Cov}_T(\mu,\nu)$ can be omitted if $\ACA+\bRFN n(T)$ proves it; this is the case if $T$ proves it, by Proposition~\ref{prop:rfn}(i).
\end{proof}

\section{Dependence on the universe}\label{sec:univ}

The statement that $\beta_n$-model reflection is invertible on the cone above a given sentence $\chi$ is arithmetical, so it has the same truth value in all transitive models of $\mathsf{ZFC}$; only the truth of the sentences $\chi$ depends on the universe.
We therefore study the following set of natural numbers, using set-theoretic axioms that are as weak as we can make them.

\begin{definition}\label{def:spec}
For a transitive model $M$ of $\mathsf{ZFC}$, or an inner model $M$ such as $L$ or $M_k$ below, the \emph{invertibility spectrum} $\Inv(M)$ is the set of natural numbers $n$ such that, in $M$, $\beta_n$-model reflection is invertible on some true cone.
We write $\Inv(V)$ for the invertibility spectrum of the universe $V$.
\end{definition}

In $\mathsf{ZFC}$, the truth of $\Pi^1_{n+2}$-sentences is expressed by the satisfaction relation of $(\omega,\mathcal P(\omega))$, uniformly in $n$.
Since invertibility on the cone above a given sentence is arithmetical, $\Inv(M)$ is the set of $n$ such that $\beta_n$-model reflection is invertible on the cone above some $\Pi^1_{n+2}$-sentence that holds in $M$.
We have $0\in\Inv(M)$ by~\cite[Theorem~1.1]{Ich26} and $1\notin\Inv(M)$ by Corollary~\ref{cor:cons}.
We work in $\mathsf{ZFC}$, in which the $\Pi^1_{n+2}$-sentences $\Unif{n+1}(\gamma)$ (Definition~\ref{def:unif}) and $\Sep{n+1}(\zeta,\eta)$ (Definition~\ref{def:sep}(i)) are formal versions of the structural properties of Definitions~\ref{def:unifprop} and~\ref{def:struct}.

\begin{proposition}\label{prop:univ}
Let $n\ge1$ in (i) and $n\ge0$ in (ii).
\begin{enumerate}[label=(\roman*)]
\item If $\Unif{n+1}(\gamma)$ holds for some $\gamma$, in particular if $\Sigma^1_{n+1}$ has the uniformization property, then $\beta_n$-model reflection is not invertible on any true cone.
\item If $\Sep{n+1}(\zeta,\eta)$ holds for some $\zeta$ and $\eta$, equivalently, if $\Pi^1_{n+1}$ has the reduction property, and in particular if $\Pi^1_{n+1}$ has the uniformization property, then $\beta_n$-model reflection is invertible on some true cone.
\end{enumerate}
\end{proposition}

\begin{proof}
The first claims of (i) and (ii) follow from Corollaries~\ref{cor:unif-true} and~\ref{cor:sep} formalized in $\mathsf{ZFC}$, since their proofs are uniform in $\gamma$, $\zeta$, $\eta$ and $\chi$.
If $\Sigma^1_{n+1}$ has the uniformization property, then $\Unif{n+1}(\gamma)$ holds for a formula $\gamma$ defining a uniformization of $\mathsf{Tr}_{\Pi^1_n}(e,X,Z,Y)$ with respect to $Y$.
If $\Pi^1_{n+1}$ has the reduction property, then $\Red{n+1}(\zeta,\eta)$ (Definition~\ref{def:sep}(ii)), and hence $\Sep{n+1}(\zeta,\eta)$, holds for some $\zeta$ and $\eta$ by Proposition~\ref{prop:formal}.
Conversely, if $\Sep{n+1}(\zeta,\eta)$ holds for some $\zeta$ and $\eta$, then $\Sigma^1_{n+1}$ has the second separation property by Proposition~\ref{prop:formal}(ii), and hence $\Pi^1_{n+1}$ has the reduction property~\cite[Theorem~3.5]{Ich26c}.
If $\Pi^1_{n+1}$ has the uniformization property, then it has the reduction property by Proposition~\ref{prop:struct}(iv).
\end{proof}

The next proposition gives conditions under which these sentences fail.

\begin{proposition}\label{prop:nosep}
Let $n\ge0$ in (i) and $n\ge1$ in (ii).
\begin{enumerate}[label=(\roman*)]
\item If $\Sep{n+1}(\zeta,\eta)$ holds for some $\zeta$ and $\eta$, then $\Sep{n+2}(\zeta',\eta')$ fails for all $\zeta'$ and $\eta'$.
\item If $\Sigma^1_{n+1}$ has the separation property on $\omega$, then $\Unif{n+1}(\gamma)$ fails for all $\gamma$.
If $\Pi^1_{n+1}$ has the separation property on $\omega$, then $\Sep{n+1}(\zeta,\eta)$ fails for all $\zeta$ and $\eta$.
\end{enumerate}
\end{proposition}

\begin{proof}
For every $m\ge1$, the sentence $\Sep m(\zeta,\eta)$ with $\varnothing$ for its set variable gives the second separation property of $\Sigma^1_m$ on $\omega$.

(i) Since $\Sep{n+1}(\zeta,\eta)$ has a set variable, it gives the second separation property for lightface $\Sigma^1_{n+1}$-relations with set variables, and hence that of $\Pi^1_{n+2}$ on $\omega$~\cite{Ich26c}.
So $\Sigma^1_{n+2}$ does not have the second separation property on $\omega$~\cite{Ich26c}, and $\Sep{n+2}(\zeta',\eta')$ fails.

(ii) If $\Unif{n+1}(\gamma)$ holds, then $\Sigma^1_{n+1}$ has the reduction property on $\omega$ by Proposition~\ref{prop:excl}(i), and the reduction property excludes the separation property by Proposition~\ref{prop:struct}(v).
The separation property of $\Pi^1_{n+1}$ on $\omega$ excludes the second separation property of $\Sigma^1_{n+1}$ on $\omega$~\cite{Ich26c}, and hence $\Sep{n+1}(\zeta,\eta)$.
\end{proof}

\subsection{The constructible universe}

\begin{definition}\label{def:VL}
The formula $Y\in L(X)$ of~\cite[Definition~VII.5.8]{Sim09} is $\Sigma^1_2$ provably in $\ATR$; let $\isConstr(Y,X)$ be a $\Sigma^1_2$-formula that is $\ATR$-provably equivalent to $Y\in L(X)$.
Then $V=L$ is the $\Pi^1_3$-sentence $\forall Y\isConstr(Y,\varnothing)$.
\end{definition}

\begin{fact}[{\cite[Lemma~VII.6.15]{Sim09}}]\label{fact:unifL}
Let $k\ge0$, and let $\varphi(Y)$ be a $\Sigma^1_{k+3}$-formula with a distinguished free set variable $Y$, possibly with other free variables, in which $U$ does not occur freely.
Then there is a $\Sigma^1_{k+3}$-formula $\hat\varphi(U,Y)$ such that $\Sigma^1_{k+2}\text{-}\mathsf{AC}_0+\forall Y(Y\in L(U))$ proves
\begin{enumerate}[label=(\arabic*),conds]
\item $\forall Y(\hat\varphi(U,Y)\to\varphi(Y))$,
\item $\forall Z(\varphi(Z)\to\exists Y\hat\varphi(U,Y))$,
\item $\forall Y\forall Z((\hat\varphi(U,Y)\land\hat\varphi(U,Z))\to Y=Z)$.
\end{enumerate}
\end{fact}

\begin{lemma}\label{lem:unifL}
Let $n\ge2$.
Then $\Sigma^1_n\text{-}\mathsf{AC}_0+V=L\vdash\Unif{n+1}(\gamma)$ for some $\Sigma^1_{n+1}$-formula $\gamma$.
\end{lemma}

\begin{proof}
The theory $\Sigma^1_n\text{-}\mathsf{AC}_0$ proves $\ATR$, so in $\Sigma^1_n\text{-}\mathsf{AC}_0+V=L$ the sentence $V=L$ is equivalent to $\forall Y(Y\in L(\varnothing))$.
Let $\gamma$ be the $\Sigma^1_{n+1}$-formula obtained from the formula $\hat\varphi$ of Fact~\ref{fact:unifL}, for $k:=n-2$ and $\varphi:\equiv\mathsf{Tr}_{\Pi^1_n}(e,X,Z,Y)$ with the distinguished variable $Y$, by substituting $\varnothing$ for $U$.
Then (1)--(3) of Fact~\ref{fact:unifL} give $\Unif{n+1}(\gamma)$ in this theory.
\end{proof}

\begin{corollary}\label{cor:L}
Let $n\ge2$, let $\chi(X)$ be a $\Pi^1_{n+2}$-formula with no free variables other than $X$, and let $\underline X$ be a new set constant.
If $\ACA+\chi(\underline X)+V=L$ is consistent, then $\beta_n$-model reflection is not uniformly invertible on the cone above $\chi(X)$.
If $\chi$ is a sentence and $\ACA+\chi+V=L$ is consistent, then $\beta_n$-model reflection is not invertible on the cone above $\chi$.
In particular, $\beta_n$-model reflection is not invertible on the cone above any $\Pi^1_{n+2}$-sentence that holds in $L$.
\end{corollary}

\begin{proof}
The theory $\ACA+\bRFN n(\ACA)$ is equivalent to $\Sigma^1_n\text{-}\mathsf{SDC}_0$, and hence proves $\Sigma^1_n\text{-}\mathsf{AC}_0$, by Fact~\ref{fact:dc}(i) and~(iii).
So Theorem~\ref{thm:cons} applies to the $\Pi^1_{n+2}$-formula $\chi(X)\land V=L$ by Lemma~\ref{lem:unifL}, and the cone above $\chi(X)\land V=L$ is contained in the cone above $\chi(X)$.
For the last claim, if $\chi$ holds in $L$, then the $\omega$-model of all constructible sets satisfies $\ACA+\chi+V=L$.
\end{proof}

If $\chi(X_0)$ holds in $L$, then the formula $\varphi(X)$ of Proposition~\ref{prop:model} for $\chi(X)\land V=L$ and the formula $\gamma$ of Lemma~\ref{lem:unifL} is itself not $\ACA$-provably equivalent to $\bRFN n(\ACA+\psi(\dot X))$ for any formula $\psi(X)$, by Proposition~\ref{prop:model}(i): the $\omega$-model of all constructible sets, with $\underline X$ interpreted by $X_0$, is a model of the theory $R$ there.

Theorem~\ref{thm:cons} needs the uniformization only for the set constant $\underline X$.
So, with $U:=X$ in Fact~\ref{fact:unifL}, the proof of Corollary~\ref{cor:L} shows that $\beta_n$-model reflection is not uniformly invertible on the cone above $\chi(X)\land\forall Y\isConstr(Y,X)$ if $\ACA+\chi(\underline X)+\forall Y\isConstr(Y,\underline X)$ is consistent, with $\isConstr$ as in Definition~\ref{def:VL}.

\subsection{Inner models with Woodin cardinals}

Following~\cite[5A]{Mos09}, a well-ordering $\le$ of the Baire space $\mathcal N=\omega^\omega$ is $\Sigma^1_m$-good if $\Sigma^1_m$ is closed under $\le$-bounded quantification.

\begin{fact}\label{fact:good}
Let $m\ge2$.
\begin{enumerate}[label=(\roman*)]
\item \cite[5A.2 and the proof of 5A.4]{Mos09}
If $\mathcal N$ admits a $\Sigma^1_m$-good well-ordering of rank $\aleph_1$, then $\Sigma^1_{m+i}$ has the uniformization property for every $i$.
\item \cite[8F.7(iii)]{Mos09}
If $V=L$, then $\mathcal N$ admits a $\Sigma^1_2$-good well-ordering of rank $\aleph_1$.
\end{enumerate}
\end{fact}

Here~\cite[5A.4]{Mos09} is stated for $m=2$, and its proof uses~\cite[5A.2]{Mos09}, by which a $\Sigma^1_m$-good well-ordering of rank $\aleph_1$ is $\Sigma^1_{m+i}$-good for every $i$.

For $k\ge0$, let $M_k$ be the canonical inner model with $k$ Woodin cardinals, which exists if $M_k^\#$ exists; thus $M_0=L$.
In $M_k$, the reals admit a $\Sigma^1_{k+2}$-good well-ordering of rank $\aleph_1$~\cite{Ste95}.
For $k\ge1$, the largest Woodin cardinal of $M_k$ is a limit of measurable cardinals, so $M_k$ has $k-1$ Woodin cardinals with a measurable cardinal above them; hence, by the theorem of Martin and Steel~\cite{MS89}, every game on $\omega$ with a $\utilde{\boldsymbol\Pi}^1_k$-set, or equivalently with a $\utilde{\boldsymbol\Sigma}^1_k$-set, of plays won by I is determined in $M_k$.

\begin{proposition}\label{prop:Mk}
Let $k\ge0$ and $n\ge k+1$.
Then $\mathsf{ZFC}$, together with the statement that $\mathcal N$ admits a $\Sigma^1_{k+2}$-good well-ordering of rank $\aleph_1$, proves that $\beta_n$-model reflection is not invertible on any true cone.
In particular, if $k=0$ or $M_k^\#$ exists, then $\beta_n$-model reflection is not invertible on the cone above any $\Pi^1_{n+2}$-sentence that holds in $M_k$.
\end{proposition}

\begin{proof}
Since $n+1\ge k+2\ge2$, Fact~\ref{fact:good}(i) shows that $\Sigma^1_{n+1}$ has the uniformization property, and the first claim follows by Proposition~\ref{prop:univ}(i).
The second follows by applying the first in $M_k$, since invertibility on the cone above a given sentence is arithmetical.
\end{proof}

For $k=0$, Corollary~\ref{cor:L} gives more: it needs only the consistency of $\ACA+\chi+V=L$.
Corollary~\ref{cor:Mk} below treats the case $n\le k$.

\subsection{Projective determinacy}\label{sec:pd}

In a game on $\omega$, players I and II alternately play natural numbers, I producing a sequence $f$ and II a sequence $g$.
For a strategy $\sigma$ of I and a sequence $g$ we write $\sigma*g$ for the sequence played by I against $g$, and for a strategy $\tau$ of II and a sequence $f$ we write $f*\tau$ for the sequence played by II against $f$.
\begin{definition}\label{def:det}
For $m\ge1$, $\Det m$ is the statement that every game on $\omega$ whose set of plays won by I is defined by a $\Sigma^1_m$-formula with set parameters that is equivalent to a $\Pi^1_m$-formula with set parameters is determined.
\end{definition}

Using $\mathsf{Tr}_{\Sigma^1_m}$ and $\mathsf{Tr}_{\Pi^1_m}$, $\Det m$ is a $\Pi^1_{m+2}$-sentence; in $\mathsf{ZFC}$ it says that every game on $\omega$ with a $\utilde{\boldsymbol\Delta}^1_m$-set of plays won by I is determined.

\begin{fact}\label{fact:det}
Let $j\ge1$, and assume $\Det{2j}$.
\begin{enumerate}[label=(\roman*)]
\item \cite[4B.2, 4B.3 and 6B.2]{Mos09}
$\Pi^1_{2j+1}$ is normed.
\item \cite[6C.5]{Mos09}
$\Pi^1_{2j+1}$ and $\Sigma^1_{2j+2}$ have the uniformization property.
\end{enumerate}
\end{fact}

Here (i) follows from the norm on $\Pi^1_1$~\cite[4B.2]{Mos09} by applying~\cite[4B.3]{Mos09} and~\cite[6B.2]{Mos09} alternately.

\begin{proposition}\label{prop:PD}
\begin{enumerate}[label=(\roman*)]
\item If $n\ge3$ is odd, then $\mathsf{ZFC}+\Det{n-1}$ proves that $\beta_n$-model reflection is not invertible on any true cone.
\item If $n\ge2$ is even, then $\mathsf{ZFC}+\Det n$ proves that $\beta_n$-model reflection is invertible on some true cone.
\end{enumerate}
\end{proposition}

\begin{proof}
(i) By Fact~\ref{fact:det}(ii) for $2j:=n-1$, $\Sigma^1_{n+1}$ has the uniformization property, and Proposition~\ref{prop:univ}(i) applies.
(ii) By Fact~\ref{fact:det}(i) for $2j:=n$, $\Pi^1_{n+1}$ is normed, and hence has the reduction property by Proposition~\ref{prop:struct}(iii), and Proposition~\ref{prop:univ}(ii) applies.
\end{proof}

For $n=1$, the conclusion of (i) holds in $\mathsf{ZFC}$ by Corollary~\ref{cor:cons}, and for $n=0$, that of (ii) follows from~\cite[Theorem~1.1]{Ich26}.
Both conclusions hold under $\mathsf{PD}$.
In Section~\ref{sec:soa} we weaken the metatheory of (ii) to a theory of second-order arithmetic; for (i) this is done in~\cite{Ich26d}.
Combining Propositions~\ref{prop:Mk} and~\ref{prop:PD}, we obtain the following.

\begin{corollary}\label{cor:Mk}
Let $k\ge0$, and suppose that $k=0$ or $M_k^\#$ exists.
Then $\Inv(M_k)$ is the set of even numbers $n\le k$.
\end{corollary}

\begin{proof}
For $n\ge k+1$ this is Proposition~\ref{prop:Mk}.
Let $n\le k$; since invertibility on the cone above a given sentence is arithmetical, it suffices to argue in $M_k$.
For $n=0$, $\beta_0$-model reflection is invertible on the cone above the true sentence $\ATR$~\cite[Theorem~1.1]{Ich26}, and for $n=1$ it is not invertible on any true cone by Corollary~\ref{cor:cons}.
For $n\ge2$, $M_k$ satisfies $\Det{n-1}$ and $\Det n$, since $n\le k$, and Proposition~\ref{prop:PD} applies.
\end{proof}

For example, $2\notin\Inv(M_1)$ and $2\in\Inv(M_2)$.

\subsection{Forcing extensions}

By Proposition~\ref{prop:univ}(ii), $\mathsf{ZFC}$ together with the reduction property for $\Pi^1_{n+1}$ proves that $\beta_n$-model reflection is invertible on some true cone.
Hoffelner~\cite{Hof23} constructs a generic extension of $L$ in which $\Pi^1_3$ has the reduction property, and~\cite[Theorems~3.1 and~4.17]{Hof21} constructs, for each $k\ge0$, assuming that $M_k^\#$ exists if $k\ge1$, a generic extension of $M_k$ in which $\Pi^1_{k+3}$ has the uniformization property, and hence the reduction property.
By Proposition~\ref{prop:Mk}, the conclusion fails in $L$ and in $M_k$ themselves.
More recently, \cite[Theorem~B]{Hof26} constructs, for each $m\ge3$, a generic extension of $L$ in which $\Pi^1_m$ has the uniformization property, and hence the reduction property, without large cardinals.

\begin{theorem}\label{thm:indep}
Let $n\ge2$, and suppose that $\mathsf{ZFC}$ is consistent.
Then $\mathsf{ZFC}$ neither proves nor refutes that $\beta_n$-model reflection is invertible on some true cone.
\end{theorem}

\begin{proof}
By Proposition~\ref{prop:Mk} for $k=0$, the statement fails in every model of $\mathsf{ZFC}+V=L$, since $V=L$ implies that $\mathcal N$ admits a $\Sigma^1_2$-good well-ordering of rank $\aleph_1$ (Fact~\ref{fact:good}(ii)).
By~\cite[Theorem~B]{Hof26} with $m=n+1$, there is a generic extension of $L$ in which $\Pi^1_{n+1}$ has the uniformization property, so the statement holds there by Proposition~\ref{prop:univ}(ii); for $n=2$ the generic extension of~\cite{Hof23} can also be used.
\end{proof}

For odd $n\ge3$, Proposition~\ref{prop:PD} gives the failure under $\Det{n-1}$ as well, so for these $n$ the invertible cones come from~\cite{Hof21,Hof26}; for even $n$ they also come from $\Det n$.

Hoffelner~\cite[Theorem~1.3]{Hof25} also constructs, assuming only the consistency of $\mathsf{ZFC}$, a generic extension of $L$ in which $\Pi^1_3$ has the reduction property and $\Sigma^1_m$ has the uniformization property for every $m\ge4$.
So $\Inv(L[G])=\{0,2\}$ for this generic extension $L[G]$: for $n\le1$ this holds in $\mathsf{ZFC}$, and for $n\ge2$ it follows from Proposition~\ref{prop:univ}.
By Corollary~\ref{cor:Mk}, also $\Inv(M_2)=\{0,2\}$, but here no large cardinals are needed.

The generic extensions of~\cite{Hof21} give further invertibility spectra, and they also answer a question of Hoffelner.
In~\cite{Hof25} he remarked that it was wide open whether $\Pi^1_3$ and $\Pi^1_6$ can both have the uniformization property, and in~\cite[Question~2]{Hof21} he asks more generally whether the uniformization properties for $\Pi^1_n$ and $\Pi^1_m$ can be forced together for $n\ne m,m+1$.
Proposition~\ref{prop:Nk}(ii) below answers the former: both have the uniformization property in the generic extension $N_3$ of $M_3$ of~\cite[Theorem~4.17]{Hof21}.

\begin{proposition}\label{prop:Nk}
Let $k\ge1$, assume that $M_k^\#$ exists, and let $N_k$ be the generic extension of $M_k$ of~\cite[Theorem~4.17]{Hof21}, in which $\Pi^1_{k+3}$ has the uniformization property.
\begin{enumerate}[label=(\roman*)]
\item $\Inv(N_k)\cap\{0,\dots,k+3\}$ consists of the even $j\le k$ and of $k+2$.
\item Both $\Pi^1_3$ and $\Pi^1_6$ have the uniformization property in $N_3$, and $\Inv(N_3)\cap\{0,\dots,6\}=\{0,2,5\}$.
\end{enumerate}
\end{proposition}

\begin{proof}
(i) All the extensions in that construction are small in the sense of~\cite[Definition~4.3]{Hof21} (see~\cite[Section~4]{Hof21}), so $M_k$ is $\Sigma^1_{k+2}$-elementary in $N_k$ for real parameters from $M_k$~\cite[Theorem~4.6]{Hof21}.
For $j\le k$, a $\Pi^1_{j+2}$-sentence holds in $M_k$ if and only if it holds in $N_k$, and for $j=k+1$, a $\Pi^1_{k+3}$-sentence that holds in $N_k$ holds in $M_k$; since invertibility on the cone above a given sentence is arithmetical, Corollary~\ref{cor:Mk} gives the claim for $j\le k+1$.
Moreover, $k+2\in\Inv(N_k)$ by Proposition~\ref{prop:univ}(ii), and $k+3\notin\Inv(N_k)$ by Proposition~\ref{prop:univ}(i), since the uniformization property of $\Pi^1_{k+3}$ gives that of $\Sigma^1_{k+4}$.

(ii) The $\Pi^1_4$-sentence $\Det2$ holds in $M_3$ by the theorem of Martin and Steel~\cite{MS89}, and hence in $N_3$ by the elementarity in (i); so $\Pi^1_3$ has the uniformization property in $N_3$ by Fact~\ref{fact:det}(ii).
The rest is (i) for $k=3$.
\end{proof}

The dependence on the universe comes from the restriction to true cones.
The statement that $\beta_n$-model reflection is invertible on some consistent cone is arithmetical, and it is false for $n=1$ and, if $\mathsf{ZFC}$ is consistent, true for every $n\ne1$.

\begin{proposition}\label{prop:consistent}
Suppose that $\mathsf{ZFC}$ is consistent.
Then for every $n\ne1$, $\beta_n$-model reflection is invertible on some consistent cone.
For $n=1$ it is not invertible on any consistent cone.
\end{proposition}

\begin{proof}
For $n=1$ this is Corollary~\ref{cor:cons}, and for $n=0$ the cone above $\ATR$ is consistent and $\omega$-model reflection is invertible on it~\cite[Theorem~1.1]{Ich26}.
Let $n\ge2$.
In the proof of~\cite[Theorem~B]{Hof26} with $m=n+1$, the uniformization of $\Pi^1_{n+1}$-relations is defined by formulas given explicitly by the construction, and $\mathsf{ZFC}+V=L$ proves that some forcing notion forces them to uniformize every $\Pi^1_{n+1}$-relation.
So, by the proof of Proposition~\ref{prop:univ}(ii), there are $\zeta$ and $\eta$ such that $\mathsf{ZFC}+V=L$ proves that some forcing notion forces $\Sep{n+1}(\zeta,\eta)$, and hence $\mathsf{ZFC}+\Sep{n+1}(\zeta,\eta)$ is consistent.
Since $\mathsf{ZFC}$ proves $\Sigma^1_{n+1}\text{-}\mathsf{DC}_0$, it proves $\chi_{\zeta,\eta}$ from $\Sep{n+1}(\zeta,\eta)$ by Corollary~\ref{cor:sep}, so the cone above $\chi_{\zeta,\eta}$ is consistent, and $\beta_n$-model reflection is invertible on it by Corollary~\ref{cor:sep}.
\end{proof}

\subsection{The implications of Figure~\ref{fig:impl}}\label{sec:fig}

Let $n\ge1$.
The solid arrows of Figure~\ref{fig:impl} are proved in $\mathsf{ZFC}$ as follows, from top to bottom.
\begin{itemize}
\item If $\Pi^1_{n+1}$ has the uniformization property, then it has the reduction property (Proposition~\ref{prop:struct}(iv)).
\item The reduction property of $\Pi^1_{n+1}$, the normedness of $\Pi^1_{n+1}$ and the second separation property of $\Sigma^1_{n+1}$ with set variables are equivalent~\cite[Theorems~3.5 and~B]{Ich26c}, and they hold if and only if $\Sep{n+1}(\zeta,\eta)$ holds for some $\zeta$ and $\eta$ (Proposition~\ref{prop:formal}(ii)).
In this case, $\beta_n$-model reflection is invertible on some true cone, that is, $n\in\Inv(V)$ (Proposition~\ref{prop:univ}(ii)), and $\Pi^1_{n+1}$ has the reduction property on $\omega$.
\item The reduction property of $\Pi^1_{n+1}$ on $\omega$, the linearity of $\Pi^1_{n+1}$ and the second separation property of $\Sigma^1_{n+1}$ on $\omega$ are equivalent~\cite[Theorem~A]{Ich26c}.
They imply that $\Sigma^1_{n+1}$ has the separation property on $\omega$ (Proposition~\ref{prop:struct}(v)).
\item If $\Sigma^1_{n+1}$ has the uniformization property, then $\beta_n$-model reflection is not invertible on any true cone (Proposition~\ref{prop:univ}(i)).
Moreover, $\Sigma^1_{n+1}$ then has the reduction property, so it does not have the separation property on $\omega$ (Proposition~\ref{prop:struct}(v)), and $\Pi^1_{n+1}$ is not linear by the previous item.
\end{itemize}
The reduction property of $\Pi^1_{n+1}$ is itself equivalent to a form of linearity: in~\cite{Ich26c} we call $\Pi^1_{n+1}$ \emph{uniformly linear} if a single computably enumerable theory in the language expanded by a set constant witnesses its linearity for every interpretation of the constant, and show that this holds if and only if $\Pi^1_{n+1}$ has the reduction property~\cite[Theorem~6.5]{Ich26c}.

The figure does not show the formal sentences $\Unif{n+1}(\gamma)$ of Definition~\ref{def:unif}, one of which holds if $\Sigma^1_{n+1}$ has the uniformization property.
Each of the following excludes $\Unif{n+1}(\gamma)$ for every $\gamma$:
\begin{itemize}
\item invertibility on some true cone, by Proposition~\ref{prop:univ}(i);
\item the separation property of $\Sigma^1_{n+1}$ on $\omega$, by Proposition~\ref{prop:nosep}(ii);
\item the linearity of $\Pi^1_{n+1}$: if $\Unif{n+1}(\gamma)$ holds, then $\Sigma^1_{n+1}$ has the reduction property on $\omega$ by Proposition~\ref{prop:excl}(i), and hence not the second separation property on $\omega$~\cite{Ich26c}.
\end{itemize}

\begin{remark}\label{rem:crossed}
If $\mathsf{ZFC}$ is consistent, the crossed arrows of Figure~\ref{fig:impl} are not provable in $\mathsf{ZFC}$.
For $n\ge2$, in the generic extension of $L$ of Kanovei and Lyubetsky~\cite[Theorem~1]{KL22}, $\Sigma^1_{n+1}$ and $\Pi^1_{n+1}$ both have the separation property on $\omega$, but $\Pi^1_{n+1}$ is not linear~\cite{Ich26c}; so $\mathsf{ZFC}$ does not prove that the separation property of $\Sigma^1_{n+1}$ on $\omega$ implies its second separation property on $\omega$.
For $n=2$, linearity does not imply invertibility: if $\mathsf{ZFC}$ is consistent, then so is $\mathsf{ZFC}$ together with the statement that $\Pi^1_3$ is linear and $2\notin\Inv(V)$.
To see this, work in the generic extension of~\cite{Hof23}, in which $\Pi^1_3$ has the reduction property, and let $A$ be a real coding a witness for each true $\Sigma^1_3$-sentence.
By Shoenfield's absoluteness theorem~\cite[8F.10]{Mos09}, this extension and $L[A]$ have the same true $\Sigma^1_3$-sentences, and hence the same $\Pi^1_3$-subsets of $\omega$, defined by the same formulas.
So $\Pi^1_3$ has the reduction property on $\omega$ in $L[A]$, and hence $\Sigma^1_3$ has the second separation property on $\omega$ there, that is, $\Pi^1_3$ is linear~\cite{Ich26c}.

It remains to show that $2\notin\Inv(V)$ if $V=L[A]$ for a real $A$.
We argue in $\mathsf{ZFC}+V=L[A]$.
Let $\lambda(X)$ be the $\Pi^1_3$-formula $\forall Y\isConstr(Y,X)$, so that $\lambda(A)$ holds.
Fact~\ref{fact:unifL} for $k:=0$, applied to $\mathsf{Tr}_{\Pi^1_2}(e,X,Z,Y)$ with the distinguished variable $Y$, followed by the substitution of $X$ for $U$, gives a $\Sigma^1_3$-formula $\gamma(e,X,Z,Y)$ such that $\Unif 3(\gamma,X)$ holds for every $X$ with $\lambda(X)$.
Let $\chi\equiv\forall U\exists W\chi_0(U,W)$ be a true $\Pi^1_4$-sentence, where $\chi_0$ is a $\Pi^1_2$-formula, and write $\sigma(e,X,i,Y)$ for $\gamma(e,X,\{i\},Y)$.
By the diagonal lemma there is a $\Pi^1_2$-formula $\xi(X,Z,\M)$ with code $e$ saying that $Z=\{i\}$ for some $i$, that $\M$ is a $\beta_2$-model of $\ACA+\chi$ with $X\in\M$, and that
\[
\M\models\forall U(\forall j<i)\bigl(\neg\lambda(U)\lor\exists Y\sigma(e,U,j,Y)\bigr).
\]

We show by strong induction on $i$ that, for every $X$ with $\lambda(X)$, exactly one set $\M^X_i$ satisfies $\sigma(e,X,i,\M^X_i)$, and that this set satisfies $\xi(X,\{i\},\M^X_i)$.
By the induction hypothesis, the sentence after $\M\models$ in the display holds.
So a countable elementary substructure of $(\omega,\mathcal P(\omega))$ containing $X$ has a code $\M$ with $\xi(X,\{i\},\M)$, that is, $\mathsf{Tr}_{\Pi^1_2}(e,X,\{i\},\M)$.
Then $\Unif 3(\gamma,X)$ gives exactly one $\M'$ with $\gamma(e,X,\{i\},\M')$, and it satisfies $\mathsf{Tr}_{\Pi^1_2}(e,X,\{i\},\M')$.

Let $\M_i:=\M^A_i$ for $i\in\omega$.
By Proposition~\ref{prop:beta}(iii), $\M_{i+1}\models\lambda(A)$, so $\M_{i+1}\models\exists Y\sigma(e,A,i,Y)$ by the display.
Again by Proposition~\ref{prop:beta}(iii), such a $Y$ satisfies $\sigma(e,A,i,Y)$, so $Y=\M_i$; hence $\M_i$ is a set of $\M_{i+1}$, and $\M_i\subseteq\M_{i+1}$.
By Lemma~\ref{lem:chain}, the structure $\N$ whose sets are those of the models $\M_i$ is a model of $\ACA$ and a $\Sigma^1_2$-elementary substructure of $(\omega,\mathcal P(\omega))$.
It satisfies $\chi$: for $U\in\M_i$ there is $W\in\M_i$ with $\M_i\models\chi_0(U,W)$, and $\chi_0(U,W)$ holds, hence holds in $\N$.

Let $\theta(j,Y,Z)$ be the $\Sigma^1_3$-formula $\neg\lambda(Z)\lor\sigma(e,Z,j,Y)$, which has no set parameters.
For $Z\in\N$ and $j$, take $i>j$ with $Z\in\M_i$; then $\M_i\models\exists Y\theta(j,Y,Z)$ by the display, and so $\N\models\exists Y\theta(j,Y,Z)$, since $\M_i$ and $\N$ are $\Sigma^1_2$-elementary substructures of $(\omega,\mathcal P(\omega))$.
Suppose that $W\in\N$ satisfies $\N\models\forall j\theta(j,(W)_j,A)$.
Since $\N\models\lambda(A)$, we have $\N\models\sigma(e,A,j,(W)_j)$, hence $\sigma(e,A,j,(W)_j)$, and so $(W)_j=\M_j$ for every $j$.
Taking $m$ with $W\in\M_m$, we get $\M_m=(W)_m\in\M_m$, which is impossible, since $\{j:j\notin(\M_m)_j\}$ would be a set of $\M_m$.
So the formula~\eqref{eq:ac} for $\theta$ fails in the model $\N$ of $\ACA+\chi$, and by Corollary~\ref{cor:necessary}(i), $\beta_2$-model reflection is not invertible on the cone above $\chi$.
The same argument, with Fact~\ref{fact:unifL} for $k:=n-2$, shows that $n\notin\Inv(V)$ for every $n\ge2$ if $V=L[A]$ for a real $A$.

In the model $L[A]$ above, $\Unif{3}(\gamma)$ fails for all $\gamma$, since $\Pi^1_3$ is linear, and $\Sep{3}(\zeta,\eta)$ fails for all $\zeta$ and $\eta$, since $2\notin\Inv(V)$.
So for $n=2$, neither linearity nor the failure of $\Unif{3}(\gamma)$ for all $\gamma$ implies invertibility in $\mathsf{ZFC}$, and linearity does not imply uniform linearity.
\end{remark}

The implication of the dashed arrow from invertibility to linearity holds when the invertibility is given by Theorem~\ref{thm:asym}.
Indeed, let $T$, $\mu$ and $\nu$ be as in Definition~\ref{def:covexcl}; if $T$ proves $\mathsf{Cov}_T(\mu,\nu)$ and $\mathsf{Excl}_T(\mu,\nu)$ is true, then $\bRFN n(T)$ is true, hence so is $\mathsf{Cov}_T(\mu,\nu)$ by Proposition~\ref{prop:rfn}(i), and the following applies.

\begin{proposition}\label{prop:asymlin}
Let $n\ge1$, and let $T$, $\mu$ and $\nu$ be as in Definition~\ref{def:covexcl}.
If $\mathsf{Cov}_T(\mu,\nu)$ and $\mathsf{Excl}_T(\mu,\nu)$ hold, then $\Sigma^1_{n+1}$ has the second separation property on $\omega$, that is, $\Pi^1_{n+1}$ is linear~\cite{Ich26c}.
\end{proposition}

\begin{proof}
Let $\mu_0$ and $\nu_0$ be as in the proof of Corollary~\ref{cor:asym}; they are exclusive by Claim~1 there, and $\bRFN n(T)$ holds since $\mathsf{Excl}_T(\mu,\nu)$ does.
Let $A$ and $B$ be $\Sigma^1_{n+1}$-subsets of $\omega$, defined by $\neg\pi_0(k)$ and $\neg\pi_1(k)$ with $\Pi^1_{n+1}$-formulas $\pi_0$ and $\pi_1$.
Replacing $\pi_0(k)$ by $\pi_0(k)\land k=k$ if necessary, we may assume that $k$ occurs freely in $\pi_0$, so that the codes of the sentences $\pi_0(\underline k)$ below are pairwise distinct.
For each $k$ let $b(k)$ be the code of the $\Pi^1_{n+1}$-sentence $\pi_0(\underline k)$, where $\underline k$ is the numeral of $k$, and let $e$ be the code of the $\Pi^1_{n+1}$-formula $\theta(v,X):\equiv\forall k\,(v=b(k)\to\pi_1(k))$, so that $\mathsf{Tr}_{\Pi^1_{n+1}}(e,b(k),\varnothing)\leftrightarrow\pi_1(k)$ for all $k$.

The equivalence of $\mathsf{Sat}(\M,\gn{\varphi})$ and $\M\models\varphi$ after Definition~\ref{def:prv}, which $\ACA$ proves for each $\varphi$, holds in $\mathsf{ZFC}$ for all $\Pi^1_{n+3}$-sentences $\varphi$ at once, by the soundness theorem for $(\omega,\mathcal P(\omega))$.
So, for every $k$, $\beta_n\mathsf{Prf}_T(b(k),\varnothing)$ says that $\pi_0(k)$ holds in every $\beta_n$-model of $T$, and the proof of Claim~2 there gives $\beta_n\mathsf{Prf}_T(b(k),\varnothing)\leftrightarrow\pi_0(k)$.

Now $A\setminus B$ is the set of $k$ with $\pi_1(k)\land\neg\pi_0(k)$, that is, with $\mathsf{Tr}_{\Pi^1_{n+1}}(e,b(k),\varnothing)\land\neg\beta_n\mathsf{Prf}_T(b(k),\varnothing)$, so $\mathsf{Cov}_T(\mu,\nu)$ gives $A\setminus B\subseteq\{k:\mu_0(e,b(k))\}$.
Similarly, $B\setminus A\subseteq\{k:\nu_0(e,b(k))\}$.
These two sets are disjoint and defined by $\Pi^1_{n+1}$-formulas without set parameters.
\end{proof}

\section{Determinacy in second-order arithmetic}\label{sec:soa}

In Proposition~\ref{prop:PD} the metatheory is $\mathsf{ZFC}$ with a determinacy axiom.
It can be weakened to a theory of second-order arithmetic, in which a true $\Pi^1_{n+2}$-sentence $\chi$ means one with $\mathsf{Tr}_{\Pi^1_{n+2}}(\gn{\chi})$, and a true cone the cone above such a sentence.
We do this for even $n\ge2$, formalizing the first periodicity theorem~\cite[6B.1]{Mos09}.
Under determinacy, the formalization (Lemmas~\ref{lem:unifdet} and~\ref{lem:norms} and Propositions~\ref{prop:red} and~\ref{prop:detac}) does not use dependent choice, and it is also the basis of~\cite{Ich26c} and~\cite{Ich26d}.
Its application to $\beta_n$-model reflection here (Theorem~\ref{thm:betaeven}) still uses $\Sigma^1_{n+1}\text{-}\mathsf{DC}_0$, which $\ACA+\Det n$ does not prove (Proposition~\ref{prop:nodc}).
In this section, tuples of variables are coded by single sets, and quasi-norms are those of Definition~\ref{def:norm}.
In a game, each player plays a sequence of natural numbers, as in Section~\ref{sec:pd}, and a player who plays a set $Y$ plays a sequence $h$ with $Y=\{i:h(i)=1\}$.
For a sequence $f$, let $f^-$ be the sequence with $f^-(i)=f(i+1)$, and for numbers $j_0,\dots,j_k$ let $\langle j_0,\dots,j_k\rangle{}^\frown f$ be the sequence $j_0,\dots,j_k,f(0),f(1),\dots$.

We first collect consequences of $\Det m$ that we use throughout this section.

\begin{lemma}\label{lem:unifdet}
Let $m\ge1$, let $T$ extend $\ACA+\Det m$, let $\alpha(j,f,g,P)$ be a $\Sigma^1_m$-formula and $\alpha'(j,f,g,P)$ a $\Pi^1_m$-formula with no other free variables, and for a set $P$ let $\mathcal G_j$ be the game in which I plays $f$, II plays $g$, and I wins if and only if $\alpha(j,f,g,P)$.
Then $T$ proves that, for every $P$, if $\forall j\forall f\forall g\bigl(\alpha(j,f,g,P)\leftrightarrow\alpha'(j,f,g,P)\bigr)$, then there are a set $D$ and a sequence $\langle\rho_j\mid j\in\mathbb N\rangle$ such that $\rho_j$ is a winning strategy of I in $\mathcal G_j$ for $j\in D$, and of II for $j\notin D$.
Moreover, $T$ proves $\Pi^1_m\text{-}\mathsf{CA}_0$ and $\Sigma^1_m\text{-}\mathsf{AC}_0$, and hence induction for $\Sigma^1_m$- and $\Pi^1_m$-formulas.
\end{lemma}

\begin{proof}
We argue in $T$, fix $P$, which we omit from the notation, and assume $\forall j\forall f\forall g\bigl(\alpha(j,f,g)\leftrightarrow\alpha'(j,f,g)\bigr)$.
Consider the following game $\mathcal G$, in which I plays $f$ and II plays $g$.
\begin{game}
\item[Moves] I plays $j:=f(0)$, and II answers $c:=g(0)$.
If $c=0$, they then play $\mathcal G_j$, with I playing $f^-$ and II playing $g^-$.
If $c\ne0$, they play $\mathcal G_j$ with the roles exchanged: I plays $f(1)$, which is ignored, and then II plays $g^-$ as player I of $\mathcal G_j$ and I plays $f^{--}$ as player II of $\mathcal G_j$.
\item[Winning condition] I wins if and only if
\[
\bigl(c=0\land\alpha(j,f^-,g^-)\bigr)\lor\bigl(c\ne0\land\neg\alpha(j,g^-,f^{--})\bigr).
\]
\end{game}
Replacing $\alpha$ by $\alpha'$ in the second disjunct gives a $\Sigma^1_m$-formula, and in the first disjunct a $\Pi^1_m$-formula, both equivalent to the winning condition; so $\mathcal G$ is determined.
If I had a winning strategy in $\mathcal G$, with first move $j$, then its continuations after $c=0$ and after $c=1$ would be winning strategies of I and of II in $\mathcal G_j$, and playing them against each other would give a play of $\mathcal G_j$ won by both.
So II has a winning strategy $\tau$ in $\mathcal G$.
Let $D$ be the set of $j$ that $\tau$ answers by a nonzero number.
For $j\in D$, let $\rho_j$ be the strategy of I in $\mathcal G_j$ that answers $g$ by $\bigl((\langle j,0\rangle{}^\frown g)*\tau\bigr)^-$, and for $j\notin D$, let $\rho_j$ be the strategy of II in $\mathcal G_j$ that answers $f$ by $\bigl((\langle j\rangle{}^\frown f)*\tau\bigr)^-$.
These strategies are winning, since $\tau$ is, and the sequence $\langle\rho_j\mid j\in\mathbb N\rangle$ is computable from $\tau$.

In the instances of $\Pi^1_m\text{-}\mathsf{CA}_0$ and $\Sigma^1_m\text{-}\mathsf{AC}_0$ below, we likewise fix the set parameters, coded by a single set, and omit them.
For $\Pi^1_m\text{-}\mathsf{CA}_0$, let $\theta(j)\equiv\forall Y\xi(j,Y)$ with $\xi$ a $\Sigma^1_{m-1}$-formula, arithmetical if $m=1$, and consider the following game $\mathcal G'$, in which I plays $f$ and II plays $g$.
\begin{game}
\item[Moves] I plays $j:=f(0)$, and II answers $c:=g(0)$.
If $c=1$, I then plays the set $Y$ given by $f^-$; otherwise II then plays the set $Y$ given by $g^-$.
The other moves are ignored.
\item[Winning condition] I wins if and only if
\[
\bigl(c=1\land\neg\xi(j,Y)\bigr)\lor\bigl(c\ne1\land\xi(j,Y)\bigr).
\]
\end{game}
The winning condition is a Boolean combination of $\Sigma^1_{m-1}$-formulas, so $\mathcal G'$ is determined.
I has no winning strategy, since against the first move $j$, II wins by $c=1$ if $\theta(j)$, and otherwise by $c=0$ and some $Y$ with $\neg\xi(j,Y)$.
So II has a winning strategy $\tau$, and $\{j:\theta(j)\}$ is the set of $j$ that $\tau$ answers by $1$.

For $\Sigma^1_m\text{-}\mathsf{AC}_0$ it suffices, by pairing, to consider $\forall k\exists Y\xi(k,Y)$ with $\xi$ a $\Pi^1_{m-1}$-formula, and the following game $\mathcal G''$, in which I plays $f$ and II plays $g$.
\begin{game}
\item[Moves] I plays $k:=f(0)$, and II plays the set $Y$ given by $g^-$.
The other moves are ignored.
\item[Winning condition] I wins if and only if $\neg\xi(k,Y)$.
\end{game}
This game is determined, and I has no winning strategy.
So II has a winning strategy $\tau$, and the set $W$ such that, for every $k$, $(W)_k$ is the set given by $\bigl((\langle k\rangle{}^\frown f_0)*\tau\bigr)^-$, where $f_0$ is the sequence of zeros, satisfies $\xi(k,(W)_k)$ for all $k$.
\end{proof}

\begin{lemma}\label{lem:norms}
Let $m\ge1$.
In (ii) and (iii), $f$ and $g$ range over sequences of natural numbers.
A $\Gamma$-quasi-norm $\nu$ is given together with $\Gamma$-formulas that are $T$-provably equivalent to $X\le^*_\nu Y$ and $X<^*_\nu Y$, and in each item the new formulas, including such formulas for the new quasi-norm, are obtained primitive recursively from the given ones; in (ii) the construction also depends on which of the two theories $T$ extends.
\begin{enumerate}[label=(\roman*)]
\item Every $\Pi^1_1$-formula $\varphi(X)$ has a $\Pi^1_1$-quasi-norm in $\ATR$.
\item Let $T$ extend $\Sigma^1_{m+1}\text{-}\mathsf{DC}_0$ or $\ACA+\Det{m+1}$, and let $\nu$ be a $\Pi^1_m$-quasi-norm in $T$ on a $\Pi^1_m$-formula $\varphi(X,f)$.
Then $\exists f\varphi(X,f)$ has a $\Sigma^1_{m+1}$-quasi-norm in $T$.
\item Let $m$ be even, let $T$ extend $\ACA+\Det m$, and let $\nu$ be a $\Sigma^1_m$-quasi-norm in $T$ on a $\Sigma^1_m$-formula $\varphi(X,f)$.
Then $\forall f\varphi(X,f)$ has a $\Pi^1_{m+1}$-quasi-norm in $T$.
\item Let $\nu$ be a $\Sigma^1_m$-quasi-norm in $T$ on $(b=0\land \varphi(X))\lor(b=1\land \psi(X))$, with $b$ a number variable.
Then there are $\Sigma^1_m$-formulas $\varphi'(X)$ and $\psi'(X)$ such that $T$ proves that $\varphi'$ and $\psi'$ reduce $\varphi$ and $\psi$, that is, $T$ proves
\begin{align*}
&\forall X\bigl(\varphi'(X)\to\varphi(X)\bigr),\\
&\forall X\bigl(\psi'(X)\to\psi(X)\bigr),\\
&\forall X\bigl(\varphi(X)\lor\psi(X)\to\varphi'(X)\lor\psi'(X)\bigr),\\
&\forall X\neg\bigl(\varphi'(X)\land\psi'(X)\bigr).
\end{align*}
\end{enumerate}
\end{lemma}

\begin{proof}
(i) By the Kleene normal form theorem~\cite[Lemmas~V.1.3 and~V.1.4]{Sim09}, there is an arithmetical formula defining from $X$ a linear ordering $K_X$ such that $\ACA\vdash \varphi(X)\leftrightarrow\mathrm{WO}(K_X)$.
Let $\nu(X,Y)$ say that $K_X$ is isomorphic to an initial section of $K_Y$, and argue in $\ATR$.
By the comparability of countable well-orderings and the uniqueness of comparison maps~\cite[Lemmas~V.2.8 and~V.2.9]{Sim09}, $\nu$ is reflexive, transitive and total on the sets satisfying $\varphi$, and for such $X$ and $Y$, $\nu(X,Y)$ holds if and only if $K_Y$ is not isomorphic to a proper initial section of $K_X$.
Since a linear ordering that is not a well-ordering is not isomorphic to an initial section of a well-ordering, $X\le^*_\nu Y$ is equivalent to the $\Pi^1_1$-formula saying that $\mathrm{WO}(K_X)$ and $K_Y$ is not isomorphic to a proper initial section of $K_X$; similarly for $X<^*_\nu Y$.
If $\varphi(X_i)\land\neg \nu(X_i,X_{i+1})$ for all $i$, then $\Sigma^1_1\text{-}\mathsf{AC}_0$, which $\ATR$ proves~\cite[Theorem~V.8.3]{Sim09}, gives isomorphisms of each $K_{X_{i+1}}$ onto a proper initial section of $K_{X_i}$, and composing them gives a descending sequence in $K_{X_0}$.

(ii) We write $\le^*$ and $<^*$ for $\le^*_\nu $ and $<^*_\nu $, call $f$ a \emph{witness} for $X$ if $\varphi(X,f)$, and argue in $T$.
We first treat the case that $T$ extends $\Sigma^1_{m+1}\text{-}\mathsf{DC}_0$, following~\cite[4B.3]{Mos09}, and then the case that $T$ extends $\ACA+\Det{m+1}$, where games take the place of least witnesses.

\emph{The case of $\Sigma^1_{m+1}\text{-}\mathsf{DC}_0$.}
Call a witness $f$ for $X$ \emph{least} if $(X,f)\le^*(X,g)$ for all $g$; this is a $\Pi^1_m$-formula.
If $\exists f\varphi(X,f)$, then $X$ has a least witness: otherwise $\Sigma^1_{m+1}\text{-}\mathsf{DC}_0$, applied to the $\Pi^1_m$-formula $\varphi(X,g)\land(X,g)<^*(X,f)$, gives a sequence violating the well-foundedness of $\nu$.
Let $\nu'(X,Y)$ be the $\Sigma^1_{m+1}$-formula
\[
\exists f\bigl(\varphi(X,f)\land\forall g\,(X,f)\le^*(Y,g)\bigr).
\]
It compares least witnesses: if $f_0$ and $g_0$ are least witnesses for $X$ and $Y$, then $\nu'(X,Y)\leftrightarrow \nu((X,f_0),(Y,g_0))$.
In $\mathsf{ZFC}$ it is the prewellordering of the \emph{inf norm}, which assigns to $X$ the least rank in $\nu$ of a pair $(X,f)$~\cite[Section~2.3]{Ste08}.
So $\nu'$ is reflexive, transitive and total on the sets $X$ with $\exists f\varphi(X,f)$.
If $\langle X_i\mid i\in\mathbb N\rangle$ violated the well-foundedness of $\nu'$, then $\Sigma^1_{m+1}\text{-}\mathsf{AC}_0$ (Fact~\ref{fact:dc}(iii)) would give least witnesses $f_i$ for all $X_i$, and $\langle(X_i,f_i)\mid i\in\mathbb N\rangle$ would violate that of $\nu$.
Distinguishing whether $\exists g\varphi(Y,g)$ and using least witnesses, one checks that
\begin{align*}
X\le^*_{\nu'}Y&\leftrightarrow\nu'(X,Y),\\
X<^*_{\nu'}Y&\leftrightarrow\exists f\bigl(\varphi(X,f)\land\forall g\,(X,f)<^*(Y,g)\bigr).
\end{align*}

\emph{The case of $\ACA+\Det{m+1}$.}
By Lemma~\ref{lem:unifdet}, $T$ proves induction for $\Pi^1_m$-formulas.
Let $\mathcal H(X,Y)$ be the following game.
\begin{game}
\item[Moves] I plays a sequence $g$, and II plays a sequence $f$.
\item[Winning condition] II wins if and only if $(X,f)\le^*(Y,g)$.
\end{game}
Its set of plays won by I is defined by a $\Sigma^1_m$-formula with parameters $X$ and $Y$, so $\mathcal H(X,Y)$ is determined.
Let $\nu'(X,Y)$ be the $\Sigma^1_{m+1}$-formula
\[
\exists\tau\forall g\,(X,g*\tau)\le^*(Y,g),
\]
saying that II has a winning strategy in $\mathcal H(X,Y)$; we call $\nu'$ the \emph{fake inf}.
A winning strategy of II in $\mathcal H(X,Y)$ answers every witness $g$ for $Y$, played by I, move by move with a witness for $X$ that is not larger, so it takes the place of a least witness for $X$.
If $X$ and $Y$ have least witnesses $f_0$ and $g_0$, as in $\mathsf{ZFC}$, then $\nu'(X,Y)$ holds if and only if $(X,f_0)\le^*(Y,g_0)$, since II can always play $f_0$ and I can always play $g_0$; so $\nu'$ then agrees with the inf norm, unlike the fake sup in~(iii) below.
The fake inf and the fake sup are used in Kechris's proof that the axiom of determinacy implies dependent choice in $L(\mathbb R)$ to build quasi-scales without dependent choice~\cite{Kec84}; see~\cite[Section~2]{Mul19}, which adapts that proof to mice.
Two facts follow from the definition: if $\nu'(X,Y)$, then $X$ has a witness, and if $X$ has a witness and $Y$ has none, then $\nu'(X,Y)$, by the strategy playing a fixed witness for $X$.

\resetclaims
\begin{claim}
If $X$ has a witness, then $\nu'(X,X)$, that is, there is a strategy $\tau_X$ of II such that, for every $g$, $g*\tau_X$ is a witness for $X$ with $(X,g*\tau_X)\le^*(X,g)$.
\end{claim}

\begin{claimproof}
Let $g_0$ be a witness for $X$, and suppose $\neg\nu'(X,X)$.
Then I has a winning strategy $\sigma$ in $\mathcal H(X,X)$; put $g_{i+1}:=\sigma*g_i$.
Since $\sigma$ wins against $g_i$, we have $\neg\bigl((X,g_i)\le^*(X,g_{i+1})\bigr)$ for all $i$, so, by induction on $i$, $g_i$ is a witness for $X$ and $\neg\nu((X,g_i),(X,g_{i+1}))$ for all $i$, which violates the well-foundedness of $\nu$.
\end{claimproof}

\begin{claim}
$\nu'$ is transitive.
\end{claim}

\begin{claimproof}
If $\tau_1$ and $\tau_2$ are winning strategies of II in $\mathcal H(X,Y)$ and $\mathcal H(Y,Z)$, then answering $g$ by $(g*\tau_2)*\tau_1$ wins $\mathcal H(X,Z)$.
\end{claimproof}

\begin{claim}
If $X$ and $Y$ have witnesses, then $\nu'(X,Y)$ or $\nu'(Y,X)$.
\end{claim}

\begin{claimproof}
Suppose $\neg\nu'(X,Y)$, so that I has a winning strategy $\sigma$ in $\mathcal H(X,Y)$.
In $\mathcal H(Y,X)$, let II answer $g$ by $f:=\sigma*g'$, where $g':=g*\tau_X$.
Since $g'$ is a witness for $X$ and $\sigma$ wins against $g'$, we have $(Y,f)<^*(X,g')$, and $(X,g')\le^*(X,g)$ by Claim~1; hence $(Y,f)\le^*(X,g)$, and $\nu'(Y,X)$.
\end{claimproof}

\begin{claim}
There is no sequence $\langle X_i\mid i\in\mathbb N\rangle$ such that $X_i$ has a witness and $\neg\nu'(X_i,X_{i+1})$ for all $i$.
\end{claim}

\begin{claimproof}
Suppose there is one, and consider the following game.
\begin{game}
\item[Moves] I plays a sequence $g'$, and II plays a sequence $f'$.
The first move $g'(0)$ of I is ignored, II chooses $i:=f'(0)$, and then they play $\mathcal H(X_i,X_{i+1})$, with I playing $g'^-$ and II playing $f'^-$.
\item[Winning condition] II wins if and only if $(X_i,f'^-)\le^*(X_{i+1},g'^-)$.
\end{game}
Its set of plays won by I is defined by a $\Sigma^1_m$-formula with the sequence $\langle X_i\mid i\in\mathbb N\rangle$ as parameter, so it is determined, and II has no winning strategy, since II has none in any $\mathcal H(X_i,X_{i+1})$.
So I has a winning strategy $\sigma$, and for each $i$ the strategy $\sigma_i$ of I in $\mathcal H(X_i,X_{i+1})$ that answers $f$ by $\bigl(\sigma*(\langle i\rangle{}^\frown f)\bigr)^-$ is winning.
Let $f_0$ be a witness for $X_0$, and put $f_{i+1}:=\sigma_i*f_i$.
As in the proof of Claim~1, by induction on $i$, $f_i$ is a witness for $X_i$ and $\neg\nu((X_i,f_i),(X_{i+1},f_{i+1}))$ for all $i$, which violates the well-foundedness of $\nu$.
\end{claimproof}

By Claims~1--4, $\nu'$ is a quasi-norm on $\exists f\varphi(X,f)$ in $T$.

\begin{claim}
$X\le^*_{\nu'}Y\leftrightarrow\nu'(X,Y)$, and
\[
X<^*_{\nu'}Y\leftrightarrow\exists\sigma\forall f\,(X,\sigma*f)<^*(Y,f),
\]
which is a $\Sigma^1_{m+1}$-formula.
\end{claim}

\begin{claimproof}
By the two facts after the definition of $\nu'$, $X\le^*_{\nu'}Y$ is equivalent to $\nu'(X,Y)$, and $X<^*_{\nu'}Y$ to $\exists f\varphi(X,f)\land\neg\nu'(Y,X)$.
If $\sigma$ is as on the right-hand side, then $\sigma$ is a winning strategy of I in $\mathcal H(Y,X)$, so $\neg\nu'(Y,X)$, and $\sigma*f$ is a witness for $X$.
Conversely, suppose that $X$ has a witness and $\neg\nu'(Y,X)$, so that I has a winning strategy $\sigma_0$ in $\mathcal H(Y,X)$, and let $\sigma$ answer $f$ by $(\sigma_0*f)*\tau_X$.
Then $(X,\sigma*f)\le^*(X,\sigma_0*f)$ by Claim~1.
If $f$ is a witness for $Y$, then $(X,\sigma_0*f)<^*(Y,f)$, since $\sigma_0$ wins against $f$; if not, then $(X,\sigma*f)<^*(Y,f)$ holds since $\sigma*f$ is a witness for $X$.
In both cases $(X,\sigma*f)<^*(Y,f)$.
\end{claimproof}

(iii) We follow the proof of~\cite[6B.1]{Mos09}, write $\le^*$ and $<^*$ for $\le^*_\nu $ and $<^*_\nu $, and argue in $T$.
Let $\mathcal G(X,Y)$ be the following game.
\begin{game}
\item[Moves] I plays a sequence $f$, and II plays a sequence $g$.
\item[Winning condition] II wins if and only if $(X,f)\le^*(Y,g)$.
\end{game}
Let $\nu'(X,Y)$ say that II has a winning strategy in $\mathcal G(X,Y)$.
Following~\cite[Section~2.3]{Ste08}, we call $\nu'$ the \emph{fake sup}.
In $\mathsf{ZFC}$, let $X$ and $Y$ satisfy $\forall f\varphi(X,f)$ and $\forall g\varphi(Y,g)$, so that all pairs $(X,f)$ and $(Y,g)$ have ranks in $\nu$.
If $\nu'(X,Y)$, then every pair $(X,f)$ has a pair $(Y,g)$ with $(X,f)\le^*(Y,g)$, so the supremum of the ranks of the pairs $(X,f)$ is at most that of the pairs $(Y,g)$; thus, on such sets, $\nu'$ imitates the comparison of these suprema, with $g$ played move by move against $f$.
Comparing instead the suprema of the ranks plus one would make the strict relation the $\Sigma^1_{m+2}$-formula $\exists g\forall f\,(X,f)<^*(Y,g)$, whereas determinacy makes both relations of $\nu'$ $\Pi^1_{m+1}$ (Claim~6).

\begin{claim}
If $\forall f\varphi(X,f)$, then $\mathcal G(X,Y)$ and $\mathcal G(Y,X)$ are determined.
Moreover,
\begin{align*}
X\le^*_{\nu'}Y&\leftrightarrow\forall f\varphi(X,f)\land\forall\sigma\exists g\,(X,\sigma*g)\le^*(Y,g),\\
X<^*_{\nu'}Y&\leftrightarrow\forall f\varphi(X,f)\land\forall\tau\exists g\,(X,g*\tau)<^*(Y,g),
\end{align*}
where the right-hand sides are $\Pi^1_{m+1}$-formulas saying that I has no winning strategy in $\mathcal G(X,Y)$ and that II has none in $\mathcal G(Y,X)$.
\end{claim}

\begin{claimproof}
Suppose $\forall f\varphi(X,f)$.
If $\forall g\varphi(Y,g)$, then I wins $\mathcal G(X,Y)$ if and only if $(Y,g)<^*(X,f)$, so the set of plays won by I is defined by a $\Sigma^1_m$-formula and by a $\Pi^1_m$-formula with parameters $X$ and $Y$, and $\mathcal G(X,Y)$ is determined; similarly for $\mathcal G(Y,X)$.
Otherwise, II wins $\mathcal G(X,Y)$ and I wins $\mathcal G(Y,X)$ by playing some $g$ with $\neg \varphi(Y,g)$.
In both cases the equivalences follow from the definitions of $\le^*_{\nu'}$ and $<^*_{\nu'}$.
\end{claimproof}

\begin{claim}
$\nu'$ is reflexive and transitive on the sets $X$ with $\forall f\varphi(X,f)$.
\end{claim}

\begin{claimproof}
By copying and composing strategies~\cite[6B.1, Lemmas~1 and~2]{Mos09}.
\end{claimproof}

\begin{claim}
If $\forall f\varphi(X,f)$ and $\forall g\varphi(Y,g)$, then $\nu'(X,Y)$ or $\nu'(Y,X)$.
\end{claim}

\begin{claimproof}
Otherwise I has winning strategies in $\mathcal G(X,Y)$ and $\mathcal G(Y,X)$ by Claim~6; letting them play against each other, I producing $f$ in the first game and $g$ in the second, we obtain $(Y,g)<^*(X,f)$ and $(X,f)<^*(Y,g)$, contradicting the totality of $\nu$.
\end{claimproof}

\begin{claim}
There is no sequence $\langle X_i\mid i\in\mathbb N\rangle$ such that $\forall f\varphi(X_i,f)$ and $\neg \nu'(X_i,X_{i+1})$ for all $i$.
\end{claim}

\begin{claimproof}
Suppose there is one, so that I has a winning strategy in each $\mathcal G(X_i,X_{i+1})$ by Claim~6, and consider the following game.
\begin{game}
\item[Moves] I plays a sequence $f'$, and II plays a sequence $g'$.
The first move $f'(0)$ of I is ignored, II chooses $i:=g'(0)$, and then they play $\mathcal G(X_i,X_{i+1})$, with I playing $f'^-$ and II playing $g'^-$.
\item[Winning condition] II wins if and only if $(X_i,f'^-)\le^*(X_{i+1},g'^-)$.
\end{game}
As in the proof of Claim~6, its set of plays won by I is defined by a $\Sigma^1_m$-formula and by a $\Pi^1_m$-formula with the sequence $\langle X_i\mid i\in\mathbb N\rangle$ as parameter, so the game is determined.
Since I can answer each $i$ with a winning strategy in $\mathcal G(X_i,X_{i+1})$, II has no winning strategy, so I has a winning strategy $\sigma$, and for each $i$ the strategy $\sigma_i$ of I in $\mathcal G(X_i,X_{i+1})$ that answers $g$ by $\bigl(\sigma*(\langle i\rangle{}^\frown g)\bigr)^-$ is winning.
Define sequences $f_i$ by $f_i(j):=\sigma_i(f_{i+1}{\upharpoonright}j)$, by recursion on $j$ for all $i$ simultaneously~\cite[6B.1, Lemma~5]{Mos09}.
Then $(X_{i+1},f_{i+1})<^*(X_i,f_i)$ for all $i$, which violates the well-foundedness of $\nu$.
\end{claimproof}

By Claims~6--9, $\nu'$ is a $\Pi^1_{m+1}$-quasi-norm on $\forall f\varphi(X,f)$ in $T$.

(iv) Let $\varphi'(X)$ and $\psi'(X)$ be $\Sigma^1_m$-formulas $T$-provably equivalent to $(0,X)\le^*_\nu(1,X)$ and $(1,X)<^*_\nu(0,X)$.
The four properties follow from the definitions of $\le^*_\nu$ and $<^*_\nu$, as in the proof of Proposition~\ref{prop:formal}(iii).
\end{proof}

In~\cite{Ich26d} we show that, for odd $m$, the theory $\ACA+\Det{m+1}$ in (ii) can be replaced by $\ACA+\Det m$, by restricting the games $\mathcal H(X,Y)$ to plays below a fixed witness.

Let $n\ge2$ be even.
The theory $\ACA+\Det n$ proves $\Det m$ for $m\le n$, and it proves $\Pi^1_1\text{-}\mathsf{CA}_0$, which contains $\ATR$, by Lemma~\ref{lem:unifdet}.
So, by Lemma~\ref{lem:norms}(i), and (ii) and (iii) applied alternately, every $\Sigma^1_n$-formula has a $\Sigma^1_n$-quasi-norm in $\ACA+\Det n$.
Hence, by Lemma~\ref{lem:norms}(iv), for all $\Sigma^1_n$-formulas $\varphi_0$ and $\psi_0$ there are $\Sigma^1_n$-formulas, obtained primitive recursively from them, that reduce $\varphi_0$ and $\psi_0$ provably in $\ACA+\Det n$.
The next proposition obtains the same for $\Pi^1_{n+1}$-formulas by a game.

\begin{proposition}\label{prop:red}
Let $n\ge2$ be even.
For all $\Pi^1_{n+1}$-formulas $\varphi(X)$ and $\psi(X)$ there are $\Pi^1_{n+1}$-formulas $\varphi'(X)$ and $\psi'(X)$, obtained primitive recursively from them, such that $\ACA+\Det n$ proves that $\varphi'$ and $\psi'$ reduce $\varphi$ and $\psi$.
\end{proposition}

\begin{proof}
We argue in $\ACA+\Det n$.
Write $\varphi(X)\equiv\forall f\varphi_0(X,f)$ and $\psi(X)\equiv\forall g\psi_0(X,g)$ with $\varphi_0$ and $\psi_0$ $\Sigma^1_n$-formulas, and let $\Sigma^1_n$-formulas $\varphi_1(X,f,g)$ and $\psi_1(X,f,g)$ reduce $\varphi_0(X,f)$ and $\psi_0(X,g)$, as above.
Thus $\varphi_1(X,f,g)\to\varphi_0(X,f)$ and $\psi_1(X,f,g)\to\psi_0(X,g)$, and if $\varphi_0(X,f)\lor\psi_0(X,g)$, then exactly one of $\varphi_1(X,f,g)$ and $\psi_1(X,f,g)$ holds.
Put
\begin{align*}
\varphi'(X)&:\equiv \varphi(X)\land\forall\sigma\exists g\varphi_1(X,\sigma*g,g),\\
\psi'(X)&:\equiv \psi(X)\land\forall\tau\exists f\psi_1(X,f,f*\tau),
\end{align*}
where $\sigma$ and $\tau$ range over strategies of I and II in games in which I plays a sequence $f$ and II plays a sequence $g$; these are $\Pi^1_{n+1}$-formulas.
Clearly $\varphi'\to\varphi$ and $\psi'\to\psi$, so it remains to show that if $\varphi(X)$ or $\psi(X)$, then exactly one of $\varphi'(X)$ and $\psi'(X)$ holds.

Suppose first that $\varphi(X)$ and $\neg\psi(X)$, and take $g_0$ with $\neg\psi_0(X,g_0)$.
For every $\sigma$, $\varphi_0(X,\sigma*g_0)$ holds and $\psi_0(X,g_0)$ fails, so $\varphi_1(X,\sigma*g_0,g_0)$.
Hence $\varphi'(X)$, and $\neg\psi'(X)$ since $\neg\psi(X)$.
The case of $\psi(X)$ and $\neg\varphi(X)$ is symmetric.

Suppose finally that $\varphi(X)$ and $\psi(X)$, so that every pair $(f,g)$ satisfies exactly one of $\varphi_1(X,f,g)$ and $\psi_1(X,f,g)$.
Consider the following game.
\begin{game}
\item[Moves] I plays a sequence $f$, and II plays a sequence $g$.
\item[Winning condition] I wins if and only if $\psi_1(X,f,g)$, that is, if and only if $\neg\varphi_1(X,f,g)$.
\end{game}
Then $\varphi'(X)$ says that I has no winning strategy, and $\psi'(X)$ that II has none.
The set of plays won by I is defined by the $\Sigma^1_n$-formula $\psi_1$ and by the $\Pi^1_n$-formula $\neg\varphi_1$, with parameter $X$, so the game is determined, and exactly one of $\varphi'(X)$ and $\psi'(X)$ holds.
\end{proof}

For even $n\ge2$, applying Proposition~\ref{prop:red} to the pair $\mathsf{Tr}_{\Pi^1_{n+1}}(e_1,v,X)$, $\mathsf{Tr}_{\Pi^1_{n+1}}(e_0,v,X)$, we obtain $\Pi^1_{n+1}$-formulas $\zeta_n$ and $\eta_n$ with $\ACA+\Det n\vdash\Red{n+1}(\zeta_n,\eta_n)$ (Definition~\ref{def:sep}(ii)), and hence $\ACA+\Det n\vdash\Sep{n+1}(\zeta_n,\eta_n)$ by Proposition~\ref{prop:formal}(i).

\begin{theorem}\label{thm:betaeven}
Let $n\ge2$ be even, and let $\chi_n$ be the $\Pi^1_{n+2}$-sentence $\chi_{\zeta_n,\eta_n}$ of Corollary~\ref{cor:sep}.
Then $\beta_n$-model reflection is invertible on the cone above $\chi_n$, and $\Sigma^1_{n+1}\text{-}\mathsf{DC}_0+\Det n\vdash\chi_n$.
Hence $\Sigma^1_{n+1}\text{-}\mathsf{DC}_0+\Det n$ proves that $\beta_n$-model reflection is invertible on some true cone.
\end{theorem}

\begin{proof}
The first claim is Corollary~\ref{cor:sep}.
By Proposition~\ref{prop:red}, the sentence $\Sep{n+1}(\zeta_n,\eta_n)$ is provable in $\ACA+\Det n$, and hence $\chi_n$ is provable in $\Sigma^1_{n+1}\text{-}\mathsf{DC}_0+\Det n$, by Corollary~\ref{cor:sep}.
For the last claim, the invertibility on the cone above $\chi_n$ is an arithmetical statement whose proof, that of Theorem~\ref{thm:sep}, can be carried out in $\ACA$.
\end{proof}

\begin{corollary}\label{cor:Det}
Let $n\ge2$ be even.
Then $\beta_n$-model reflection is invertible on the cone above the $\Pi^1_{n+2}$-sentence $\bRFN n(\ACA+\Det n)$.
\end{corollary}

\begin{proof}
By Proposition~\ref{prop:red}, $\ACA+\Det n\vdash\Sep{n+1}(\zeta_n,\eta_n)$, so every $\beta_n$-model of $\ACA+\Det n$ is a $\beta_n$-model of $\ACA+\Sep{n+1}(\zeta_n,\eta_n)$, and $\ACA+\bRFN n(\ACA+\Det n)\vdash\chi_n$.
Hence the cone above $\bRFN n(\ACA+\Det n)$ is contained in the cone above $\chi_n$, and Theorem~\ref{thm:betaeven} applies.
\end{proof}

Since $\bRFN n(\ACA+\Det n)$ implies the $\Pi^1_{n+2}$-sentence $\Det n$ by Proposition~\ref{prop:rfn}(i), the cone of Corollary~\ref{cor:Det} is contained in the cone above $\Det n$.
On the latter cone, $\beta_n$-model reflection is uniformly invertible by~\cite{Ich26d}, through a refinement of Lemma~\ref{lem:norms} that avoids $\chi_n$.

The theory $\ACA+\Det n$ also proves the choice and separation schemes that $\ACA+\chi_n$ proves (Corollary~\ref{cor:sepax}).

\begin{proposition}\label{prop:detac}
Let $n\ge2$ be even.
Then $\ACA+\Det n$ proves $\Sigma^1_{n+1}\text{-}\mathsf{AC}_0$ and $\Sigma^1_{n+1}\text{-}\mathsf{Sep}$.
\end{proposition}

\begin{proof}
We argue in $\ACA+\Det n$.
By Lemma~\ref{lem:unifdet}, $\Pi^1_n\text{-}\mathsf{CA}_0$ and $\Sigma^1_n\text{-}\mathsf{AC}_0$ hold.
As shown before Proposition~\ref{prop:red}, every $\Sigma^1_n$-formula has a $\Sigma^1_n$-quasi-norm, and any two $\Sigma^1_n$-formulas are reduced by two $\Sigma^1_n$-formulas.

\emph{The scheme $\Sigma^1_{n+1}\text{-}\mathsf{AC}_0$.}
Joining witnesses, it suffices to show, for a $\Pi^1_n$-formula $\pi(i,Y)$, that if $\forall i\exists Y\pi(i,Y)$, then there is a set $W$ with $\forall i\,\pi(i,(W)_i)$.
Suppose $\forall i\exists Y\pi(i,Y)$, and suppose towards a contradiction that there is no such $W$.
Let $\nu$ be a $\Sigma^1_n$-quasi-norm on the formula $\neg\pi(i,Y)$ of the pair $(i,Y)$.
For each $i$, let $\mathcal G_i$ be the following game.
\begin{game}
\item[Moves] I plays a set $Y$, and II plays a set $W$.
\item[Winning condition] I wins if and only if $\exists j\,(j,(W)_j)<^*_\nu(i,Y)$.
\end{game}

\resetclaims
\begin{claim}
If $\pi(i,Y)$, then I wins every play of $\mathcal G_i$ in which I plays $Y$.
\end{claim}

\begin{claimproof}
Let II play $W$.
By our assumption, $\neg\pi(j,(W)_j)$ for some $j$, and then, since $\pi(i,Y)$, we have $(j,(W)_j)<^*_\nu(i,Y)$.
\end{claimproof}

\begin{claim}
The set of plays won by I in $\mathcal G_i$ is defined by a $\Sigma^1_n$-formula and by a $\Pi^1_n$-formula of $i$ and the play.
\end{claim}

\begin{claimproof}
The winning condition is a $\Sigma^1_n$-formula, and by $\Sigma^1_n\text{-}\mathsf{AC}_0$ so is, up to equivalence,
\[
\forall j\,(i,Y)\le^*_\nu(j,(W)_j).
\]
The two are complementary: if $\neg\pi(i,Y)$, this follows from the definitions of $\le^*_\nu$ and $<^*_\nu$, and if $\pi(i,Y)$, the second fails, while the first holds by Claim~1.
\end{claimproof}

By Claim~1 and $\forall i\exists Y\pi(i,Y)$, I wins every $\mathcal G_i$, so by Claim~2 and Lemma~\ref{lem:unifdet} there is a sequence $\langle\sigma_i\mid i\in\mathbb N\rangle$ of winning strategies of I in the games $\mathcal G_i$.
Define $W$ by arithmetical recursion so that $\langle i,k\rangle\in W$ if and only if $\sigma_i$ plays $1$ in round $k$ when II plays $W$; this is possible since $\langle i,k\rangle\ge k$.
Then $(W)_i$ is the set played by I following $\sigma_i$ against $W$, so for every $i$ there is $j$ with
\[
(j,(W)_j)<^*_\nu(i,(W)_i).
\]
By $\Pi^1_n\text{-}\mathsf{CA}_0$ the set of such pairs $(i,j)$ exists, so there is a sequence $\langle i_k\mid k\in\mathbb N\rangle$ with $i_0=0$ and $i_{k+1}$ the least $j$ with $(j,(W)_j)<^*_\nu(i_k,(W)_{i_k})$.
For $k\ge1$, the definition of $<^*_\nu$ gives $\neg\pi(i_k,(W)_{i_k})$, and then
\[
\neg\nu\bigl((i_k,(W)_{i_k}),(i_{k+1},(W)_{i_{k+1}})\bigr).
\]
So the sequence $\langle(i_k,(W)_{i_k})\mid k\ge1\rangle$ violates the well-foundedness of $\nu$, a contradiction.

\emph{The scheme $\Sigma^1_{n+1}\text{-}\mathsf{Sep}$.}
Let $\exists Y\pi_0(i,Y)$ and $\exists Y'\pi_1(i,Y')$ be disjoint, with $\pi_0$ and $\pi_1$ $\Pi^1_n$-formulas, and let $\Sigma^1_n$-formulas $\upsilon_0(i,Y,Y')$ and $\upsilon_1(i,Y,Y')$ reduce $\neg\pi_0(i,Y)$ and $\neg\pi_1(i,Y')$.
By disjointness, $\neg\pi_0(i,Y)\lor\neg\pi_1(i,Y')$ holds for all $i$, $Y$ and $Y'$, so exactly one of $\upsilon_0(i,Y,Y')$ and $\upsilon_1(i,Y,Y')$ holds.
For each $i$, consider the following game.
\begin{game}
\item[Moves] I plays a set $Y$, and II plays a set $Y'$.
\item[Winning condition] I wins if and only if $\upsilon_1(i,Y,Y')$.
\end{game}
Its set of plays won by I is defined by the $\Sigma^1_n$-formula $\upsilon_1$ and by the $\Pi^1_n$-formula $\neg\upsilon_0$.
If $\pi_0(i,Y)$, then I wins by playing $Y$, since then $\neg\upsilon_0(i,Y,Y')$ for all $Y'$.
If $\pi_1(i,Y')$, then II wins by playing $Y'$, since then $\neg\upsilon_1(i,Y,Y')$ for all $Y$.
So the set $D$ of Lemma~\ref{lem:unifdet}, of the $i$ for which I wins, separates $\exists Y\pi_0(i,Y)$ from $\exists Y'\pi_1(i,Y')$.
\end{proof}

A theory axiomatized over $\ACA$ by a single consistent $\Pi^1_{n+2}$-sentence does not prove $\Sigma^1_{n+1}\text{-}\mathsf{DC}_0$.

\begin{proposition}\label{prop:nodc}
Let $n\ge0$, and let $\chi$ be a $\Pi^1_{n+2}$-sentence such that $\ACA+\chi$ is consistent.
Then $\ACA+\chi$ does not prove $\Sigma^1_{n+1}\text{-}\mathsf{DC}_0$.
In particular, if $n\ge2$ is even and $\ACA+\Det n$ is consistent, then $\ACA+\Det n$ does not prove $\Sigma^1_{n+1}\text{-}\mathsf{DC}_0$.
\end{proposition}

\begin{proof}
Suppose that $\ACA+\chi$ proves $\Sigma^1_{n+1}\text{-}\mathsf{DC}_0$.
By Fact~\ref{fact:dc}(iv), it proves $\beta_n$-model reflection for $\Sigma^1_{n+3}$-formulas, and applying this to the conjunction of $\chi$ with the axioms of $\ACA$, a $\Pi^1_{n+2}$-sentence, it proves $\bRFN n(\ACA+\chi)$.
This implies the consistency of $\ACA+\chi$ over $\ACA$, since it implies $\omega\mathsf{RFN}(\ACA)$, which is equivalent to $\mathsf{ACA}_0^+$~\cite[Proposition~3.9]{PW23}, over which coded $\omega$-models have full satisfaction classes~\cite[Section~2.2]{PW23}.
This contradicts the second incompleteness theorem.
The last claim follows, since $\Det n$ is a $\Pi^1_{n+2}$-sentence.
\end{proof}

Thus, for even $n\ge2$, the metatheory $\mathsf{ZFC}+\Det n$ of Proposition~\ref{prop:PD}(ii) can be weakened to $\Sigma^1_{n+1}\text{-}\mathsf{DC}_0+\Det n$.
Here $\Sigma^1_{n+1}\text{-}\mathsf{DC}_0$ is used only to obtain the $\beta_n$-models in Corollary~\ref{cor:sep}; the reduction property of $\Pi^1_{n+1}$ needs only $\ACA+\Det n$ (Proposition~\ref{prop:red}).
It does not follow from $\Det n$ (Proposition~\ref{prop:nodc}), although $\ACA+\Det n$ proves $\bRFN n(\ACA)$, and hence $\Sigma^1_n\text{-}\mathsf{DC}_0$~\cite{Ich26d}.
Proposition~\ref{prop:nodc} does not decide whether $\ACA+\Det n$ proves $\chi_n$ (Question~\ref{q:detchi}).
By Corollary~\ref{cor:sepax}, the theorems of $\ACA+\chi_n$ include those of $\Sigma^1_{n+1}\text{-}\mathsf{AC}_0$ and $\Sigma^1_{n+1}\text{-}\mathsf{Sep}$, and by Theorem~\ref{thm:betaeven} they are included in those of $\Sigma^1_{n+1}\text{-}\mathsf{DC}_0+\Det n$.

For $n=0$, $\omega$-model reflection is invertible on the cone above the true sentence $\ATR$, which fails in $\mathrm{HYP}$, but not on the cone above any $\Pi^1_2$-sentence that holds in $\mathrm{HYP}$~\cite[Theorem~1.1 and Proposition~4.3]{Ich26}.
Likewise, $\Sep 1(\zeta,\eta)$ fails in $\mathrm{HYP}$ for all $\zeta$ and $\eta$ (Corollary~\ref{cor:excl}(ii)).
For even $n\ge2$, the inner model $M_{n-1}$ plays the role of $\mathrm{HYP}$, and the sentence $\chi_n$ that of $\ATR$.

\begin{corollary}\label{cor:hyp}
Let $n\ge2$ be even, and assume that $M_{n-1}^\#$ exists and that $\Det n$ holds.
\begin{enumerate}[label=(\roman*)]
\item The sentence $\chi_n$ is true, and $\beta_n$-model reflection is invertible on the cone above it.
\item $\beta_n$-model reflection is not invertible on the cone above any $\Pi^1_{n+2}$-sentence that holds in $M_{n-1}$. In particular, $\chi_n$ fails in $M_{n-1}$.
\end{enumerate}
\end{corollary}

\begin{proof}
(i) This is Theorem~\ref{thm:betaeven}, since $\mathsf{ZFC}$ proves $\Sigma^1_{n+1}\text{-}\mathsf{DC}_0$.
(ii) The first claim is Proposition~\ref{prop:Mk} for $k:=n-1$, as $n\ge k+1$, and the second follows by~(i).
\end{proof}

By Corollary~\ref{cor:Mk}, $M_{n-1}$ cannot be replaced by $M_n$ in~(ii): if $M_n^\#$ exists, then $\beta_n$-model reflection is invertible on the cone above some $\Pi^1_{n+2}$-sentence that holds in $M_n$.

Since the truth of a sentence of second-order arithmetic in $M_{n-1}$ is its truth in the $\omega$-model of the reals of $M_{n-1}$, (ii) is a statement about this $\omega$-model, as~\cite[Proposition~4.3]{Ich26} is about $\mathrm{HYP}$.
In the Q-theory of Kechris, Martin and Solovay~\cite{KMS83}, the set $Q_1$ consists of the hyperarithmetical sets, and, under $\mathsf{PD}$, the reals of $M_{n-1}$ form the countable $\Pi^1_{n+1}$-set $Q_{n+1}$ (see~\cite[Section~4]{CMSS26}).
So, for every even $n\ge0$ (for $n\ge2$ under $\mathsf{PD}$), the $\omega$-model $Q_{n+1}$ is a boundary: $\beta_n$-model reflection is invertible on some true cone, but not on the cone above any $\Pi^1_{n+2}$-sentence that holds in $Q_{n+1}$.
Table~\ref{tab:hyp} compares the cases $n=0$ and $n\ge2$.

\begin{table}[ht]
\centering
\begin{tabular}{l|l|l}
 & $n=0$ & even $n\ge2$\\
\hline
invertible true cone & above $\ATR$~\cite[Theorem~1.1]{Ich26} & above $\chi_n$ (Theorem~\ref{thm:betaeven})\\
boundary $\omega$-model & $Q_1=\mathrm{HYP}$ & $Q_{n+1}$, the reals of $M_{n-1}$\\
positive side & comparison of well-orderings & reduction property of $\Pi^1_{n+1}$\\
negative side & $\Sigma^1_1\text{-}\mathsf{DC}_0$ in $\mathrm{HYP}$ & uniformization property of $\Sigma^1_{n+1}$
\end{tabular}
\caption{The cases $n=0$ and even $n\ge2$, the latter under $\mathsf{PD}$ (Corollary~\ref{cor:hyp}).}
\label{tab:hyp}
\end{table}

The two sides come from different sources for $n=0$ and for even $n\ge2$.
On the positive side, $\ATR$ compares well-orderings inside an $\omega$-model (Theorem~\ref{thm:asym} and Proposition~\ref{prop:asym}(ii)), while $\chi_n$ uses the reduction property of $\Pi^1_{n+1}$ through the second separation property (Theorem~\ref{thm:sep}).
On the negative side, $\mathrm{HYP}$ satisfies $\Sigma^1_1\text{-}\mathsf{DC}_0$, and every $\omega$-model of the instances of $\Sigma^1_1\text{-}\mathsf{AC}_0$ without set parameters contains all hyperarithmetical sets (Section~\ref{sec:n0}), while $M_{n-1}$ admits a $\Sigma^1_{n+1}$-good well-ordering, so that $\Sigma^1_{n+1}$ has the uniformization property and Theorem~\ref{thm:cons} applies; this theorem needs $n\ge1$.
For odd $n$ there is no such boundary under $\mathsf{PD}$: $\beta_n$-model reflection is then not invertible on any true cone (Proposition~\ref{prop:PD}(i)), and for $n=1$ not on any consistent cone (Corollary~\ref{cor:cons}).

We now weaken the metatheory of Proposition~\ref{prop:Mk} to second-order arithmetic, by formalizing the argument of~\cite[5A.4]{Mos09} for good well-orderings, as~\cite[Lemma~VII.6.15]{Sim09} does for $L$.
A well-ordering $\le$ of $\mathcal N$ of rank $\aleph_1$ is $\Sigma^1_{n+1}$-good if and only if the relation ``$\alpha$ codes the initial segment of $\le$ with top $\beta$'', that is, $\{(\alpha)_i:i\in\omega\}=\{\gamma:\gamma\le\beta\}$, is $\Delta^1_{n+1}$~\cite[5A.1]{Mos09}.
We formalize this relation, with codes that also carry the order of the initial segment.
For a well-ordering $R$ in the sense of~\cite[Section~V.1]{Sim09}, we write $\mathrm{field}(R)$ for its field; in $\mathsf{RCA}_0$, every nonempty subset of $\mathrm{field}(R)$ has an $R$-least element, since otherwise it computes a descending sequence.

\begin{definition}\label{def:wseq}
A set $C$ codes a \emph{well-ordered sequence} if $(C)_0$ is a well-ordering and the sets $(C)_{i+1}$ for $i\in\mathrm{field}((C)_0)$ are pairwise distinct.
These sets are the \emph{terms} of $C$, and for terms $X=(C)_{i+1}$ and $X'=(C)_{j+1}$ of $C$ we write $X\le_CX'$ if $\langle i,j\rangle\in(C)_0$.
For sets $C$ and $C'$ that code well-ordered sequences, $C$ is an \emph{initial segment} of $C'$ if every term of $C$ is a term of $C'$, the relations $\le_C$ and $\le_{C'}$ agree on the terms of $C$, and every term $X$ of $C'$ with $X\le_{C'}X'$ for some term $X'$ of $C$ is a term of $C$.
\end{definition}

The statement that $C$ codes a well-ordered sequence is a $\Pi^1_1$-formula, and, for such $C$ and $C'$, the statement that $C$ is an initial segment of $C'$ is an arithmetical formula of $C$ and $C'$.

\begin{definition}\label{def:gwo}
Let $n\ge1$, and let $\iota(Y,C)$ be a $\Sigma^1_{n+1}$-formula with no free variables other than $Y$ and $C$.
Then $\GWO{n+1}(\iota)$ is the conjunction of the following sentences:
\begin{enumerate}[label=(G\arabic*),conds]
\item $\forall Y\exists C\iota(Y,C)$,
\item $\forall Y\forall C(\iota(Y,C)\to C$ codes a well-ordered sequence whose $\le_C$-greatest term is $Y)$,
\item $\forall Y\forall Y'\forall C\forall C'\bigl((\iota(Y,C)\land\iota(Y',C'))\to(C$ is an initial segment of $C'$ or $C'$ is an initial segment of $C)\bigr)$.
\end{enumerate}
\end{definition}

The sentence (G1) is $\Pi^1_{n+2}$, and (G2) and (G3) are $\Pi^1_{n+1}$, so $\GWO{n+1}(\iota)$ is equivalent to a $\Pi^1_{n+2}$-sentence.

In $\mathsf{ZFC}$, let $\le$ be a $\Sigma^1_{n+1}$-good well-ordering of $\mathcal N$ of rank $\aleph_1$, and consider the relation ``$C$ codes the initial segment of $\le$ with top $Y$'', that is, $C$ codes a well-ordered sequence whose terms are exactly the $X$ with $X\le Y$ and $\le_C$ agrees with $\le$ on them, identifying sets with their characteristic functions.
This relation is $\Sigma^1_{n+1}$, since $\le$ and its strict part are $\Sigma^1_{n+1}$, and $\Sigma^1_{n+1}$ is closed under number quantification, by countable choice, and under $\le$-bounded quantification.
If $\iota(Y,C)$ is a $\Sigma^1_{n+1}$-formula defining it, then $(\omega,\mathcal P(\omega))$ satisfies $\GWO{n+1}(\iota)$, since every initial segment of $\le$ is countable.

\begin{theorem}\label{thm:gwounif}
Let $n\ge1$, and let $\iota$ be as in Definition~\ref{def:gwo}.
Then there is a $\Sigma^1_{n+1}$-formula $\gamma_\iota(e,X,Z,Y)$ with no other free variables, obtained primitive recursively from $\iota$, such that $\Pi^1_n\text{-}\mathsf{CA}_0+\Sigma^1_n\text{-}\mathsf{AC}_0+\GWO{n+1}(\iota)\vdash\Unif{n+1}(\gamma_\iota)$ (Definition~\ref{def:unif}).
In particular, $\ACA+\bRFN n(\ACA)+\GWO{n+1}(\iota)\vdash\Unif{n+1}(\gamma_\iota)$.
\end{theorem}

\begin{proof}
Write $\mathsf{Tr}_{\Pi^1_n}(e,X,Z,Y)$ as $\forall V\neg\mathsf{Wit}_{\Sigma^1_n}(e,X,Z,Y,V)$ with $\mathsf{Wit}_{\Sigma^1_n}$ a $\Pi^1_{n-1}$-formula, where $\Pi^1_0$-formulas are the arithmetical ones.
Let $\gamma_\iota(e,X,Z,Y)$ be the formula
\begin{align*}
&\mathsf{Tr}_{\Pi^1_n}(e,X,Z,Y)\land\exists C\exists W\bigl(\iota(Y,C)\land{}\\
&\qquad\forall i\bigl((i\in\mathrm{field}((C)_0)\land(C)_{i+1}\ne Y)\to\mathsf{Wit}_{\Sigma^1_n}(e,X,Z,(C)_{i+1},(W)_i)\bigr)\bigr).
\end{align*}
The formula in the second line is $\Pi^1_{n-1}$, since its number quantifier joins the leading universal quantifiers of $\mathsf{Wit}_{\Sigma^1_n}$, so $\gamma_\iota$ is equivalent to a $\Sigma^1_{n+1}$-formula, which we take as $\gamma_\iota$.
If $C$ and $W$ satisfy the second line, then every term of $C$ other than $Y$ fails $\mathsf{Tr}_{\Pi^1_n}(e,X,Z,\cdot)$.

We argue in $\Pi^1_n\text{-}\mathsf{CA}_0+\Sigma^1_n\text{-}\mathsf{AC}_0+\GWO{n+1}(\iota)$, and fix $e$, $X$ and $Z$.
By the first conjunct of $\gamma_\iota$, every $Y$ with $\gamma_\iota(e,X,Z,Y)$ satisfies $\mathsf{Tr}_{\Pi^1_n}(e,X,Z,Y)$.
\resetclaims
\begin{claim}
If $\mathsf{Tr}_{\Pi^1_n}(e,X,Z,Y_0)$ for some $Y_0$, then $\gamma_\iota(e,X,Z,Y)$ for some $Y$.
\end{claim}

\begin{claimproof}
Suppose $\mathsf{Tr}_{\Pi^1_n}(e,X,Z,Y_0)$.
By (G1), take $C_0$ with $\iota(Y_0,C_0)$; by $\Pi^1_n\text{-}\mathsf{CA}_0$, the set $S$ of $i\in\mathrm{field}((C_0)_0)$ with $\mathsf{Tr}_{\Pi^1_n}(e,X,Z,(C_0)_{i+1})$ exists.
By (G2), $Y_0$ is a term of $C_0$, so $S$ is nonempty and has a $(C_0)_0$-least element $i_0$.
Put $Y:=(C_0)_{i_0+1}$, so that $\mathsf{Tr}_{\Pi^1_n}(e,X,Z,Y)$, and take $C$ with $\iota(Y,C)$ by (G1).

Let $X'$ be a term of $C$ other than $Y$; then $X'\le_CY$ by (G2).
By (G3), $C$ is an initial segment of $C_0$ or $C_0$ is an initial segment of $C$, and in both cases $X'$ is a term of $C_0$ with $X'\le_{C_0}Y$: in the second case because $Y$ is a term of $C_0$.
So the index of $X'$ in $C_0$ precedes $i_0$, and $\neg\mathsf{Tr}_{\Pi^1_n}(e,X,Z,X')$ by the choice of $i_0$.
Hence for every $i$ there is a set $V$ such that if $i\in\mathrm{field}((C)_0)$ and $(C)_{i+1}\ne Y$, then $\mathsf{Wit}_{\Sigma^1_n}(e,X,Z,(C)_{i+1},V)$.
This is a $\Sigma^1_n$-formula of $i$ and $V$, so $\Sigma^1_n\text{-}\mathsf{AC}_0$ gives a set $W$ such that $(W)_i$ is such a $V$ for every $i$, and $C$ and $W$ witness $\gamma_\iota(e,X,Z,Y)$.
\end{claimproof}

\begin{claim}
If $\gamma_\iota(e,X,Z,Y)$ and $\gamma_\iota(e,X,Z,Y')$, then $Y=Y'$.
\end{claim}

\begin{claimproof}
Suppose that $\gamma_\iota(e,X,Z,Y)$ holds with witnesses $C$ and $W$, and $\gamma_\iota(e,X,Z,Y')$ with witnesses $C'$ and $W'$.
By (G3), one of $C$ and $C'$ is an initial segment of the other, and by symmetry we may assume that $C$ is an initial segment of $C'$.
By (G2), $Y$ is a term of $C$, and hence of $C'$.
If $Y\ne Y'$, then $Y$ is a term of $C'$ other than $Y'$, so $\neg\mathsf{Tr}_{\Pi^1_n}(e,X,Z,Y)$ by the choice of $W'$, contradicting $\gamma_\iota(e,X,Z,Y)$.
\end{claimproof}

Since $e$, $X$ and $Z$ are arbitrary, this shows $\Unif{n+1}(\gamma_\iota)$.
The last claim follows by Fact~\ref{fact:dc}(i) and~(iii).
\end{proof}

\begin{corollary}\label{cor:gwocons}
Let $n\ge1$, let $\iota$ be as in Definition~\ref{def:gwo}, and let $\chi$ be a $\Pi^1_{n+2}$-sentence such that $\ACA+\chi+\GWO{n+1}(\iota)$ is consistent.
Then $\beta_n$-model reflection is not invertible on the cone above $\chi$.
\end{corollary}

\begin{proof}
By Theorem~\ref{thm:gwounif}, $\ACA+\bRFN n(\ACA)+\chi\land\GWO{n+1}(\iota)$ proves $\Unif{n+1}(\gamma_\iota)$, and hence $\Unif{n+1}(\gamma_\iota,\varnothing)$.
So Theorem~\ref{thm:cons} applies to the $\Pi^1_{n+2}$-sentence $\chi\land\GWO{n+1}(\iota)$, and the cone above it is contained in the cone above $\chi$.
\end{proof}

As shown after Definition~\ref{def:gwo}, this gives the first claim of Proposition~\ref{prop:Mk} without~\cite[5A.4]{Mos09}: a $\Sigma^1_{k+2}$-good well-ordering of rank $\aleph_1$ is $\Sigma^1_{n+1}$-good for $n\ge k+1$~\cite[5A.2]{Mos09}, so $\GWO{n+1}(\iota)$ holds for some $\iota$, and $(\omega,\mathcal P(\omega))$ satisfies $\ACA+\chi+\GWO{n+1}(\iota)$ for every true $\Pi^1_{n+2}$-sentence $\chi$.

\begin{corollary}\label{cor:detgwo}
Let $n\ge2$ be even, and let $\iota$ be as in Definition~\ref{def:gwo}.
Then $\ACA+\Det n\vdash\neg\GWO{n+1}(\iota)$.
\end{corollary}

\begin{proof}
We argue in $\ACA+\Det n+\GWO{n+1}(\iota)$.
By Lemma~\ref{lem:unifdet}, $\Pi^1_n\text{-}\mathsf{CA}_0$ and $\Sigma^1_n\text{-}\mathsf{AC}_0$ hold, and hence $\Unif{n+1}(\gamma_\iota)$ by Theorem~\ref{thm:gwounif}.
By Proposition~\ref{prop:red} and the paragraph after it, $\Sep{n+1}(\zeta_n,\eta_n)$ holds, contradicting Proposition~\ref{prop:excl}(ii).
\end{proof}

The following is a version of Corollary~\ref{cor:hyp} in second-order arithmetic.

\begin{corollary}\label{cor:hypsoa}
Let $n\ge2$ be even.
\begin{enumerate}[label=(\roman*)]
\item $\Sigma^1_{n+1}\text{-}\mathsf{DC}_0+\Det n\vdash\chi_n$, and $\beta_n$-model reflection is invertible on the cone above $\chi_n$.
\item $\ACA\vdash\chi_n\to\neg\GWO{n+1}(\iota)$ for every $\iota$ as in Definition~\ref{def:gwo}.
\item For every $\iota$ as in Definition~\ref{def:gwo} and every $\Pi^1_{n+2}$-sentence $\chi$ such that $\ACA+\chi+\GWO{n+1}(\iota)$ is consistent, $\beta_n$-model reflection is not invertible on the cone above $\chi$.
\end{enumerate}
\end{corollary}

\begin{proof}
(i) is Theorem~\ref{thm:betaeven}, and (iii) is Corollary~\ref{cor:gwocons}.
(ii) We argue in $\ACA+\chi_n+\GWO{n+1}(\iota)$.
Every $\beta_n$-model of $\ACA+\Sep{n+1}(\zeta_n,\eta_n)$ is a $\beta_n$-model of $\ACA$, so $\chi_n$ implies $\bRFN n(\ACA)$, and $\Unif{n+1}(\gamma_\iota)$ holds by Theorem~\ref{thm:gwounif}.
By Proposition~\ref{prop:rfn}(i), as in the proof of Corollary~\ref{cor:sep}, $\chi_n$ implies $\Sep{n+1}(\zeta_n,\eta_n)$, contradicting Proposition~\ref{prop:excl}(ii).
\end{proof}

In Corollary~\ref{cor:hyp}, the sentences $\chi$ of (iii) are those that hold in $M_{n-1}$, and (ii) is replaced by the failure of $\chi_n$ in $M_{n-1}$.
If $M_{n-1}^\#$ exists, then in $M_{n-1}$ the reals admit a $\Sigma^1_{n+1}$-good well-ordering of rank $\aleph_1$~\cite{Ste95}.
So, by the argument after Definition~\ref{def:gwo} applied in $M_{n-1}$, the $\omega$-model of the reals of $M_{n-1}$ satisfies $\GWO{n+1}(\iota)$ for some $\iota$, and (iii) covers every $\Pi^1_{n+2}$-sentence that holds in $M_{n-1}$.
Over $\ACA$, the sentences $\chi_n$ and $\GWO{n+1}(\iota)$ exclude each other by (ii).
Together with Theorem~\ref{thm:betaeven} and its counterpart for odd $n$ in~\cite{Ich26d}, this weakens the metatheories of Propositions~\ref{prop:Mk} and~\ref{prop:PD} to second-order arithmetic.

We now prove Proposition~\ref{prop:lowex} of Section~\ref{sec:low}, whose proof uses results of Sections~\ref{sec:univ} and~\ref{sec:soa}.

\begin{proof}[Proof of Proposition~\ref{prop:lowex}]
For (i) and (ii), write $\mathsf{Tr}_{\Sigma^1_{n+2}}(e,v)$ as $\exists W\mathsf{Wit}_{\Sigma^1_{n+2}}(e,v,W)$ with $\mathsf{Wit}_{\Sigma^1_{n+2}}$ a $\Pi^1_{n+1}$-formula, and let $\hat\lambda(e_0,e_1,v,W)$ uniformize, with respect to $W$, the $\Pi^1_{n+1}$-formula
\[
\lambda(e_0,e_1,v,W):\equiv\bigl(0\in W\land\mathsf{Wit}_{\Sigma^1_{n+2}}(e_1,v,W^-)\bigr)\lor\bigl(0\notin W\land\mathsf{Wit}_{\Sigma^1_{n+2}}(e_0,v,W^-)\bigr),
\]
where $W^-:=\{k:k+1\in W\}$, in the sense of (1)--(3) of Fact~\ref{fact:NKA} for $n=0$, and of Fact~\ref{fact:unifL} with $k:=n-1$ and $\varnothing$ substituted for $U$ for $n\ge1$; in the latter case $\Sigma^1_{n+1}\text{-}\mathsf{AC}_0$ proves $\Delta^1_{n+1}\text{-}\mathsf{CA}_0$ by Fact~\ref{fact:dc}(iii), and hence $\ATR$, so $V=L$ is equivalent to $\forall Y(Y\in L(\varnothing))$, as in the proof of Lemma~\ref{lem:unifL}.
Then $\zeta:\equiv\exists W(\hat\lambda(e_0,e_1,v,W)\land0\in W)$ and $\eta:\equiv\exists W(\hat\lambda(e_0,e_1,v,W)\land0\notin W)$ are $\Sigma^1_{n+2}$-formulas, and (1)--(3) give $\SRed{n+2}(\zeta,\eta)$, as in the proof of Proposition~\ref{prop:struct}(iv).

(iii) The theory $\ACA+\Det n$ proves $\Det m$ for $m\le n$, and $\Pi^1_1\text{-}\mathsf{CA}_0$ by Lemma~\ref{lem:unifdet}, so Lemma~\ref{lem:norms}(i), and (ii) and (iii) applied alternately, give a $\Pi^1_{n+1}$-quasi-norm in $\ACA+\Det n$ on every $\Pi^1_{n+1}$-formula.
Writing the formula of Proposition~\ref{prop:formal}(iii) as an existential quantifier over sequences followed by a $\Pi^1_{n+1}$-formula, Lemma~\ref{lem:norms}(ii) for $m:=n+1$ gives a $\Sigma^1_{n+2}$-quasi-norm on it in $\Sigma^1_{n+2}\text{-}\mathsf{DC}_0+\Det n$, and Proposition~\ref{prop:formal}(iii) gives the claim.

(iv) By~\cite[Proposition~7.13]{Ich26c}, $\ACA+\Det{n+1}$ proves the reduction property for $\Sigma^1_{n+2}$-formulas, possibly with further free variables; we apply it to $\mathsf{Tr}_{\Sigma^1_{n+2}}(e_1,v)$ and $\mathsf{Tr}_{\Sigma^1_{n+2}}(e_0,v)$.
\end{proof}

\section{Questions}\label{sec:questions}

The first question is the realization problem for the invertibility spectrum $\Inv(M)$ of Definition~\ref{def:spec}.
We always have $0\in\Inv(M)$ and $1\notin\Inv(M)$, Table~\ref{tab:univ} gives $\Inv(M)$ for several $M$, and for each $n\ge2$ there is a generic extension $L[G]$ of $L$ with $n\in\Inv(L[G])$ (Theorem~\ref{thm:indep}).

\begin{question}\label{q:spec}
Which sets of natural numbers are of the form $\Inv(M)$ for a transitive model $M$ of $\mathsf{ZFC}$?
In particular, can $\Inv(M)$ contain two odd numbers, all odd numbers $n\ge3$, or two consecutive numbers?
\end{question}

By Proposition~\ref{prop:univ}(ii), it would suffice that $\Pi^1_{n+1}$ has the reduction property for these $n$.
Proposition~\ref{prop:Nk} computes part of the invertibility spectrum of Hoffelner's generic extensions of $M_k$~\cite{Hof21}.
By Proposition~\ref{prop:nosep}(i), Corollary~\ref{cor:sep} never gives two consecutive values of $n$.
In particular, $\Pi^1_{n+1}$ and $\Pi^1_{n+2}$ never both have the reduction property, and the same holds for the boldface classes~\cite[Theorem~C]{Ich26c}; this answers questions of Hoffelner~\cite[Questions~1 and~2 of version~2]{Hof26}.
Aguilera and Pakhomov~\cite[Question~44]{AP24} ask a related question about linearity, which we answer for each single level in~\cite{Ich26c}.

Let $n\ge1$.
The dashed arrows of Figure~\ref{fig:impl} are Questions~\ref{q:sep} and~\ref{q:lin} below; its solid arrows are proved in Section~\ref{sec:fig}, and its crossed arrows are explained in Remark~\ref{rem:crossed}.

\begin{question}\label{q:sep}
Does $\mathsf{ZFC}$ prove that if $n\in\Inv(V)$, then $\Sep{n+1}(\zeta,\eta)$ (Definition~\ref{def:sep}(i)) holds for some $\zeta$ and $\eta$?
\end{question}

By Proposition~\ref{prop:univ}(ii), the question is whether invertibility on some true cone implies that $\Pi^1_{n+1}$ has the reduction property.
A positive answer would give $n\notin\Inv(M)$ for every model $M$ of $\mathsf{ZFC}$ in which $\Sep{n+1}(\zeta,\eta)$ and $\Unif{n+1}(\gamma)$ (Definition~\ref{def:unif}) fail for all $\zeta$, $\eta$ and $\gamma$.
For $n\ge2$ such models exist.
Kanovei and Lyubetsky~\cite[Theorem~1]{KL22} constructed a generic extension $M$ of $L$ in which $\Sigma^1_{n+1}$ and $\Pi^1_{n+1}$ both have the separation property on $\omega$.
There $\Unif{n+1}(\gamma)$ and $\Sep{n+1}(\zeta,\eta)$ fail for all $\gamma$, $\zeta$ and $\eta$, by Proposition~\ref{prop:nosep}(ii).
We do not know whether $n\in\Inv(M)$.

In the generic extension $M$ of $L$ of~\cite[Theorem~A]{Hof26}, this happens for all $n\ge2$ simultaneously.
There $\Sigma^1_{n+1}$ has the separation property on $\omega$ for all $n\ge2$, so $\Unif{n+1}(\gamma)$ fails for all $n\ge2$ and all $\gamma$ by Proposition~\ref{prop:nosep}(ii).
Moreover, $\Sep{n+1}(\zeta,\eta)$ fails for all $n\ge2$ and all $\zeta$ and $\eta$: otherwise $\Pi^1_{n+1}$ would have the reduction property, and hence so would $\Sigma^1_{n+2}$~\cite[Theorem~C]{Ich26c}, contradicting the separation property of $\Sigma^1_{n+2}$ on $\omega$ (Proposition~\ref{prop:struct}(v)).
So a positive answer to Question~\ref{q:sep} would give $\Inv(M)=\{0\}$.

In the universes of Table~\ref{tab:univ}, invertibility also agrees with the linearity of $\Pi^1_{n+1}$ (Section~\ref{sec:intro}), but for $n=2$ linearity does not imply invertibility in $\mathsf{ZFC}$ (Remark~\ref{rem:crossed}).

\begin{question}\label{q:lin}
Does $\mathsf{ZFC}$ prove that if $n\in\Inv(V)$, then $\Pi^1_{n+1}$ is linear in the sense of~\cite{AP24}?
\end{question}

By~\cite[Theorem~A]{Ich26c}, the question is whether invertibility on some true cone implies that $\Pi^1_{n+1}$ has the reduction property on $\omega$.
Question~\ref{q:sep} asks whether it implies uniform linearity, and a positive answer to it gives a positive answer to Question~\ref{q:lin}.
By Proposition~\ref{prop:asymlin}, the answer to Question~\ref{q:lin} is positive when the invertibility is given by Theorem~\ref{thm:asym}.

Corollary~\ref{cor:necessary} gives $\Sigma^1_{n+1}\text{-}\mathsf{AC}_0$ only from uniform invertibility.
The following is an analogue of~\cite[Question~6.1]{Ich26}.

\begin{question}\label{q:unif}
If $\beta_n$-model reflection is invertible on the cone above a $\Pi^1_{n+2}$-sentence $\chi$, is it uniformly invertible on the cone above $\chi$?
In particular, does $\ACA+\chi$ prove $\Sigma^1_{n+1}\text{-}\mathsf{AC}_0$?
\end{question}

For the sentences $\chi_{\zeta,\eta}$ of Corollary~\ref{cor:sep}, the theory $\ACA+\chi_{\zeta,\eta}$ proves also $\Sigma^1_{n+1}\text{-}\mathsf{Sep}$ (Corollary~\ref{cor:sepax}).
For $n=0$, where $\Sigma^1_1\text{-}\mathsf{Sep}$ is equivalent to $\ATR$, \cite[Question~6.1]{Ich26} asks whether this holds for every $\chi$ such that $\omega$-model reflection is invertible on the cone above $\chi$.

For even $n\ge2$, the theory $\Sigma^1_{n+1}\text{-}\mathsf{DC}_0+\Det n$ proves $\chi_n$ (Theorem~\ref{thm:betaeven}), and $\ACA+\Det n$ proves $\Sigma^1_{n+1}\text{-}\mathsf{AC}_0$ and $\Sigma^1_{n+1}\text{-}\mathsf{Sep}$, as $\ACA+\chi_n$ does (Proposition~\ref{prop:detac} and Corollary~\ref{cor:sepax}), but $\ACA+\Det n$ does not prove $\Sigma^1_{n+1}\text{-}\mathsf{DC}_0$ if it is consistent (Proposition~\ref{prop:nodc}).
Invertibility on the cone above $\Det n$ itself is obtained in~\cite{Ich26d} without $\chi_n$ (see after Corollary~\ref{cor:Det}).

\begin{question}\label{q:detchi}
Let $n\ge2$ be even.
Does $\ACA+\Det n$ prove $\chi_n$?
\end{question}

Finally, Theorem~\ref{thm:low} gives a generalized low form of the FGH theorem, but no cone on which $\beta_n$-model reflection is invertible (Section~\ref{sec:low}).

\begin{question}\label{q:low}
For $n\ne1$, is there a consistent cone on which every sentence $\varphi$ is $\ACA$-provably equivalent both to $\bRFN n(\ACA+\psi)$ and to $\bRFN n(\ACA)\land\psi$ for some $\Pi^1_{n+2}$-sentence $\psi$?
\end{question}

For $n=1$, there is no consistent cone on which $\beta_n$-model reflection is invertible (Corollary~\ref{cor:cons}).
The choice $\psi:=\varphi$ works only if $\ACA+\varphi$ is inconsistent, since otherwise $\ACA+\varphi$ would prove $\bRFN n(\ACA+\varphi)$, and hence its own consistency.

The question concerns the base theory $\ACA$.
If it is replaced by a finitely axiomatized extension $S$ of $\ACA$ that proves the $\Pi^1_{n+3}$-sentence $\SRed{n+2}(\zeta,\eta)$ (Definition~\ref{def:sep}(iii)) for some $\zeta$ and $\eta$, such as the theories of Proposition~\ref{prop:lowex}, then Theorem~\ref{thm:low} with $T:=S$ gives a positive answer on the cone above $\bRFN n(S)$, provided that $S+\bRFN n(S)$ is consistent: for every $\Pi^1_{n+2}$-sentence $\varphi$ with $S\vdash\varphi\to\bRFN n(S)$ there is a $\Pi^1_{n+2}$-sentence $\psi$ such that $S$ proves $\varphi\leftrightarrow\bRFN n(S+\psi)$ and $\varphi\leftrightarrow\bRFN n(S)\land\psi$.
As in the degrees of relative provability of~\cite{ACDLM15}, order the $\Pi^1_{n+2}$-sentences by provable implication in $S$, with stronger sentences higher, conjunction as join, and $\psi\mapsto\bRFN n(S+\psi)$ as jump, which respects provable equivalence in $S$; then $\mathbf 0'$ is the degree of $\bRFN n(S)$, and every degree $\mathbf b\ge\mathbf 0'$ is the jump of a degree $\mathbf a$ with $\mathbf a'=\mathbf a\lor\mathbf 0'$.

For $n=0$, this holds for $S:=\Pi^1_1\text{-}\mathsf{CA}_0$ by Proposition~\ref{prop:lowex}(i).
The theory $\ATR$ proves $\Sep 1(\zeta,\eta)$ for some $\zeta$ and $\eta$, by Lemma~\ref{lem:norms}(i) and Proposition~\ref{prop:formal}(iii) and~(i), and the proof of Theorem~\ref{thm:sep} uses only that $T$ proves $\Sep{n+1}(\zeta,\eta)$; so for $S:=\ATR$ every degree $\mathbf b\ge\mathbf 0'$ is a jump.
We do not know whether $\ATR$ proves $\SRed 2(\zeta,\eta)$ for some $\zeta$ and $\eta$.

As for the $\Delta^0_2$-sentences in~\cite[Theorem~4.9]{ACDLM15}, a sentence $\psi$ that is $\ACA$-provably equivalent both to a $\Sigma^1_{n+2}$-sentence and to a $\Pi^1_{n+2}$-sentence satisfies $\bRFN n(S+\psi)\leftrightarrow\bRFN n(S)\land\psi$ provably in $\ACA$, by Proposition~\ref{prop:rfn}(i) and downward absoluteness (Proposition~\ref{prop:beta}(iii)); the sentences $\psi$ of Theorem~\ref{thm:low} are only $\Pi^1_{n+2}$-sentences, like the jump.

\section*{Acknowledgements}

The author thanks Juan P. Aguilera, Fedor Pakhomov, Yudai Suzuki, James Walsh and Keita Yokoyama for helpful discussions, and the Mathematisches Forschungsinstitut Oberwolfach for its hospitality during the workshop \emph{Mathematical Logic: Proof Theory, Constructive Mathematics} (Workshop 2647, 15--20 November 2026).

\section*{Use of AI}

The author started this project, determined its direction, and devised the overall approach of the proofs.
The comparison of witnesses in Section~\ref{sec:sep} was first defined by the author through an argument of Spector--Gandy type using the mice $M_n^\#$, and GPT-6.2 Astra, a large language model developed by OpenAI, reformulated it in terms of descriptive set theory; it also organized the argument for even $n$ in Section~\ref{sec:soa} and suggested several improvements.
A later version, GPT-6.3 Astra, reviewed the manuscript, worked out the proof of Proposition~\ref{prop:detac} from ideas of the author, and supplied the argument for $2\notin\Inv(V)$ in Remark~\ref{rem:crossed}.
Claude Opus~5.5 and Claude Fable~5.2, large language models developed by Anthropic, worked out most of the proofs in detail and wrote the manuscript, and checked and incorporated the suggestions of both versions of Astra; Claude Fable~5.2 suggested Proposition~\ref{prop:sepax}, Theorem~\ref{thm:asym} and Corollaries~\ref{cor:sepax} and~\ref{cor:conserv}.
Claude Opus~5.6 revised the manuscript for the second version, which takes into account the results of~\cite{Ich26c}.
The author takes full responsibility for the content of this paper.

\end{document}